%% file: main.tex
\documentclass{article}
\usepackage[preprint]{cpal_2027}
\usepackage{microtype,amsmath,amssymb,amsthm,mathtools,nicefrac}
\usepackage{xcolor,xspace,tikz,booktabs}
\usepackage{algorithm,algpseudocode}
\usepackage{capt-of,pgfplots,longtable}
\pgfplotsset{compat=1.17}
\definecolor{ink}{HTML}{243B40}
\definecolor{jade}{HTML}{297F79}
\definecolor{ochre}{HTML}{B8792D}
\usepackage[colorlinks=true,linkcolor=jade!80!black,citecolor=jade!80!black,urlcolor=jade!80!black]{hyperref}
\usepackage{cleveref}
\newcounter{algorithmicinstance}
\AddToHook{env/algorithmic/before}{\stepcounter{algorithmicinstance}}
\makeatletter
\providecommand{\theHALG@line}{}
\renewcommand{\theHALG@line}{\arabic{algorithmicinstance}.\arabic{ALG@line}}
\makeatother
\Crefname{assumption}{Assumption}{Assumptions}
\usetikzlibrary{arrows.meta,calc}
\usepackage{scalefnt}
\newcommand{\algname}[1]{{\color[gray]{0.35}\sf\scalefont{0.93}{#1}}\xspace}
\newcommand{\eqdef}{\coloneqq}
\newcommand{\ip}[2]{\langle #1,#2\rangle}
\newcommand{\norm}[1]{\lVert #1\rVert}
\newcommand{\R}{\mathbb R}
\newcommand{\RFW}{{\color{ochre}R_{\mathrm{FW}}}}
\newcommand{\RPVD}{{\color{jade}R_{\mathrm{PVD}}}}
\newcommand{\RBrox}{{\color{blue!65!black}R_{\mathrm{BGD}}}}
\newcommand{\argmin}{\operatorname*{arg\,min}}
\newcommand{\argmax}{\operatorname*{arg\,max}}
\newtheorem{assumption}{Assumption}
\newtheorem{theorem}{Theorem}
\newtheorem{proposition}[theorem]{Proposition}
\newtheorem{corollary}[theorem]{Corollary}
\newtheorem{lemma}[theorem]{Lemma}
\theoremstyle{definition}
\newtheorem{example}{Example}
\newtheorem{definition}{Definition}
\theoremstyle{plain}
\usepackage{needspace}
\title{From Frank--Wolfe to Projected-Vertex Descent}
\author{%
  \begin{tabular}[t]{@{}c@{}}
    \textbf{Hanmin Li}\qquad \textbf{Laurent Condat}\qquad \textbf{Peter Richt\'arik}\\[4pt]
    King Abdullah University of Science and Technology (KAUST), Saudi Arabia
  \end{tabular}%
}
\makeatletter
\let\@notice\@empty
\makeatother
\makeatletter
\renewcommand{\@seccntformat}[1]{\csname the#1\endcsname.~~}
\makeatother
\def\cpalsect#1{\cpalsection{#1}}
\def\cpalsubsect#1{\cpalsubsection{#1}}
\def\cpalsubsubsect#1{\cpalsubsubsection{#1}}
\hypersetup{
  pdftitle={From Frank--Wolfe to Projected-Vertex Descent},
  pdfauthor={Hanmin Li, Laurent Condat, Peter Richt\'arik},
  bookmarksnumbered=true,
  bookmarksdepth=3
}
\usepackage{array}
\newcommand{\finalrel}[2]{\mathrel{\overset{#1}{#2}}}

\usepackage{tocloft}
\begin{document}
\maketitle

\begin{abstract}
Frank--Wolfe provides a simple way to optimize over a convex hull without projecting onto the constraint set, yet it can require many iterations even for well-conditioned objectives. Its interpretation as an approximation to Broximal Gradient Descent \citep{richtarik2026fw,broxgd} suggests improving the local feasible region used to choose an update. Building on this idea, we introduce Projected-Vertex Descent (\algname{PVD}) for smooth convex optimization over the convex hull of explicitly available points. At each iteration, the method projects these points onto a norm ball and selects a projected endpoint minimizing the linear model. The radius is chosen by maximizing a guaranteed objective decrease, which can be computed together with the endpoint in a single scan. Our analysis connects the resulting progress to the geometry of points representing the solution, refining earlier solution-geometry bounds \citep{garberwolf} to obtain an $O(1/k)$ rate in any norm without dependence on the global diameter. Under strong convexity, projected-hull coverage yields linear convergence, both when the minimizer is supplied and when supplied points adequately surround it. In the supplied-minimizer case, on a constructed simplex family, \algname{PVD} reaches a prescribed accuracy in $O(\log d)$ updates while ordinary Frank--Wolfe requires at least $d$, even with exact line search. The dependence on solution geometry is essential: matching examples exhibit sublinear convergence, and further counterexamples show that radius selection alone cannot always restore a linear rate. Numerical comparisons on the constructed examples and regularized experimental design problems examine how these theoretical advantages translate into observed performance.
\end{abstract}

{\setcounter{tocdepth}{1}
\tableofcontents
}

\section{Introduction}\label{sec:introduction}
We study constrained convex optimization:
\begin{equation}\label{eq:problem}
 \min_{x\in\R^d} f(x)\qquad\text{subject to}\qquad x\in X\eqdef\operatorname{conv}\{v_1,\ldots,v_m\},
\end{equation}
where $X$ is the feasible set, given by the convex hull of the explicitly available points $v_1,\ldots,v_m\in\R^d$, and $f$ is differentiable on a neighborhood of $X$ and convex on $X$.

Frank--Wolfe (\algname{FW}), also known as the conditional gradient method, is a classical algorithm for constrained convex optimization \citep{frankwolfe1956,jaggi}. At each iteration, \algname{FW} minimizes the linear approximation of the objective over the feasible set, then moves toward the selected point. This simple update preserves feasibility and provides convergence guarantees while avoiding projection onto the constraint set. Recently, \citet{richtarik2026fw} interpreted it as an approximation of Broximal Gradient Descent (\algname{BGD}), introduced by \citet{broxgd} as a projection-free counterpart of Projected Gradient Descent (\algname{ProjGD}). \algname{BGD} itself approximates the Ball-Proximal (``Broximal'') Point Method (\algname{BPM}) of \citet{brox}: it linearizes the objective while retaining minimization over the constraint set intersected with a local ball \citep{broxgd}. Related work studies ball oracles, which minimize the objective within a ball around the current iterate. \citet{carmon2020ball} develop acceleration using such oracles, while \citet{richtarikli2026ball} study convergence and radius selection for exact \algname{BPM}.

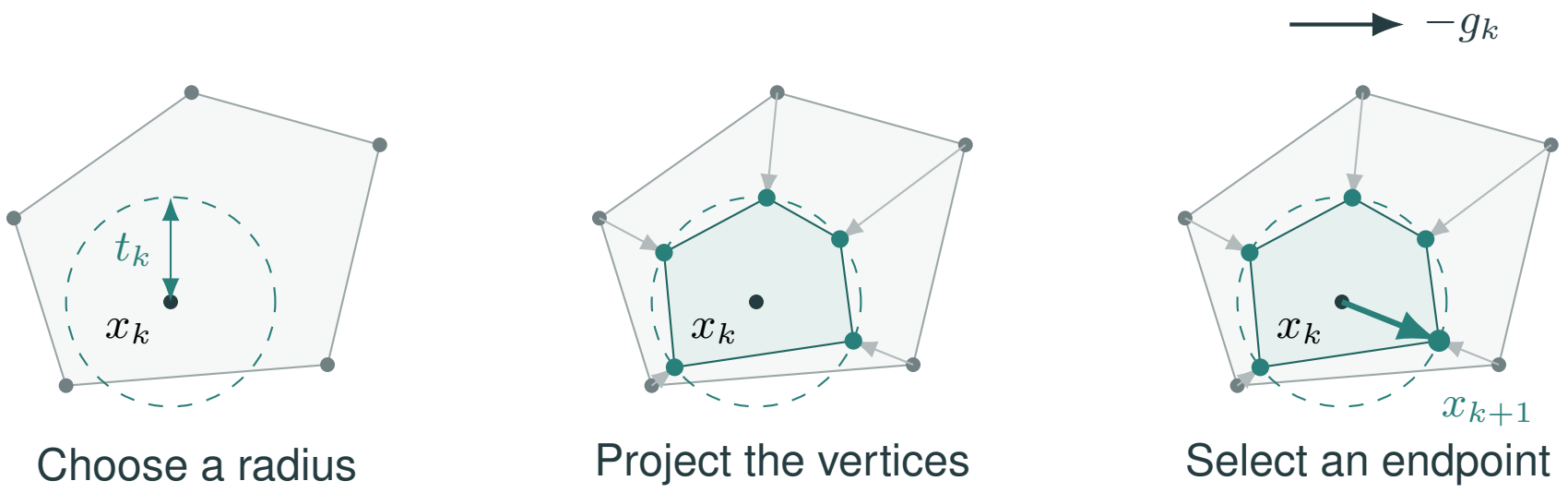
\begin{figure}[t]
\centering
\begin{tikzpicture}[>=Latex,font=\small]
\foreach \panel/\shift/\heading in {1/0/{Choose a radius},2/4.2/{Project the vertices},3/8.4/{Select an endpoint}}{
\begin{scope}[xshift=\shift cm,scale=.75]
\coordinate (x) at (0,0);
\coordinate (a) at (-1,-.8); \coordinate (b) at (1.5,-.6);
\coordinate (c) at (2,1.5); \coordinate (d) at (.2,2); \coordinate (e) at (-1.5,.8);
\fill[ink!4] (a)--(b)--(c)--(d)--(e)--cycle;
\draw[ink!45] (a)--(b)--(c)--(d)--(e)--cycle;
\draw[jade,dashed] (x) circle(1);
\foreach \v in {a,b,c,d,e}{\fill[ink!65] (\v) circle(2pt);}
\coordinate (pa) at ({-1/sqrt(1.64)},{-.8/sqrt(1.64)});
\coordinate (pb) at ({1.5/sqrt(2.61)},{-.6/sqrt(2.61)});
\coordinate (pc) at (.8,.6);
\coordinate (pd) at ({.2/sqrt(4.04)},{2/sqrt(4.04)});
\coordinate (pe) at ({-1.5/sqrt(2.89)},{.8/sqrt(2.89)});
\ifnum\panel>1
 \fill[jade!12] (pa)--(pb)--(pc)--(pd)--(pe)--cycle;
 \draw[jade!80!black] (pa)--(pb)--(pc)--(pd)--(pe)--cycle;
 \foreach \v/\p in {a/pa,b/pb,c/pc,d/pd,e/pe}{
  \draw[->,ink!35,thin] (\v)--(\p);
  \fill[jade] (\p) circle(2.4pt);}
\fi
\fill[ink] (x) circle(2pt); \node[below left] at (x) {$x_k$};
\ifnum\panel=1
 \draw[<->,jade] (x)--(0,1) node[midway,left] {$t_k$};
\fi
\ifnum\panel=3
 \draw[->,jade,very thick] (x)--(pb);
 \fill[jade] (pb) circle(3pt);
 \node[text=jade] at (1.4,-1.05) {$x_{k+1}$};
 \draw[->,ink,thick] (-.5,2.65)--(.6,2.65) node[right] {$-g_k$};
\fi
\node[font=\small\sffamily,text=ink] at (.25,-1.55) {\heading};
\end{scope}}
\end{tikzpicture}
\caption{One iteration of \algname{PVD} (Algorithm~\ref{alg:projected-vertices}) in Euclidean geometry. The method chooses a radius, projects the vertices onto the resulting ball, and selects a projected endpoint minimizing the linear model defined by $g_k=\nabla f(x_k)$. The shaded region is the convex hull of the projected points, shown for illustration, and the teal arrow indicates the update.}\label{fig:algorithm-steps}
\end{figure}

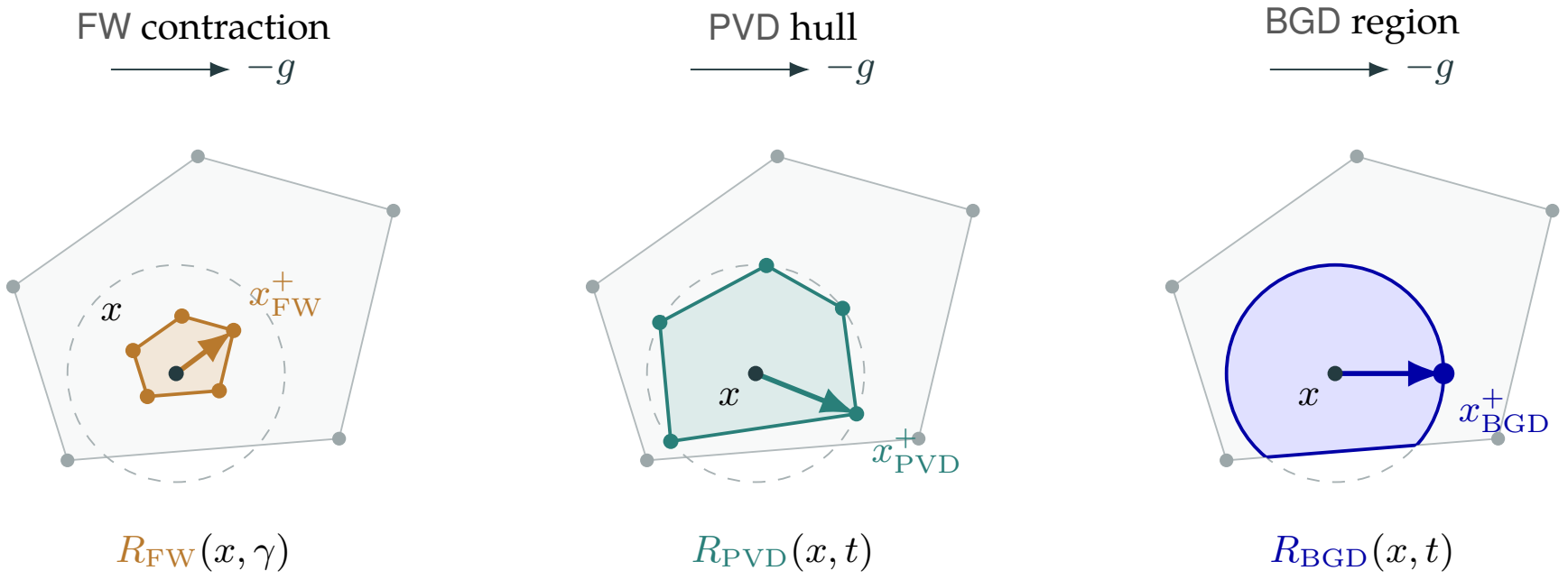
\begin{figure}[t]
\centering
\resizebox{.75\linewidth}{!}{\begin{tikzpicture}[>=Latex,font=\small]
\foreach \panel/\shift/\heading in {2/0/{FW},3/4.8/{PVD},1/9.6/{BGD}}{
\begin{scope}[xshift=\shift cm,scale=.9]
\coordinate (x) at (0,0);
\coordinate (a) at (-1,-.8); \coordinate (b) at (1.5,-.6);
\coordinate (c) at (2,1.5); \coordinate (d) at (.2,2); \coordinate (e) at (-1.5,.8);
\fill[ink!3] (a)--(b)--(c)--(d)--(e)--cycle;
\draw[ink!35] (a)--(b)--(c)--(d)--(e)--cycle;
\draw[ink!40,dashed] (x) circle(1);
\foreach \v in {a,b,c,d,e}{\fill[ink!45] (\v) circle(1.8pt);}
\ifnum\panel=1
 \begin{scope}
  \clip (a)--(b)--(c)--(d)--(e)--cycle;
  \fill[blue!12] (x) circle(1);
  \draw[blue!65!black,thick] (x) circle(1);
 \end{scope}
 \begin{scope}
  \clip (x) circle(1);
  \draw[blue!65!black,thick] (a)--(b)--(c)--(d)--(e)--cycle;
 \end{scope}
 \coordinate (y) at (1,0);
 \draw[->,blue!65!black,very thick] (x)--(y);
 \fill[blue!65!black] (y) circle(2.8pt);
 \node[below right,text=blue!65!black] at (y) {$x^+_{\mathrm{BGD}}$};
 \node at (.25,-1.65) {$\RBrox(x,t)$};
\fi
\ifnum\panel=2
 \foreach \v in {a,b,c,d,e}{\coordinate (h\v) at ($(x)!{1/sqrt(14.29)}!(\v)$);}
 \fill[ochre!18] (ha)--(hb)--(hc)--(hd)--(he)--cycle;
 \draw[ochre,thick] (ha)--(hb)--(hc)--(hd)--(he)--cycle;
 \foreach \v in {a,b,c,d,e}{\fill[ochre] (h\v) circle(2pt);}
 \draw[->,ochre,very thick] (x)--(hc);
 \node[above right,text=ochre] at (hc) {$x^+_{\mathrm{FW}}$};
 \node at (.25,-1.65) {$\RFW(x,\gamma)$};
\fi
\ifnum\panel=3
 \coordinate (pa) at ({-1/sqrt(1.64)},{-.8/sqrt(1.64)});
 \coordinate (pb) at ({1.5/sqrt(2.61)},{-.6/sqrt(2.61)});
 \coordinate (pc) at (.8,.6);
 \coordinate (pd) at ({.2/sqrt(4.04)},{2/sqrt(4.04)});
 \coordinate (pe) at ({-1.5/sqrt(2.89)},{.8/sqrt(2.89)});
 \fill[jade!16] (pa)--(pb)--(pc)--(pd)--(pe)--cycle;
 \draw[jade,thick] (pa)--(pb)--(pc)--(pd)--(pe)--cycle;
 \foreach \v in {pa,pb,pc,pd,pe}{\fill[jade] (\v) circle(2pt);}
 \draw[->,jade,very thick] (x)--(pb);
 \node[below right,text=jade] at (pb) {$x^+_{\mathrm{PVD}}$};
 \node at (.25,-1.65) {$\RPVD(x,t)$};
\fi
\fill[ink] (x) circle(2pt); \ifnum\panel=2 \node[above left=9pt] at (x) {$x$}; \else \node[below left] at (x) {$x$}; \fi
\draw[->,ink] (-.6,2.8)--(.5,2.8) node[right] {$-g$};
\ifnum\panel=2
 \node at (.25,3.2) {\algname{FW} contraction};
\fi
\ifnum\panel=3
 \node at (.25,3.2) {\algname{PVD} hull};
\fi
\ifnum\panel=1
 \node at (.25,3.2) {\algname{BGD} region};
\fi
\end{scope}}
\end{tikzpicture}}
\caption{Comparison of \algname{FW}, \algname{PVD}, and \algname{BGD} in Euclidean geometry. All three panels use the same feasible set $X$, iterate $x$, gradient $g$, and radius $t$. The shaded regions are the \algname{FW} contraction, the \algname{PVD} hull, and the exact \algname{BGD} region, with $\RFW(x,\gamma)\subseteq \RPVD(x,t)\subseteq \RBrox(x,t)$ for $\gamma=t/D$. Arrows indicate the unique updates in this example. \algname{FW} and \algname{PVD} each select one of finitely many candidate points.}\label{fig:three-methods}
\end{figure}

The connection between \algname{FW} and \algname{BGD} suggests seeking a method that combines the computational simplicity of \algname{FW} with a closer approximation to the \algname{BGD} step. With this aim, we propose Projected-Vertex Descent (\algname{PVD}, Algorithm~\ref{alg:projected-vertices}) for feasible sets given by the convex hull of finitely many explicitly available points. At each iteration, \algname{PVD} projects these points onto a local ball and selects a projected endpoint minimizing the linear model, as illustrated in Figure~\ref{fig:algorithm-steps}. Whereas the contraction underlying \algname{FW} uses a common fraction for all supplied points, \algname{PVD} adapts this fraction to each point's distance from the current iterate. The resulting projected hull contains the \algname{FW} contraction and remains inside the exact \algname{BGD} region, as illustrated in Figure~\ref{fig:three-methods}.

When the supplied points are vertices and the initial point is a vertex, each nonzero optimized \algname{PVD} update in Euclidean geometry is an admissible nearest-extreme-point update \citep{garberwolf}. Here the oracle parameter and step fraction are chosen jointly. The solution-geometry bounds in that framework provide a starting point for our variance and general-norm refinements.

We summarize our contributions as follows.
\begin{itemize}
\item \textbf{Algorithm design.} We show that the projected hull improves the local approximation of \algname{BGD}. For smooth objectives, we derive a radius-selection rule equivalent to jointly selecting a vertex and step size by minimizing a bound on the objective change (Section~\ref{sec:garber-wolf}).
\item \textbf{Iteration complexity compared with \algname{FW}.} We construct a simplex family where \algname{PVD} needs $O(\log d)$ updates, while ordinary \algname{FW} requires at least $d$ (Section~\ref{sec:separation}). We also show that \algname{PVD} can require substantially fewer updates than exact-line-search \algname{FW} even in fixed dimension (Section~\ref{sec:objective-convergence}).
\item \textbf{Convergence guarantees.} We establish convergence bounds in any norm that depend on geometry near the solution rather than the global diameter. For strongly convex objectives, we prove linear convergence governed by a subset of points surrounding the solution (Section~\ref{sec:objective-convergence}). Appendices~\ref{app:objective-proofs}--\ref{app:sharp} refine these bounds using solution representations and individual smoothness information.
\item \textbf{Sharpness and numerical experiments.} We construct a quadratic example showing that the convex bound's dependence on the spread of points representing the solution is sharp up to constants (Section~\ref{sec:objective-convergence}). We complement the theory with numerical experiments illustrating the convergence behavior and assessing performance in experimental design (Example~\ref{ex:pentagon} and Appendices~\ref{app:bgd-experiment} and \ref{app:design}).
\item \textbf{Connections and extensions.} We connect \algname{PVD} to the Garber--Wolf framework \citep{garberwolf} and derive shared convergence refinements (Appendix~\ref{app:related}), and identify limitations of endpoint selection (Appendix~\ref{sec:limitations}). We also give a simplex-coordinate interpretation and extensions to compact generating sets and derivative-free optimization (Appendices~\ref{app:simplex-coordinates}, \ref{app:compact}, and \ref{app:dfo}).
\end{itemize}

\paragraph{Connection to parsimony.}
\leavevmode \algname{PVD} builds convex representations incrementally, adding at most one supplied point per update. This connects iteration complexity to sparse greedy approximation and approximate Carath\'eodory results \citep{clarkson2010,combettes2023}. Our bounds quantify how the geometry and smoothness of points representing a minimizer affect objective convergence.

\section{Projected-Vertex Descent}\label{sec:garber-wolf}
We derive \algname{PVD} by approximating the local feasible region of \algname{BGD} with the convex hull of projected points, then develop a rule for choosing the radius.

\subsection{Preliminaries}
Unless stated otherwise, $\norm{\cdot}$ denotes an arbitrary fixed norm on $\R^d$. We write $\norm{\cdot}_2$ for the Euclidean norm and $\ip g h=g^\top h$ for the usual inner product of two vectors $g,h\in\R^d$.

\begin{assumption}[Finiteness]\label{ass:hull}
The feasible set is $X\eqdef\operatorname{conv}\{v_1,\ldots,v_m\}$, where the finitely many points $v_1,\ldots,v_m\in\R^d$ are explicitly given and may include non-extreme points. We are given an initial point $x_0\in X$. We assume that $X$ contains at least two distinct points.
\end{assumption}
We denote the diameter of $X$ by $D\eqdef\max_{i,j}\norm{v_i-v_j}>0$. \Cref{ass:hull} allows an explicit scan of the supplied points. Appendix~\ref{app:compact} extends the construction and convergence guarantees for smooth objectives to compact generating sets. Under \Cref{ass:hull}, $X$ is compact, so the continuity of $f$ ensures that Problem~\eqref{eq:problem} has a minimizer. For a minimizer $x_\star$, let $f_\star\eqdef f(x_\star)$ and $\Delta_k\eqdef f(x_k)-f_\star$. In case of a tie between minimizing endpoints, any of them may be selected unless the radius rule specifies how to resolve the tie.

A linear function attains its minimum over the projected hull at one of the $m$ projected points, so \algname{PVD} can select an update by comparing these candidates. After evaluating the gradient once, a fixed-radius update computes each point's distance from the current iterate and the corresponding linear-model value. This requires $m$ norm evaluations and $O(md)$ additional arithmetic operations for vector differences and inner products. For the usual $\ell_p$ norms, the full scan costs $O(md)$, in addition to the gradient evaluation.

\subsection{Three local regions}\label{sec:comparison-algorithms}\label{sec:projection-geometry}
We describe \algname{BGD}, \algname{FW}, and \algname{PVD} through the regions over which they minimize the linear model. For a point $x\in X$ and radius $t\ge0$, let $g\eqdef\nabla f(x)$ and define
\begin{equation}\label{eq:local}
 B(x,t)\eqdef\{z:\norm{z-x}\le t\},\qquad \RBrox(x,t)\eqdef X\cap B(x,t).
\end{equation}
The exact constrained \algname{BGD} step minimizes $\ip g{z-x}$ over $\RBrox(x,t)$. Following \citet{richtarik2026fw}, \algname{FW} approximates this region by contracting all supplied points toward $x$ by the same fraction. Its region is
\begin{equation*}
 \RFW(x,\gamma)\eqdef x+\gamma(X-x)\finalrel{\eqref{eq:problem}}{=}\operatorname{conv}\{x+\gamma(v_i-x):1\le i\le m\},
 \qquad \gamma=\min\{1,t/D\}.
\end{equation*}
In contrast, \algname{PVD} projects each supplied point onto the ball, adapting the fraction to its distance from $x$. For $t>0$, these projections are
\begin{equation}\label{eq:project}
 p_i(t)\eqdef x+\min\left\{1,\frac{t}{\norm{v_i-x}}\right\}(v_i-x),\qquad v_i\ne x,
\end{equation}
with $p_i(t)=x$ when $v_i=x$. The \algname{PVD} region and its selected point are
\begin{equation}\label{eq:select}
 \RPVD(x,t)\eqdef\operatorname{conv}\{p_i(t):1\le i\le m\},\qquad y_t\in\argmin_{p_i(t)}\ip g{p_i(t)-x}.
\end{equation}
At $t=0$, set every $p_i(0)=x$, so the iterate stays fixed. Figure~\ref{fig:three-methods} illustrates the three regions.

Algorithm~\ref{alg:projected-vertices} expresses the three updates in a common form by specifying their candidate sets. For \algname{FW} and \algname{PVD}, minimizing the linear model over the finite candidate set gives the same minimum value as minimizing over its convex hull. The point $p_i(t)$ stays on $[x,v_i]$ and is a nearest point in the ball under the chosen norm, as verified in Appendix~\ref{app:method-proofs}. When nearest points are not unique, the algorithm uses this radial projection.

\begin{algorithm}[H]
\caption{\algname{FW}, \algname{PVD}, and \algname{BGD}}\label{alg:projected-vertices}
\begin{algorithmic}[1]
\Require Supplied points $v_1,\ldots,v_m$, initial point $x_0\in X$, iteration budget $K\ge0$
\Require Method, radius rule, and chosen norm
\For{$k=0,\ldots,K-1$}
 \State Compute $g_k\gets\nabla f(x_k)$
 \State Choose $t_k\ge0$ using the radius rule, keeping any endpoint it selects
 \State For \algname{FW}, set $\gamma_k\gets\min\{1,t_k/D\}$
 \State $\displaystyle S_k\gets\begin{cases}
 {\color{ochre}\{x_k+\gamma_k(v_i-x_k):1\le i\le m\}},&{\color{ochre}\text{(\algname{FW})}},\\[2pt]
 {\color{jade}\{p_i(t_k):1\le i\le m\}},&{\color{jade}\text{(\algname{PVD}, with $x=x_k$)}},\\[2pt]
 {\color{blue!65!black}\RBrox(x_k,t_k)},&{\color{blue!65!black}\text{(\algname{BGD})}}.
 \end{cases}$
 \State Choose $x_{k+1}\in\argmin_{z\in S_k}\ip{g_k}{z-x_k}$, using the endpoint chosen above when available
\EndFor
\State \Return $x_K$
\end{algorithmic}
\end{algorithm}

The \algname{FW} branch gives the usual update $x_{k+1}=x_k+\gamma_k(s_k-x_k)$, where $s_k\in\argmin_{v_i}\ip{g_k}{v_i}$ and $t_k=\gamma_kD$. For line search, $\gamma_k$ is chosen along the segment toward $s_k$, and the tie-breaking rule uses this same vertex. The three branches share a linear-minimization form, but their computational costs differ. Exact \algname{BGD} solves a linear problem over $X\cap B(x_k,t_k)$, while \algname{PVD} compares the $m$ projected points. We focus on the \algname{PVD} branch from here on and refer to it as Algorithm~\ref{alg:projected-vertices}.

\begin{lemma}[Nested local regions]\label{lem:nesting}
Under \Cref{ass:hull}, for every $x\in X$, $t>0$, and $\gamma\in[0,1]$ with $\gamma\max_i\norm{v_i-x}\le t$,
\begin{equation}\label{eq:nesting}
 x\in \RPVD(x,t),\qquad \RFW(x,\gamma)\subseteq \RPVD(x,t)\subseteq \RBrox(x,t).
\end{equation}
\end{lemma}

Refer to Appendix~\ref{app:method-proofs} for the proof.
Define the global decrease $G\eqdef\max_i\ip g{x-v_i}$ and local decrease $M_t(x)\eqdef\max_{z\in \RBrox(x,t)}\ip g{x-z}$. For the \algname{PVD} point $y_t$ defined in \eqref{eq:select}, the lemma implies
\begin{equation}\label{eq:decrease}
 \gamma G\finalrel{\eqref{eq:nesting},\eqref{eq:select}}{\le} \ip g{x-y_t}\finalrel{\eqref{eq:nesting},\eqref{eq:select}}{\le} M_t(x).
\end{equation}
Figure~\ref{fig:three-methods} illustrates these inclusions and the resulting updates at the same point and radius, with $t=\gamma D$.

The projected points also give a derivative-free update: evaluate $f$ at each projected point and at the current iterate, then choose
\[
 x^+\in\argmin_{z\in\{x,p_1(t),\ldots,p_m(t)\}}f(z).
\]
Including $x$ ensures that the objective does not increase. The regions in Figure~\ref{fig:three-methods} are unchanged, but their inclusions compare minimum linear-model values, not the values of $f$ at the selected points. Unlike a linear function, $f$ may attain a smaller value between the projected points. Appendix~\ref{app:dfo} develops this variant, including its radius rules and convergence guarantees.

\begin{figure}[t]
\centering
\begin{minipage}[c]{.4\linewidth}\centering
\input{experiments/pentagon.tex}
\end{minipage}\hfill
\begin{minipage}[c]{.4\linewidth}\centering
\input{experiments/pentagon-gaps.tex}
\end{minipage}
\caption{Trajectories and objective errors for Example~\ref{ex:pentagon}. Ochre squares, teal circles, and blue triangles denote \algname{FW}, \algname{PVD}, and \algname{BGD}, respectively. The star marks the constrained minimizer $x_\star$, while $x_{\mathrm{unc}}=(3,0)$ is the unconstrained minimizer at the center of the gray objective contours. Arrows on the left indicate the first steps. Dashed arrows on the right mark errors below $10^{-12}$.}\label{fig:pentagon-trajectories}
\end{figure}
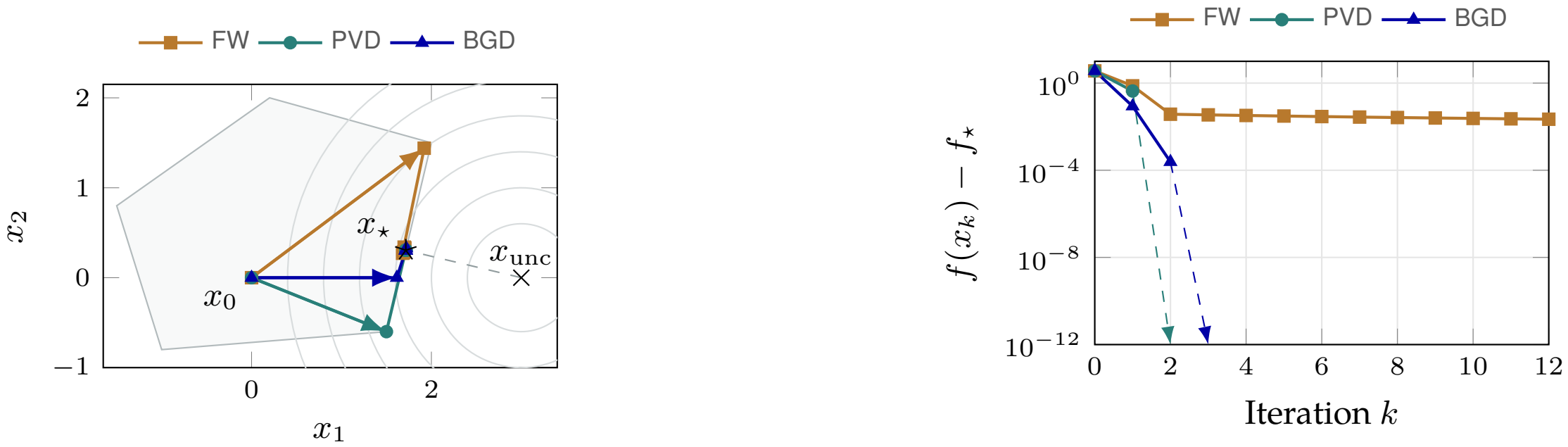

\Needspace{4\baselineskip}
\begin{example}[A quadratic on a pentagon]\label{ex:pentagon}
Consider $f(x)=\frac12\|x-(3,0)\|_2^2$ on
\[
 X=\operatorname{conv}\{(-1,-0.8),(1.5,-0.6),(2,1.5),(0.2,2),(-1.5,0.8)\},
\]
starting from $x_0=(0,0)$. The constrained minimizer is $x_\star\approx(1.716,0.306)$ on the boundary of $X$. We run twelve updates in the Euclidean norm. \algname{FW} uses exact line search, while \algname{PVD} and \algname{BGD} use the radius rule in Subsection~\ref{sec:algorithm-equivalence} with $L=1$, evaluated at their respective iterates.

Figure~\ref{fig:pentagon-trajectories} shows the resulting trajectories and objective errors. \algname{PVD} reaches an objective error below $10^{-12}$ in two updates and \algname{BGD} in three, while \algname{FW} has an objective error of $0.0220$ after twelve updates. The example illustrates how the different local regions lead to different convergence behavior on the same problem.
\end{example}

\subsection{Radius selection}\label{sec:algorithm-equivalence}
Although a fixed-radius update requires no smoothness constant, we use the following assumption to choose a radius that guarantees objective decrease.
\begin{assumption}[Smooth convex objective]\label{ass:smooth}
The function $f$ is differentiable on a neighborhood of $X$ and is convex and $L$-smooth on $X$, with known $L>0$, i.e., for all $x,z\in X$,
\begin{equation}\label{eq:smooth}
 f(x)+\ip{\nabla f(x)}{z-x}\le f(z)\le f(x)+\ip{\nabla f(x)}{z-x}+\frac L2\norm{z-x}^2.
\end{equation}
\end{assumption}
Under \Cref{ass:smooth}, we can choose the radius and update in two ways. Both use the bound $f(x)-f(z)\ge-\ip{\nabla f(x)}{z-x}-\frac L2\norm{z-x}^2$ to maximize a guaranteed objective decrease. Write $g=\nabla f(x)$ and define the following bound on $f(z)-f(x)$
\begin{equation}\label{eq:model}
 Q_x(z)\eqdef\ip g{z-x}+\frac L2\norm{z-x}^2.
\end{equation}

\paragraph{Fix a direction, choose the step.}
First fix a supplied point $v_i$ and optimize how far to move toward it along the closed segment $[x,v_i]$. Repeating this for all supplied points gives a best step for each direction. We compare their bounds on the objective change and choose the best point:
\begin{equation}\label{eq:intro-rule}
 x^+\in\argmin_{z\in\bigcup_i[x,v_i]}Q_x(z).
\end{equation}
Joint atom and step selection is classical in relaxed greedy approximation \citep{jones1992,barron1993} and Zhang's convex optimization rule \citep{zhang2003}. Here we minimize the smoothness-based bound $Q_x$, a scalar quadratic on each segment. The rules coincide when this bound equals the objective change.

For each supplied point $v_i$, writing $z=x+\beta(v_i-x)$ reduces the minimization to the scalar quadratic
\[
 \min_{0\le\beta\le1}\left\{\beta\ip g{v_i-x}+\frac L2\beta^2\norm{v_i-x}^2\right\}.
\]
Each scalar minimizer is the classical clipped short step \citep{pedregosa2020}, here optimized jointly over the supplied directions. The selected point determines the radius $t=\norm{x^+-x}$.

\paragraph{Fix a radius, choose the point.}
Instead, first fix a radius $t\ge0$, project all supplied points onto the ball, and select the projected point $y_t$ with the smallest linear-model value, as in \eqref{eq:select}. All candidates lie within distance $t$ of $x$, so we use the same curvature penalty $Lt^2/2$ for each. Smoothness then gives $f(x)-f(y_t)\ge\ip g{x-y_t}-\frac L2t^2$. The resulting guaranteed decrease is
\begin{equation}\label{eq:radius-certificate}
 \Psi_x(t)\eqdef-\min_{z\in \RPVD(x,t)}\ip g{z-x}-\frac L2t^2
 \finalrel{\eqref{eq:select}}{=} \max_i\ip g{x-p_i(t)}-\frac L2t^2,
\end{equation}
with $\RPVD(x,0)=\{x\}$. We compare this guaranteed decrease across radii, choose a radius maximizing $\Psi_x(t)$, and take its selected point as the update.

The first approach uses each candidate's actual step length in the squared-norm penalty, while the second uses the radius, which may be larger. The following theorem shows that optimizing either approach gives the same possible updates.

\Needspace{12\baselineskip}
\begin{theorem}[Equivalent updates]\label{thm:equivalence}
Under \Cref{ass:hull,ass:smooth}, fix $x\in X$. The function $\Psi_x$ attains its maximum on $[0,\infty)$, and
\begin{equation}\label{eq:equivalence}
 \max_{t\ge0}\Psi_x(t)=-\min_{z\in\bigcup_i[x,v_i]}Q_x(z).
\end{equation}
For every maximizing radius $t_\star$, each projected point minimizing the linear model solves \eqref{eq:intro-rule} and has distance $t_\star$ from $x$. Conversely, every solution of \eqref{eq:intro-rule} is a projected point that minimizes the linear model at the radius given by its distance from $x$, and that radius maximizes $\Psi_x$. The maximum of $\Psi_x$ is zero if and only if $x$ is optimal, in which case the unique maximizing radius is zero. Every resulting update satisfies $f(x^+)\le f(x)$.
\end{theorem}
Thus, choosing the radius in Algorithm~\ref{alg:projected-vertices} to maximize $\Psi_x$ implements the update \eqref{eq:intro-rule}.
Refer to Appendix~\ref{app:method-proofs} for the proof and an example showing how combining tied projected points can change the update. Algorithm~\ref{alg:vertex-scan} in Subsection~\ref{app:scan-implementation} implements the \algname{PVD} update in Algorithm~\ref{alg:projected-vertices} with the radius rule $t\in\argmax_{s\ge0}\Psi_x(s)$. It computes the update directly by minimizing the bound on the objective change along each segment and selecting the best point, without a separate search over radii. This implementation has the same computational cost as a fixed-radius \algname{PVD} update.

The convergence analysis requires only the smoothness upper bound along segments joining the current iterate to the supplied points. Appendix~\ref{app:objective-proofs} develops this weaker assumption and a radius rule allowing a different smoothness constant for each supplied point. Appendix~\ref{app:sharp} refines the resulting bounds on the objective error using weighted smoothness information from a convex representation of the solution. In the following sections, we study update \eqref{eq:intro-rule}, which uses a single smoothness constant $L$.

In Euclidean geometry, update \eqref{eq:intro-rule} can be expressed within the nearest-extreme-point framework of \citet{garberwolf} when the supplied points are extreme points of $X$ and the initial point is a vertex. The step fraction selected by our scan serves as both the oracle parameter and the final step size in that framework. Appendix~\ref{app:related} derives this connection and compares the update rules and convergence guarantees, including those of away-step methods.

\section{Comparison with Frank--Wolfe}\label{sec:separation}
We construct a simplex example where \algname{PVD} requires fewer updates than ordinary \algname{FW}, even with exact line search.

\begin{example}[A simplex]\label{ex:simplex}
Fix an integer $d\ge2$. Let $e_1,\ldots,e_d$ be the coordinate vectors and $\boldsymbol1\in\R^d$ the all-ones vector. Supply exactly the $d+1$ vertices
\begin{equation}\label{eq:sep-vertices}
 v_0\eqdef0,\qquad v_i\eqdef e_i-\frac1{2d}\boldsymbol1\ (1\le i\le d),\qquad X\eqdef\operatorname{conv}\{v_0,\ldots,v_d\}.
\end{equation}
On this simplex, start both methods at $x_0=v_1$ and minimize
\begin{equation}\label{eq:sep-objective}
 f(x)\eqdef\frac12\norm{x}_2^2+\frac1{2d}(\boldsymbol1^\top x)^2+\frac1{4d}\boldsymbol1^\top x.
\end{equation}
The unique minimizer is the supplied vertex $0$. The strong convexity constant $\mu=1$, smoothness constant $L=2$, and diameter $D=\sqrt2$ are independent of $d$. We write $\Delta_k\eqdef f(x_k)-f(0)$, with superscripts $\mathrm{PVD}$ and $\mathrm{FW}$ identifying the method.
\end{example}

\begin{theorem}[Iteration separation]\label{thm:separation}
For Example~\ref{ex:simplex}, rule \eqref{eq:intro-rule} with $L=2$ and any minimizing choice satisfies, for every $k\ge0$,
\begin{equation}\label{eq:sep-adaptive-rate}
 \Delta_k^{\mathrm{PVD}}\le2^{-k}\left(\frac12-\frac1{8d}\right).
\end{equation}
Ordinary \algname{FW} with a vertex-valued linear oracle at the current gradient satisfies, for every choice of fractions in $[0,1]$, every vertex tie resolution, and every $0\le k\le d-1$,
\begin{equation}\label{eq:sep-fw-lower}
 \Delta_k^{\mathrm{FW}}\ge\frac1{2(k+1)}-\frac1{8d}.
\end{equation}
To achieve objective error $f(x_k)-f(0)\le\varepsilon_d\eqdef1/(8d)$, \algname{PVD} therefore needs at most $\lceil\log_2(4d-1)\rceil$ updates, whereas ordinary \algname{FW} needs at least $d$. With exact line search, equality holds in \eqref{eq:sep-fw-lower}, and \algname{FW} reaches the minimizer on update $d$.
\end{theorem}
This comparison builds on classical sparsity lower bounds \citep{jaggi,garber2020} and earlier separations between \algname{FW}-type and nearest-extreme-point methods \citep{garberwolf}. The lower bounds in \citep{garber2020,garberwolf} allow adversarial choices among tied oracle minimizers, whereas Theorem~\ref{thm:separation} holds for every minimizing vertex choice.

The iteration gap arises because the ordinary linear oracle cannot select the minimizer $0$ until all nonzero vertices have entered the iterate's convex representation. \algname{PVD}, by contrast, evaluates the quadratic model along the segment toward $0$ at every update. Refer to Appendix~\ref{app:separation} for the proof and a variant obtained by removing the rank-one quadratic term in \eqref{eq:sep-objective}. In that variant, the objective has condition number one, \algname{PVD} reaches the minimizer in one update, and \algname{FW} with exact line search still requires $d$ updates to reach the same accuracy. Appendix~\ref{app:geometric-separation} extends the construction to pyramids and products of simplices, with this example as a special case having the same constants and trajectories. Appendix~\ref{app:bgd-experiment} illustrates these iteration bounds numerically and compares \algname{PVD} with exact \algname{BGD} on the same simplex.

\section{Convergence analysis}\label{sec:objective-convergence}
In this section, we first bound the objective error using the spread of points representing a minimizer and the size of the initial sublevel set. Under strong convexity, we then establish linear convergence when a subset of supplied points surrounds the solution. These results yield a comparison with \algname{FW} even when the minimizer is not supplied. Finally, a quadratic example shows that the dependence on solution geometry is necessary.

\subsection{Convex convergence without the global diameter}\label{sec:diameter-free}
\begin{definition}[Representation variance]\label{def:representation-variance}
For any minimizer $x_\star$, its minimum representation variance is
\begin{equation}\label{eq:variance}
 V_\star\eqdef\min\left\{\sum_i\lambda_i\norm{v_i-x_\star}^2:\lambda_i\ge0,\ \sum_i\lambda_i=1,\ \sum_i\lambda_i v_i=x_\star\right\}.
\end{equation}
\end{definition}
In Hilbert space, the representation-weighted squared distance appears in the classical greedy approximation analysis \citep{barron1993}. Here we minimize it over representations and use it for smooth convex objectives in any norm. The minimum is attained and is zero exactly when $x_\star$ is supplied. Fix such a minimizer and define the initial sublevel set and its radius about $x_\star$ by
\begin{equation}\label{eq:level-radius}
 \mathcal L_0\eqdef\{x\in X:f(x)\le f(x_0)\},\qquad R_0\eqdef\max_{x\in\mathcal L_0}\norm{x-x_\star}.
\end{equation}
We emphasize that the \algname{PVD} update \eqref{eq:intro-rule} requires neither the diameter $D$ nor a minimizer $x_\star$. The quantities $V_\star$ and $R_0$ describe its convergence and need not be computed to run the method.

\begin{proposition}[Convex convergence]\label{prop:convex}
Under \Cref{ass:hull,ass:smooth}, let $\rho=1$ if the chosen norm is induced by an inner product and $\rho=2$ otherwise. Then the iterates of rule \eqref{eq:intro-rule} satisfy both of the following bounds for every $k\ge1$:
\begin{align}
 \Delta_k&\le\frac{2LD^2}{k+2},\label{eq:baseline}\\
 \Delta_k&\le\frac{2\rho L(R_0^2+V_\star)}{k+2}.\label{eq:diameter-free}
\end{align}
\end{proposition}
To prove \eqref{eq:diameter-free}, we average the bounds on the objective change along the segments using the weights of a convex representation of $x_\star$ that attains $V_\star$ in \eqref{eq:variance}. Comparing the chosen update with steps of fraction $\beta\in[0,1]$ toward these points gives, for every $k\ge0$,
\begin{equation}\label{eq:averaged-main}
 \Delta_{k+1}\finalrel{\eqref{eq:intro-rule},\eqref{eq:smooth},\eqref{eq:variance}}{\le}
 (1-\beta)\Delta_k+\frac{\rho L\beta^2}{2}\bigl(\norm{x_k-x_\star}^2+V_\star\bigr).
\end{equation}
Since the objective does not increase, every iterate remains in $\mathcal L_0$, so $\norm{x_k-x_\star}\le R_0$. Substituting this bound into \eqref{eq:averaged-main} and choosing $\beta_k=2/(k+2)$ yields \eqref{eq:diameter-free}. See Subsection~\ref{app:diameter-free-proof} for the full proof.

Bound~\eqref{eq:diameter-free} depends on $R_0$ and $V_\star$ rather than the diameter of the entire feasible set. It can therefore remain unchanged when distant supplied points increase $D$ without changing these two quantities. For a comparison with the diameter-independent bounds of \citet{garberwolf}, see Subsection~\ref{app:gw-diameter}.

\subsection{Strongly convex objectives}
We now connect the quality of the local approximation directly to convergence.
\begin{assumption}[Strong convexity]\label{ass:strong}
For some $\mu>0$, every $x,z\in X$ satisfy
\begin{equation}\label{eq:strong}
 f(z)\ge f(x)+\ip{\nabla f(x)}{z-x}+\frac\mu2\norm{z-x}^2.
\end{equation}
\end{assumption}
Strong convexity and smoothness bound the same objective change from below and above. Comparing \eqref{eq:strong} with \eqref{eq:smooth} at distinct feasible points therefore gives $\mu\le L$. Strong convexity makes the minimizer $x_\star$ unique and bounds the linear-model decrease along the direction $x_\star-x$. A point in the projected hull along this direction serves as a reference point: the minimum linear-model value over the hull cannot exceed the value at that point. We therefore measure how much of the segment toward $x_\star$ lies in the projected hull. For $x\ne x_\star$, define
\begin{equation}\label{eq:coverage}
 \eta(x)\eqdef\max\{\eta\in[0,1]:x+\eta(x_\star-x)\in\RPVD(x,\norm{x-x_\star})\}.
\end{equation}
The maximum is attained and is positive. We use $\eta(x)$ to bound progress toward the solution, but the algorithm does not need to evaluate it. As we will see, a positive lower bound on $\eta(x)$ that holds for all iterates gives a uniform linear convergence rate. One way to obtain such a bound is to find a subset of supplied points whose convex hull contains a ball around $x_\star$. Let $I\subseteq\{1,\ldots,m\}$ index this subset and let $E=\operatorname{span}(X-x_\star)$, with $\dim E>0$, describe the directions in the affine hull of $X$. Suppose that, for some $\delta>0$,
\begin{equation}\label{eq:covering-subset}
 x_\star+\{h\in E:\norm{h}\le\delta\}\subseteq\operatorname{conv}\{v_i:i\in I\},
 \qquad B\eqdef\max_{i\in I}\norm{v_i-x_\star}.
\end{equation}
The radius $\delta$ measures how far this subset surrounds $x_\star$ within the affine hull, while $B$ is the distance to its farthest point.

\begin{theorem}[Linear convergence]\label{thm:coverage}
Under \Cref{ass:hull,ass:smooth,ass:strong}, every update of \eqref{eq:intro-rule} with $x_k\ne x_\star$ satisfies
\begin{equation}\label{eq:coverage-rate}
 \Delta_{k+1}\le\left(1-\frac\mu L\eta(x_k)^2\right)\Delta_k.
\end{equation}
If \eqref{eq:covering-subset} holds, then $\eta(x)\ge(\norm{x-x_\star}+\delta)/(\norm{x-x_\star}+B)\ge\delta/B$ for every $x\in X\setminus\{x_\star\}$. Consequently, for every $k\ge0$,
\begin{equation}\label{eq:coverage-linear}
 \Delta_k\finalrel{\eqref{eq:coverage-rate}}{\le}\left(1-\frac{\mu\delta^2}{LB^2}\right)^k\Delta_0.
\end{equation}
If $x_\star$ is one of the supplied points, then $\eta(x)=1$ for every $x\ne x_\star$, and $\Delta_k\le(1-\mu/L)^k\Delta_0$ for every $k\ge0$.
\end{theorem}
These guarantees require no knowledge of $x_\star$, $I$, $\delta$, or $B$ when running the algorithm. The proof uses a reference point on the segment toward $x_\star$. For every $0<t\le\norm{x-x_\star}$, the projected hull contains the point $x+\eta(x)\frac{t}{\norm{x-x_\star}}(x_\star-x)\in\RPVD(x,t)$. Evaluating the linear model at this point gives a lower bound on the guaranteed decrease $\Psi_x(t)$. Strong convexity and the choice $t=\eta(x)\mu\norm{x-x_\star}/L$ then yield \eqref{eq:coverage-rate}. See Subsection~\ref{app:coverage-proof} for the proof. Further convergence bounds based on convex representations of the solution appear in Subsection~\ref{app:representation-rate}. Appendix~\ref{app:sharp} refines these bounds using weighted smoothness information.

Classical interior-solution results give linear convergence of ordinary \algname{FW} \citep{guelat1986,lacostejaggi2014}. Bound~\eqref{eq:coverage-linear} depends on the surrounding subset through $\delta/B$. Adding vertices outside this subset leaves the bound unchanged, provided the affine hull, $L$, and $\mu$ remain the same. The example in Theorem~\ref{thm:unsupplied-separation} illustrates this distinction.

\paragraph{Comparison with \algname{FW}.}
The comparison in Section~\ref{sec:separation} uses a minimizer that is one of the supplied vertices. We now show that \algname{PVD} can also require fewer updates than ordinary \algname{FW} with exact line search when the minimizer lies in the interior and is not supplied. Theorem~\ref{thm:unsupplied-separation} constructs a family of three-dimensional problems for which \algname{PVD} reaches the same prescribed accuracy in one update, while the number of \algname{FW} updates grows without bound as two vertices move farther away.
\begin{theorem}[Separation in three dimensions]\label{thm:unsupplied-separation}
For $R\ge16$, supply exactly the seven vertices
\begin{equation}\label{eq:unsupplied-polytope}
 \mathcal A_R\eqdef\{(0,1,0)\}\cup\{(s/2,-1/2,t/2):s,t\in\{-1,1\}\}\cup\{(\pm R,-1,0)\},
\end{equation}
set $X_R=\operatorname{conv}\mathcal A_R$, and minimize $f(x)=\tfrac{1}{2}\norm{x}_2^2$ from $x_0=(0,1,0)$. All seven points are extreme, $L=\mu=1$, and $x_\star=0$ is interior and unsupplied. With $L=1$, every \algname{PVD} minimizing choice satisfies $\Delta_k^{\mathrm{PVD}}\le(1/2)(9/10)^k$ and $\Delta_1^{\mathrm{PVD}}=1/11$.
To achieve $\Delta_k\le1/4$, ordinary \algname{FW} with a vertex-valued linear oracle and exact line search requires more than $R^2/32$ updates for either choice of the initially tied vertices, whereas \algname{PVD} requires exactly one update.
\end{theorem}
The theorem shows that the iteration advantage of \algname{PVD} can grow with $R$ even though the dimension, number of vertices, objective, and required accuracy remain fixed. Here the minimizer lies in the interior and is not one of the supplied points. The five nearby vertices give a convergence bound for \algname{PVD} that is independent of $R$, while the distant vertices slow down \algname{FW}. See Subsection~\ref{app:unsupplied-separation-proof} for the proof and Subsection~\ref{app:gw-diameter} for the comparison with the Garber--Wolf method.

\subsection{Sharpness of the convergence bound}\label{sec:diameter-lower}
We now show that the dependence on $V_\star$ in bound~\eqref{eq:diameter-free} is necessary. On the following quadratic example, both \algname{PVD} and ordinary \algname{FW} have objective error asymptotic to $V_\star/(8k)$, with conditioning and initial error independent of $V_\star$.
\Needspace{11\baselineskip}
\begin{theorem}[Matching lower bound]\label{thm:diameter-lower}
For any $R>1$, consider minimizing $f(u,y)\eqdef\frac12(u^2+y^2)$ over $X_R\eqdef\operatorname{conv}\{(-R,0),(R,0),(0,1)\}$, starting from $x_0=(0,1)$ and using the Euclidean norm. The minimizer $x_\star=0$ is not a supplied vertex, and $L=\mu=1$, $R_0=1$, $\Delta_0=1/2$, and $V_\star=R^2$. The \algname{PVD} update~\eqref{eq:intro-rule} with $L=1$ satisfies
\begin{equation}\label{eq:diameter-lower-limit}
 \lim_{k\to\infty}k\Delta_k=\frac{V_\star}{8}.
\end{equation}
To achieve $\Delta_k\le1/4$, it requires $k\ge1+(R^2-1)^2/(4R^2)$ updates. Ordinary \algname{FW} with exact line search produces the same iterates when both methods make the same choice at the initial tie.
\end{theorem}
Slow convergence of \algname{FW} on polytopes is classical \citep{canoncullum1968}. Here the exact asymptotic error shows that the $V_\star/k$ dependence in bound~\eqref{eq:diameter-free} is sharp up to absolute constants for both methods. Increasing $R$ slows convergence even though the objective, initial point, and initial error stay fixed. This occurs with just three vertices in two dimensions. See Subsection~\ref{app:diameter-lower-proof} for the proof. Here the solution lies on an edge, which away-step and corrective methods can exploit, whereas the \algname{PVD} and ordinary \algname{FW} updates above converge at a $1/k$ rate.

\section*{Acknowledgments}
This work was supported by funding from King Abdullah University of Science and Technology (KAUST):
i) KAUST Baseline Research Scheme, and 
ii) Competitive Research Grant (CRG) Program (award no.\ 6460).

\clearpage
\pdfbookmark[1]{References}{references}

\input{main.bbl}
\appendix

\section{Organization of the appendices}\label{app:roadmap}
The appendices provide proofs, comparisons with related methods, and extensions of the projected-vertex construction. The guide below identifies the results developed in each part.

\begin{description}
\item[Appendix~\ref{app:method-proofs}: implementation and geometry.]
We give an exact implementation of the radius rule in Subsection~\ref{sec:algorithm-equivalence} as Algorithm~\ref{alg:vertex-scan}. We prove the nested regions in Lemma~\ref{lem:nesting} and the equivalence between radius selection and segment-model minimization in Theorem~\ref{thm:equivalence}.
\item[Appendix~\ref{app:simplex-coordinates}: vertex updates in simplex coordinates.]
We use barycentric coordinates to explain the vertex updates, their relation to greedy selection, and the role of solution representations in the analysis.
\item[Appendix~\ref{app:separation}: proof of the simplex comparison.]
We prove the iteration bounds for \algname{PVD} and ordinary \algname{FW} in Theorem~\ref{thm:separation} and derive the exact-line-search trajectory. We also analyze a one-update variant in Example~\ref{ex:one-update-variant}.
\item[Appendix~\ref{app:bgd-experiment}: simplex experiments.]
We compare \algname{PVD}, ordinary \algname{FW}, and exact \algname{BGD} on the simplex example and provide the numerical results (Figure~\ref{fig:convergence} and Table~\ref{tab:experiments}) and the local \algname{BGD} solver.
\item[Appendix~\ref{app:geometric-separation}: extending the simplex comparison.]
The simplex comparison is extended to pyramids and products of simplices through a geometric criterion (Theorem~\ref{thm:geometric-separation} and Proposition~\ref{prop:product-separation}). Vertex perturbations and affine transformations are also analyzed (Proposition~\ref{prop:perturbed-separation} and Subsection~\ref{app:affine}).
\item[Appendix~\ref{app:objective-proofs}: convergence proofs.]
We prove the convex and strongly convex bounds (Proposition~\ref{prop:convex} and Theorems~\ref{thm:coverage} and \ref{thm:rates}), the comparison with an unsupplied minimizer (Theorem~\ref{thm:unsupplied-separation}), and the matching lower bound (Theorem~\ref{thm:diameter-lower}). We then extend the radius rule to allow a separate smoothness constant for each supplied point and establish its guarantees in Proposition~\ref{prop:individual-radius}.
\item[Appendix~\ref{app:sharp}: convergence bounds using weighted smoothness.]
We further refine the convergence bounds by weighting effective coefficients according to a convex representation of the solution. Each coefficient bounds the smallest smoothness constant among eligible endpoints at the relevant radii (Theorem~\ref{thm:sharp-rates}). Corollary~\ref{cor:weighted-improvement} compares them with the bounds using a single constant, and the examples in Subsection~\ref{app:weighted-examples} demonstrate strict improvement.
\item[Appendix~\ref{app:related}: connections to prior methods.]
We connect the update to Garber--Wolf through its nearest-extreme-point interpretation (equation~\eqref{eq:nepembed}). We also identify shared convergence bounds (Propositions~\ref{prop:shared} and \ref{prop:gw-diameter}) and differences from away-step methods (Subsection~\ref{app:away}).
\item[Appendix~\ref{app:dfo}: derivative-free optimization.]
A derivative-free variant based on function-value polling is developed (Algorithm~\ref{alg:dfo}). We analyze prescribed and adaptive radii (Theorems~\ref{thm:dfo-schedule}, \ref{thm:dfo-adaptive}, and \ref{thm:dfo-linear}), comparisons with \algname{SDS} and \algname{BLDS-SIMPLEX} \citep{pernini2026direct} (Subsection~\ref{app:dfo-sds} and Theorem~\ref{thm:blds-convex}), and a limitation of monotone forward updates (Proposition~\ref{prop:dfo-obstruction}).
\item[Appendix~\ref{app:design}: optimal experimental design.]
We apply the theory to regularized experimental design (Proposition~\ref{prop:design-rates}). We examine vertex selection and the effect of the smoothness bound through exact examples and numerical comparisons (Propositions~\ref{prop:design-classical} and \ref{prop:design-example}, Figure~\ref{fig:design-convergence}, and Table~\ref{tab:design-probe}).
\item[Appendix~\ref{sec:limitations}: limitations of endpoint updates.]
We show that objective descent need not reduce distance to the solution (Example~\ref{ex:distance-increase}) and construct a sublinear trajectory (Theorem~\ref{thm:slow}). For a quadratic objective on a fixed tetrahedron, Theorem~\ref{thm:all-radii} shows that \algname{PVD} cannot converge linearly under any radius rule when each update selects one projected endpoint.
\item[Appendix~\ref{app:compact}: compact generating sets.]
We extend the method from a finite list of supplied points to a compact generating set. When the required optimization problems can be solved exactly, Theorems~\ref{thm:compact-equivalence} and \ref{thm:compact-rates} extend the geometry and convergence results. Proposition~\ref{prop:compact-individual} extends the individual-smoothness and weighted bounds under continuity of the individual coefficients.
\item[Appendix~\ref{app:notation}: notation.]
The main symbols and their definitions are collected in a reference table.
\end{description}

\section{Implementation and geometry}\label{app:method-proofs}
We first derive the vertex scan in Algorithm~\ref{alg:vertex-scan}, then prove Lemma~\ref{lem:nesting} and Theorem~\ref{thm:equivalence} on the local regions and radius selection.

\subsection{Vertex scan}\label{app:scan-implementation}
We implement \eqref{eq:intro-rule} by scanning the supplied points. For this derivation, let $d_i\eqdef\norm{v_i-x}$ be the distance to $v_i$, let $a_i\eqdef\ip g{x-v_i}$ be the linear-model decrease for the full step toward it, and write $q_i(\beta)\eqdef-\beta a_i+\frac L2\beta^2d_i^2$. On each segment, the model is a scalar quadratic:
\begin{equation*}
 Q_x\bigl(x+\beta(v_i-x)\bigr)\finalrel{\eqref{eq:model}}{=} q_i(\beta)\qquad(0\le\beta\le1).
\end{equation*}
For $d_i>0$, its exact minimizing fraction and resulting decrease are
\begin{equation}\label{eq:beta}
 \beta_i\eqdef\min\left\{1,\frac{\max\{a_i,0\}}{Ld_i^2}\right\},\qquad
 G_i\eqdef\beta_i a_i-\frac L2\beta_i^2d_i^2,
\end{equation}
and we set $\beta_i=G_i=0$ if $d_i=0$. Comparing the segment minima gives
\begin{equation}\label{eq:scan-identity}
 \min_{z\in\bigcup_i[x,v_i]}Q_x(z)
 \finalrel{\eqref{eq:model}}{=} \min_i\min_{0\le\beta\le1}q_i(\beta)
 \finalrel{\eqref{eq:beta}}{=} -\max_i G_i.
\end{equation}
Choosing an index with the largest model decrease and taking its minimizing fraction therefore solves \eqref{eq:intro-rule}:
\begin{equation}\label{eq:update}
 i^\circ\in\argmax_i G_i,\qquad x_{k+1}\eqdef x_k+\beta_{i^\circ}(v_{i^\circ}-x_k),
\end{equation}
with the quantities evaluated at $x=x_k$. The corresponding maximizing radius is
\begin{equation}\label{eq:radius}
 t_\star\eqdef\beta_{i^\circ}d_{i^\circ},\qquad i^\circ\in\argmax_i G_i.
\end{equation}
These formulas give Algorithm~\ref{alg:vertex-scan}. It implements \eqref{eq:intro-rule}, equivalently Algorithm~\ref{alg:projected-vertices} with the radius maximizing \eqref{eq:radius-certificate}. The scan uses one gradient evaluation, $m$ norm evaluations, and $O(md)$ additional arithmetic operations. When each norm evaluation costs $O(d)$, the scan therefore costs $O(md)$ in addition to the gradient evaluation.

If $v_i=x_k$, the segment $[x_k,v_i]$ contains only the current iterate, so it offers no decrease and is skipped. If several candidates give the same largest positive decrease, the pseudocode chooses the first one encountered. Any of these tied candidates may be chosen.

The scan stops when every $G_i$ is zero, meaning that no segment offers a decrease in the segment model. This implies $a_i\le0$ for every $i$, because $a_i>0$ would make $q_i(\beta)<0$ for a sufficiently small positive step. Thus $\ip{\nabla f(x_k)}{v_i-x_k}\ge0$ for all supplied points, which by convexity implies that $x_k$ minimizes $f$ over $X$.

\begin{algorithm}[H]
\caption{\algname{PVD} with optimized radius}\label{alg:vertex-scan}
\begin{algorithmic}[1]
\Require Supplied points $v_1,\ldots,v_m$, $x_0\in X$, smoothness bound $L>0$, integer budget $K\ge0$
\Require Access to $\nabla f(x)$ for $x\in X$ and evaluations of the chosen norm
\For{$k=0,\ldots,K-1$}
 \State $g\gets\nabla f(x_k)$: $G_{\rm best}\gets0$
 \For{$i=1,\ldots,m$}
  \State $d_i\gets\norm{v_i-x_k}$
  \If{$d_i>0$}
   \State $a_i\gets\ip g{x_k-v_i}$: $\beta_i\gets\min\{1,\max\{a_i,0\}/(Ld_i^2)\}$
   \State $G_i\gets\beta_i a_i-(L/2)\beta_i^2d_i^2$
   \If{$G_i>G_{\rm best}$}
    \State $(G_{\rm best},i^\circ,\beta^\circ)\gets(G_i,i,\beta_i)$
   \EndIf
  \EndIf
 \EndFor
 \If{$G_{\rm best}=0$}
  \State \Return $x_k$ \Comment{Minimizer over $X$}
 \EndIf
 \State $t_k\gets\beta^\circ\norm{v_{i^\circ}-x_k}$ \Comment{Corresponding ball radius}
 \State $x_{k+1}\gets x_k+\beta^\circ(v_{i^\circ}-x_k)$
\EndFor
\State \Return $x_K$
\end{algorithmic}
\end{algorithm}

\paragraph{Relation to \algname{ProjGD} in the Euclidean case.} The Euclidean norm gives a geometric interpretation of this scan. First consider the gradient step $x-g/L$. Minimizing the quadratic model is equivalent to finding the closest point to this step among all segments $[x,v_i]$. \algname{PVD} therefore restricts the search to these segments, whereas projected gradient descent searches over all of $X$. For other norms, the scan still minimizes the model in \eqref{eq:intro-rule}, but this closest-point interpretation need not hold.

\subsection{Geometry and radius selection}
We first justify calling $p_i(t)$ a projection onto $B(x,t)$ under the chosen norm. If $v_i$ is inside the ball, then $p_i(t)=v_i$. Otherwise, $p_i(t)$ is the point where the segment from $x$ to $v_i$ meets the boundary of the ball. This point is closest to $v_i$ among all points in the ball. Indeed, the reverse triangle inequality gives, for every $z\in B(x,t)$,
\begin{equation*}
 \begin{aligned}
 \norm{v_i-z}&\ge\max\{\norm{v_i-x}-\norm{z-x},0\}\\
 &\ge\max\{\norm{v_i-x}-t,0\}
 \finalrel{\eqref{eq:project}}{=} \norm{v_i-p_i(t)}.
 \end{aligned}
\end{equation*}
Thus $p_i(t)$ attains the smallest possible distance to $v_i$. For some norms, other points in the ball may attain the same distance. \algname{PVD} always chooses $p_i(t)$ on $[x,v_i]$, so the update stays on a segment toward a supplied point.

\begin{proof}[Proof of Lemma~\ref{lem:nesting}]
Every projected point $p_i(t)$ belongs to both $[x,v_i]\subseteq X$ and $B(x,t)$. Since $X\cap B(x,t)$ is convex, taking their convex hull gives
\[
 \RPVD(x,t)\finalrel{\eqref{eq:select}}{=}\operatorname{conv}\{p_i(t):1\le i\le m\}
 \finalrel{\eqref{eq:project}}{\subseteq} X\cap B(x,t)\finalrel{\eqref{eq:local}}{=}\RBrox(x,t).
\]
Next, we show that $x$ itself belongs to $\RPVD(x,t)$. Choose a representation $x=\sum_i\lambda_i v_i$ with $\lambda_i\ge0$ and $\sum_i\lambda_i=1$. Write $p_i(t)=x+\alpha_i(t)(v_i-x)$, where $\alpha_i(t)=\min\{1,t/\norm{v_i-x}\}$ when $v_i\ne x$, and $\alpha_i(t)=1$ when $v_i=x$. Because $t>0$, all these fractions are positive. We adjust the original weights by setting $Z\eqdef\sum_i\lambda_i/\alpha_i(t)$ and $\widetilde{\lambda}_i\eqdef\lambda_i/(Z\alpha_i(t))$. These weights satisfy $\widetilde{\lambda}_i\ge0$ and $\sum_i\widetilde{\lambda}_i=1$, and
\[
 \sum_i\widetilde{\lambda}_i p_i(t)
 \finalrel{\eqref{eq:project}}{=}x+\frac1Z\sum_i\lambda_i(v_i-x)=x.
\]
Thus $x$ is a convex combination of the projected points, so $x\in\RPVD(x,t)$.

Finally, the assumptions $\gamma\le1$ and $\gamma\max_i\norm{v_i-x}\le t$ imply $0\le\gamma\le\alpha_i(t)$ for every $i$. Each \algname{FW} candidate is therefore a convex combination of $x$ and $p_i(t)$:
\[
 x+\gamma(v_i-x)
 \finalrel{\eqref{eq:project}}{=}\left(1-\frac\gamma{\alpha_i(t)}\right)x
 +\frac\gamma{\alpha_i(t)}p_i(t)\in\RPVD(x,t).
\]
Taking the convex hull of these candidates yields $\RFW(x,\gamma)\subseteq\RPVD(x,t)$, completing the proof.
\end{proof}

\begin{proof}[Proof of Theorem~\ref{thm:equivalence}]
We first bound $\Psi_x(t)$ for every radius, then show that each minimizer of the segment model attains this bound at its step length. Since $Q_x$ is continuous and $\bigcup_i[x,v_i]$ is compact, the minimum
\begin{equation*}
 m_x\eqdef\min_{z\in\bigcup_i[x,v_i]}Q_x(z)
 \finalrel{\eqref{eq:scan-identity}}{=}-\max_i G_i\le0
\end{equation*}
exists, where the equality follows from \eqref{eq:scan-identity} and the inequality from $Q_x(x)=0$. For every $t\ge0$, each $p_i(t)$ lies on a segment $[x,v_i]$ and satisfies $\norm{p_i(t)-x}\le t$. Hence
\begin{equation}\label{eq:certificate-upper}
 \Psi_x(t)\finalrel{\eqref{eq:radius-certificate}}{=}\max_i\left\{-\ip g{p_i(t)-x}-\frac L2t^2\right\}
 \finalrel{\eqref{eq:model},\eqref{eq:project}}{\le}\max_i\{-Q_x(p_i(t))\}\le-m_x.
\end{equation}

Now take any minimizer $z$ of the segment model and set $t_z\eqdef\norm{z-x}$. If $z=x$, then $z=p_i(0)$ for every $i$. Otherwise, $z=x+\beta(v_i-x)$ for some $i$ and $\beta\in(0,1]$, so $t_z=\beta\norm{v_i-x}$ and $z=p_i(t_z)$ by \eqref{eq:project}. Thus $z$ is a projected candidate at radius $t_z$, giving
\begin{equation}\label{eq:certificate-attainment}
 \Psi_x(t_z)\finalrel{\eqref{eq:radius-certificate},\eqref{eq:project}}{\ge}\ip g{x-z}-\frac L2t_z^2\finalrel{\eqref{eq:model}}{=}-Q_x(z)=-m_x.
\end{equation}
Together with \eqref{eq:certificate-upper}, this proves that $\Psi_x$ attains its maximum and establishes \eqref{eq:equivalence}. Equality in \eqref{eq:certificate-attainment} also shows that $z$ minimizes the linear model among the projected candidates at $t_z$. Therefore every solution of \eqref{eq:intro-rule} can be obtained by maximizing $\Psi_x$ and choosing a projected point that minimizes the linear model.

Conversely, let $t_\star$ maximize $\Psi_x$, and choose any projected point $y$ that minimizes the linear model at this radius. Since $y$ lies on a vertex segment and $\norm{y-x}\le t_\star$,
\begin{equation*}
 m_x\finalrel{\eqref{eq:intro-rule}}{\le} Q_x(y)\finalrel{\eqref{eq:model},\eqref{eq:project}}{\le}\ip g{y-x}+\frac L2t_\star^2
 \finalrel{\eqref{eq:select},\eqref{eq:radius-certificate}}{=}-\Psi_x(t_\star)\finalrel{\eqref{eq:certificate-upper},\eqref{eq:certificate-attainment}}{=}m_x.
\end{equation*}
Both inequalities must be equalities. The first gives $Q_x(y)=m_x$, so $y$ solves \eqref{eq:intro-rule}. The second gives $\norm{y-x}=t_\star$, since $L>0$. This argument applies to every maximizing radius and every tied projected candidate. In particular, the scan in \eqref{eq:beta}--\eqref{eq:update} returns a segment-model minimizer, and its step length \eqref{eq:radius} maximizes $\Psi_x$.

It remains to characterize when the maximum is zero. If $\max_i G_i=0$, then $a_i\le0$ for every $i$, because a positive $a_i$ would give $q_i(\beta)<0$ for a sufficiently small positive $\beta$. Thus $\ip g{v_i-x}\ge0$ for every supplied point, and hence $\ip g{z-x}\ge0$ for every $z\in X$. Convexity implies that $x$ is optimal. Conversely, optimality implies these inequalities and therefore $G_i=0$ for every $i$. At an optimum, $Q_x(z)>0$ for every $z\ne x$ on the segments, because its linear term is nonnegative and $L>0$. Hence $x$ is the unique segment-model minimizer. The identity $\norm{y-x}=t_\star$ then implies that zero is the only maximizing radius.

Finally, smoothness and the model-minimizing property give
\begin{equation}\label{eq:master}
 f(x^+)\finalrel{\eqref{eq:smooth},\eqref{eq:intro-rule}}{\le} f(x)+m_x
 \finalrel{\eqref{eq:scan-identity}}{=}f(x)+\min_{i,\,0\le\beta\le1}q_i(\beta)\finalrel{\eqref{eq:beta}}{\le} f(x).
\end{equation}
Thus every resulting update decreases or preserves the objective.
\end{proof}

\begin{example}[Why endpoint selection matters]
Theorem~\ref{thm:equivalence} allows any tied projected endpoint, but does not allow replacing it by an arbitrary convex combination of tied endpoints. To see why, use the Euclidean norm and take $X=\operatorname{conv}\{0,(1,1),(1,-1)\}$, $x=0$, and $f(u,v)=\frac12(u^2+v^2)-u$, with $L=1$. Here $g=(-1,0)$ and $Q_x(u,v)=-u+\frac12(u^2+v^2)$. Formula~\eqref{eq:beta} gives $\beta_i=1/2$ and $G_i=1/4$ for both nonzero vertices. At the maximizing radius $t=1/\sqrt2$, the two projected endpoints are $(1/2,\pm1/2)$. Both minimize the linear model, with value $-1/2$, and both minimize the quadratic model over the vertex segments, with value $-1/4$.

Their midpoint $(1/2,0)$ has the same linear-model value, so it also minimizes the linear model over the \algname{PVD} hull. However, it lies on neither segment from $0$ to $(1,\pm1)$ and has quadratic-model value $-3/8$. Thus minimizing the linear model over the hull can return a point that the segment update \eqref{eq:intro-rule} cannot produce. Selecting one of the projected endpoints is what preserves the equivalence in Theorem~\ref{thm:equivalence}.
\end{example}

\section{Vertex updates in simplex coordinates}\label{app:simplex-coordinates}\label{sec:simplex-coordinates}
We interpret a step toward a supplied point as a change in the weights of a convex combination. This makes it possible to compare how \algname{PVD} and ordinary \algname{FW} choose the point and step size. Representing a finite convex hull by simplex weights is standard in \algname{FW} analysis \citep{jaggi} and also connects to greedy atom selection \citep{locatello2017}.

Every feasible point can be written as $x=\sum_i w_i v_i$, where the weights are nonnegative and sum to one. In matrix form, define
\begin{equation}\label{eq:simplex-lift}
 \mathbf{A}\eqdef[v_1\ \cdots\ v_m],\qquad
 \mathcal S_m\eqdef\{w\in\R^m:w\ge0,\ \boldsymbol1^\top w=1\},\qquad F(w)\eqdef f(\mathbf{A}w).
\end{equation}
Thus $x=\mathbf{A}w$, and minimizing $f$ over $X$ is equivalent to minimizing $F$ over the simplex $\mathcal S_m$. The representation may not be unique, but the following argument applies to any choice of weights.

Let $e_i$ be the $i$th standard basis vector in $\R^m$, so $\mathbf{A}e_i=v_i$. Moving a fraction $\beta\in[0,1]$ from $x$ toward $v_i$ corresponds to moving the same fraction from $w$ toward $e_i$:
\begin{equation}\label{eq:simplex-update}
 w^+\eqdef(1-\beta)w+\beta e_i\in\mathcal S_m,\qquad
 \mathbf{A}w^+\finalrel{\eqref{eq:simplex-lift}}{=}(1-\beta)x+\beta v_i.
\end{equation}
In terms of weights, $w_i^+=w_i+\beta(1-w_i)$ and $w_j^+=(1-\beta)w_j$ for $j\ne i$. The selected point gains weight while all other weights are scaled down, preserving their sum of one. Each update can therefore introduce at most one new positive weight. Starting from a supplied vertex, the iterate has a convex representation using at most $k+1$ supplied points after $k$ updates.

Choosing an index $i$ and a step size resembles coordinate descent. The difference is in the direction of the step: ordinary coordinate descent changes only the selected coordinate, whereas a step toward $e_i$ also rescales the other weights. This adjustment preserves $\boldsymbol1^\top w=1$, which a nonzero change to just one weight would violate.

We next compare how ordinary \algname{FW} and \algname{PVD} select the index and step size. To express their rules in terms of the weights, the chain rule and $\mathbf{A}e_i=v_i$ give
\begin{equation}\label{eq:simplex-gradient}
 \nabla F(w)\finalrel{\eqref{eq:simplex-lift}}{=}\mathbf{A}^\top\nabla f(x),\qquad \mathbf{A}(e_i-w)\finalrel{\eqref{eq:simplex-lift}}{=}v_i-x.
\end{equation}
Define the linear decrease $a_i\eqdef\ip{\nabla f(x)}{x-v_i}$ and distance $d_i\eqdef\norm{v_i-x}$. By \eqref{eq:simplex-gradient},
\begin{equation*}
 a_i\finalrel{\eqref{eq:simplex-gradient}}{=}\ip{\nabla F(w)}{w-e_i},\qquad d_i\finalrel{\eqref{eq:simplex-gradient}}{=}\norm{\mathbf{A}(e_i-w)}.
\end{equation*}
Ordinary \algname{FW} first minimizes $\partial_iF(w)$, equivalently maximizes $a_i$, and then chooses its fraction. By contrast, the \algname{PVD} update \eqref{eq:intro-rule} jointly chooses an index and fraction minimizing
\begin{equation}\label{eq:simplex-model}
 \beta\ip{\nabla F(w)}{e_i-w}+\frac{L\beta^2}{2}\norm{\mathbf{A}(e_i-w)}^2
 \finalrel{\eqref{eq:simplex-gradient}}{=} -\beta a_i+\frac{L\beta^2}{2}d_i^2\eqdef q_i(\beta)
 \qquad(i\in\{1,\ldots,m\},\ 0\le\beta\le1).
\end{equation}
It selects the best predicted model decrease among the feasible directions $e_i-w$. This is analogous to Gauss--Southwell selection by a quadratic bound on the objective change \citep{nutini2015}, with directions and lengths determined here by the current simplex point and the supplied points. For an interior minimizing fraction,
\begin{equation*}
 -\min_{0\le\beta\le1}q_i(\beta)
 \finalrel{\eqref{eq:beta},\eqref{eq:simplex-model}}{=} \frac{a_i^2}{2Ld_i^2}
 \qquad(0<a_i<Ld_i^2).
\end{equation*}
Thus the selection accounts for the available displacement as well as its linear decrease.

The weight representation also explains why the convergence bounds depend on how the solution is represented by the supplied points. The key observation is that the direction toward a solution is a weighted average of the available vertex directions. Let $w_\star=(w_{\star,1},\ldots,w_{\star,m})\in\mathcal S_m$ be any weight vector satisfying $\mathbf{A}w_\star=x_\star$. Then
\begin{equation*}
 w_\star-w=\sum_i w_{\star,i}(e_i-w),\qquad
 x_\star-x=\sum_i w_{\star,i}(v_i-x).
\end{equation*}
To see how this helps the analysis, fix a step fraction $\beta\in[0,1]$ and consider the candidates $x+\beta(v_i-x)$. \algname{PVD} minimizes the bound on the objective change over all vertex segments, so its chosen point $x^+$ satisfies
\[
 Q_x(x^+)\finalrel{\eqref{eq:intro-rule}}{\le}\sum_i w_{\star,i}Q_x\bigl(x+\beta(v_i-x)\bigr)
 \finalrel{\eqref{eq:model}}{=}\beta\ip{\nabla f(x)}{x_\star-x}
 +\frac{L\beta^2}{2}\sum_i w_{\star,i}\norm{v_i-x}^2.
\]
The first term measures progress toward the solution. The second measures the weighted squared distances from the current point to the supplied points representing that solution. Bounding these distances using $\norm{x-x_\star}$ and $\sum_i w_{\star,i}\norm{v_i-x_\star}^2$ leads to the representation variance in \eqref{eq:variance}. If $x_\star=v_j$, we can take $w_\star=e_j$ and compare directly with the single segment toward the solution. These comparisons underlie Proposition~\ref{prop:convex} and the further representation bounds proved later in Theorem~\ref{thm:rates}.

This change of variables does not, by itself, give linear convergence. In particular, strong convexity of $f$ need not imply strong convexity of $F$. If the supplied points are affinely dependent, there is a nonzero $h$ with $\boldsymbol1^\top h=0$ and $\mathbf{A}h=0$. From a weight vector with all entries positive, a sufficiently small move along $h$ stays in the simplex but leaves $\mathbf{A}w$, and hence $F(w)$, unchanged. Thus the geometry of the supplied points still matters in the weight formulation.

The same weight update also describes the extension with individual smoothness constants in Subsection~\ref{sec:individual-smoothness}. That extension changes how the point and step size are selected, while preserving the simplex-coordinate interpretation.

\algname{PVD}'s weight update has the same form as classical vertex-direction updates in experimental design \citep{molchanovzuyev2004,yu2011}: it increases the weight of one experiment and reduces the others proportionally. Appendix~\ref{app:design} develops this application and compares the selection rules.

\section{Proof of the simplex comparison}\label{app:separation}
We prove the iteration bounds in Theorem~\ref{thm:separation} by bounding the decrease of \algname{PVD} and deriving the iterates of \algname{FW} with exact line search. We then analyze the one-update variant in Example~\ref{ex:one-update-variant}. Throughout this appendix, we use the Euclidean norm.

\begin{proof}[Proof of Theorem~\ref{thm:separation}]
We first verify the geometry and objective constants, then prove the upper bound for \algname{PVD} and the lower bound for \algname{FW}. Finally, we compute the \algname{FW} iterates under exact line search.

\emph{Geometry and objective.}
The matrix with columns $v_1,\ldots,v_d$ is $\mathbf{I}-\boldsymbol1\boldsymbol1^\top/(2d)$ by \eqref{eq:sep-vertices}. This matrix acts as the identity on $\boldsymbol1^\perp$ and as multiplication by $1/2$ on $\operatorname{span}\{\boldsymbol1\}$. Both eigenvalues are positive, so the matrix is invertible. Together with $v_0=0$, its columns therefore form the vertices of a simplex. Their distances satisfy
\begin{equation*}
 \norm{v_i}_2^2\finalrel{\eqref{eq:sep-vertices}}{=} 1-\frac3{4d},\qquad
 \norm{v_i-v_j}_2^2\finalrel{\eqref{eq:sep-vertices}}{=} 2\quad(1\le i\ne j\le d).
\end{equation*}
For any two convex combinations of the vertices, the triangle inequality bounds their distance by the largest pairwise vertex distance. Since two nonzero vertices attain distance $\sqrt2$, the diameter is $D=\sqrt2$.

The objective has Hessian
\begin{equation*}
 \nabla^2 f(x)\finalrel{\eqref{eq:sep-objective}}{=} \mathbf{I}+\frac1d\boldsymbol1\boldsymbol1^\top.
\end{equation*}
Its eigenvalues are $1$ on $\boldsymbol1^\perp$ and $2$ on $\operatorname{span}\{\boldsymbol1\}$. Thus the strong convexity and smoothness constants are $\mu=1$ and $L=2$. Since $\boldsymbol1^\top v_0=0$ and $\boldsymbol1^\top v_i=1/2$ for $i\ge1$, $s\eqdef\boldsymbol1^\top x\ge0$ throughout $X$, and
\begin{equation*}
 f(x)\finalrel{\eqref{eq:sep-objective}}{\ge} \frac12\norm{x}_2^2\qquad(x\in X).
\end{equation*}
Since $f(0)=0$, the constrained minimizer is uniquely $0$. Evaluating the initial value gives
\begin{equation}\label{eq:sep-start}
 \Delta_0=f(v_1)\finalrel{\eqref{eq:sep-vertices},\eqref{eq:sep-objective}}{=} \frac12-\frac1{8d}.
\end{equation}

\emph{The \algname{PVD} upper bound.}
For $g=\nabla f(x)$, direct differentiation yields
\begin{equation*}
 \ip g x\finalrel{\eqref{eq:sep-objective}}{=} f(x)+\frac12\norm{x}_2^2+\frac{s^2}{2d}
 \ge f(x)+\frac12\norm{x}_2^2.
\end{equation*}
We compare the chosen update with the halfway point $x/2$ on the segment toward $v_0=0$. Because $L=2$, smoothness bounds the objective change by the quadratic model. Minimizing that model over all vertex segments therefore gives
\begin{equation}\label{eq:sep-contraction}
 f(x^+)\finalrel{\eqref{eq:master}}{\le}
 f(x)-\frac12\ip g x+\frac14\norm{x}_2^2
 \le \frac12f(x).
\end{equation}
Iterating \eqref{eq:sep-contraction} from \eqref{eq:sep-start} proves \eqref{eq:sep-adaptive-rate}. In particular, $\Delta_k\le1/(8d)$ once $2^{-k}(4d-1)\le1$, so at most $\lceil\log_2(4d-1)\rceil$ updates suffice. The point $x/2$ is used only for this proof comparison. The algorithm selects its update by scanning all vertex segments.

\emph{The \algname{FW} lower bound.}
The key is that the linear oracle cannot choose $v_0$ while any nonzero vertex has zero weight in the current iterate. Before $v_0$ is first selected, the iterate stays in $\operatorname{conv}\{v_1,\ldots,v_d\}$ and has the unique representation
\begin{equation}\label{eq:sep-face}
 x=\sum_{i=1}^d p_i v_i\finalrel{\eqref{eq:sep-vertices}}{=} p-\frac1{2d}\boldsymbol1,
 \qquad p_i\ge0,\qquad\sum_{i=1}^d p_i=1.
\end{equation}
Here $p$ is the vector of convex combination coefficients. In particular, $\boldsymbol1^\top x=1/2$. Substitution gives the face objective and linear oracle values:
\begin{align}
 f(x)&\finalrel{\eqref{eq:sep-face},\eqref{eq:sep-objective}}{=} \frac12\sum_{i=1}^d p_i^2-\frac1{8d},\label{eq:sep-face-value}\\
 \ip{\nabla f(x)}{v_i}&\finalrel{\eqref{eq:sep-vertices}}{=} p_i-\frac3{8d}\quad(1\le i\le d),\qquad
 \ip{\nabla f(x)}{v_0}=0.\label{eq:sep-oracle}
\end{align}
If any $p_i=0$, that vertex has strictly negative linear value by \eqref{eq:sep-oracle}, whereas $v_0$ has value zero. Thus $v_0$ cannot minimize the linear model, regardless of how ties among the other vertices are resolved.

At initialization $p=e_1$ has one positive coordinate. A forward update toward $v_i$, $i\ge1$, replaces $p$ by $(1-\gamma)p+\gamma e_i$ and introduces at most one positive coordinate. We can therefore argue inductively. After $k\le d-2$ updates, at most $k+1<d$ weights are positive, so a zero weight prevents the next oracle call from selecting $v_0$. Hence, after any $k\le d-1$ updates, the iterate is still in this face and has at most $k+1$ positive weights. This holds for every choice of step fractions in $[0,1]$.

To turn this restriction on the weights into an objective bound, let $S\eqdef\{i:p_i>0\}$. By Cauchy--Schwarz,
\begin{equation}\label{eq:sep-support}
 1\finalrel{\eqref{eq:sep-face}}{=} \left(\sum_{i\in S}p_i\right)^2
 \le |S|\sum_{i\in S}p_i^2
 \le(k+1)\sum_{i=1}^d p_i^2.
\end{equation}
Combining this with \eqref{eq:sep-face-value} gives
\[
 \Delta_k^{\mathrm{FW}}\finalrel{\eqref{eq:sep-support},\eqref{eq:sep-face-value}}{\ge}
 \frac1{2(k+1)}-\frac1{8d}\ge\frac3{8d}>\varepsilon_d\qquad(0\le k\le d-1).
\]
This proves \eqref{eq:sep-fw-lower} and the lower bound of $d$ updates.

\emph{Exact line search.}
We now show that exact line search attains the lower bound at every update before reaching $v_0$. Suppose $p$ has $j<d$ positive weights, each equal to $1/j$. By \eqref{eq:sep-oracle}, the linear minimizers are exactly the vertices with zero coordinate. Let $v_i$ be any such vertex. Along its segment, the new coefficient vector $p^+=(1-\gamma)p+\gamma e_i$ satisfies
\begin{equation}
 f\bigl((1-\gamma)x+\gamma v_i\bigr)
 \finalrel{\eqref{eq:sep-face-value}}{=} \frac12\left(\frac{(1-\gamma)^2}{j}+\gamma^2\right)-\frac1{8d}.
\end{equation}
Minimizing this scalar quadratic gives $\gamma=1/(j+1)$, so the $j+1$ positive weights of $p^+$ all equal $1/(j+1)$. Induction from $p=e_1$ proves equality in \eqref{eq:sep-fw-lower} through $k=d-1$. At that point $p_i=1/d$, so every nonzero vertex has linear value $5/(8d)>0$ by \eqref{eq:sep-oracle}. The unique linear minimizer is now $v_0$. Exact line search takes a full step to the unique objective minimizer $0$, completing update $d$.
\end{proof}

\begin{example}[A one-update variant]\label{ex:one-update-variant}\label{app:one-update-variant}
Keep the same simplex and starting point $x_0=v_1$, but remove the term $(\boldsymbol1^\top x)^2/(2d)$ from \eqref{eq:sep-objective}. The resulting objective is
\begin{equation}\label{eq:sep-one-objective}
 f_1(x)\eqdef\frac12\norm{x}_2^2+\frac1{4d}\boldsymbol1^\top x.
\end{equation}
Its Hessian is $\mathbf I$, so $L=\mu=1$. Since $\boldsymbol1^\top x\ge0$ on $X$, the unique minimizer remains $v_0=0$. For this objective, the quadratic model with $L=1$ equals the actual objective change:
\begin{equation*}
 f_1(z)-f_1(x)\finalrel{\eqref{eq:sep-one-objective}}{=}
 \ip{\nabla f_1(x)}{z-x}+\frac12\norm{z-x}_2^2.
\end{equation*}
The segment $[x_0,v_0]$ contains the minimizer. Thus minimizing this exact model over all vertex segments makes \algname{PVD} reach $0$ in one update.

For \algname{FW}, the delay in selecting $v_0$ persists. Before that vertex is selected, write $x=\sum_{i=1}^d p_i v_i$ as in \eqref{eq:sep-face}. Substitution gives
\begin{align}
 f_1(x)&\finalrel{\eqref{eq:sep-face},\eqref{eq:sep-one-objective}}{=} \frac12\sum_{i=1}^d p_i^2-\frac1{4d},\label{eq:sep-one-face-value}\\
 \ip{\nabla f_1(x)}{v_i}&\finalrel{\eqref{eq:sep-vertices}}{=} p_i-\frac5{8d}\quad(1\le i\le d),\qquad
 \ip{\nabla f_1(x)}{v_0}=0.\label{eq:sep-one-oracle}
\end{align}
If $p_i=0$, then $v_i$ has a negative linear-model value while $v_0$ has value zero, so the oracle cannot select $v_0$. The same induction as above shows that the first $k\le d-1$ iterates remain in this face with at most $k+1$ positive weights. Applying \eqref{eq:sep-support} gives
\begin{equation}\label{eq:sep-one-lower}
 \Delta_k^{\mathrm{FW}}\finalrel{\eqref{eq:sep-support},\eqref{eq:sep-one-face-value}}{\ge}
 \frac1{2(k+1)}-\frac1{4d}\ge\frac1{4d}>\varepsilon_d\qquad(0\le k\le d-1),
\end{equation}
where $\Delta_k^{\mathrm{FW}}=f_1(x_k)-f_1(0)$ and $\varepsilon_d=1/(8d)$. Thus \algname{FW} requires at least $d$ updates to reach the same accuracy. With exact line search, a point with $j$ equal positive weights gains one new positive weight, and minimizing $(1-\gamma)^2/j+\gamma^2$ gives $\gamma=1/(j+1)$. The new weights are again equal, so equality holds in the first inequality of \eqref{eq:sep-one-lower}. After $d-1$ updates, all $p_i=1/d$, and every nonzero vertex has linear-model value $3/(8d)>0$. The oracle then selects $v_0$, and exact line search reaches $0$ on update $d$. Consequently, \algname{PVD} needs one update and \algname{FW} with exact line search needs exactly $d$.

\end{example}

\paragraph{Scope of the lower bound.}
The \algname{FW} objective-error bounds \eqref{eq:sep-fw-lower} and \eqref{eq:sep-one-lower}, which require at least $d$ updates to reach $\Delta_k\le\varepsilon_d$, also hold when each update selects one vertex by minimizing the linear model at the current iterate and then reoptimizes the weights of the initial vertex and all vertices selected so far. This allows more freedom than the usual \algname{FW} step, which moves only toward the newly selected vertex. However, it cannot remove the obstruction above: until all $v_1,\ldots,v_d$ have been selected, at least one has weight zero. By \eqref{eq:sep-oracle} (or \eqref{eq:sep-one-oracle} for the variant), that vertex has a smaller linear-model value than $v_0$. Thus the oracle cannot select $v_0$ before update $d$, even if the existing weights are chosen optimally.

These results compare iteration counts. Total computational cost also depends on the cost of selecting a vertex at each update.

\section{\algname{PVD}, \algname{FW}, and \algname{BGD} on the simplex examples}\label{app:bgd-experiment}
The simplex constructions give exact iteration counts for ordinary \algname{FW} and upper bounds for \algname{PVD}. We illustrate these results numerically and compare \algname{PVD} with exact \algname{BGD} on the same instances. The comparison measures objective errors and update counts.

\paragraph{Setup.}
We use the Euclidean norm, dimensions $d\in\{8,32,128\}$, and initial point $x_0=v_1$. For the quadratic with a rank-one term in \eqref{eq:sep-objective}, we use $L=2$. For the isotropic variant in \eqref{eq:sep-one-objective}, we use $L=1$. \algname{PVD} minimizes the segment models over the supplied vertices, and \algname{FW} uses exact quadratic line search on its selected segment. \algname{BGD} uses the same radius criterion \eqref{eq:radius-certificate}, maximized at its own iterate, then minimizes the linear model over $X\cap B(x,t)$. The target is $\Delta_k\le1/(8d)$.

\paragraph{Computing the \algname{BGD} step.}
The simplex, objective, and initial point are invariant under permutations of coordinates $2,\ldots,d$. Averaging over these permutations preserves the linear objective and feasibility of the local problem, so a symmetric minimizer can be selected at each step. In coordinates $(z_1,\sqrt{d-1}z_2)$, this reduces the feasible region to a triangle and the local ball to a disk. We solve the resulting linear problem by checking the unconstrained disk minimizer, when feasible, and the endpoints of the triangle-edge intersections with the disk. This reduction provides an exact local solve up to floating-point arithmetic for these symmetric instances.

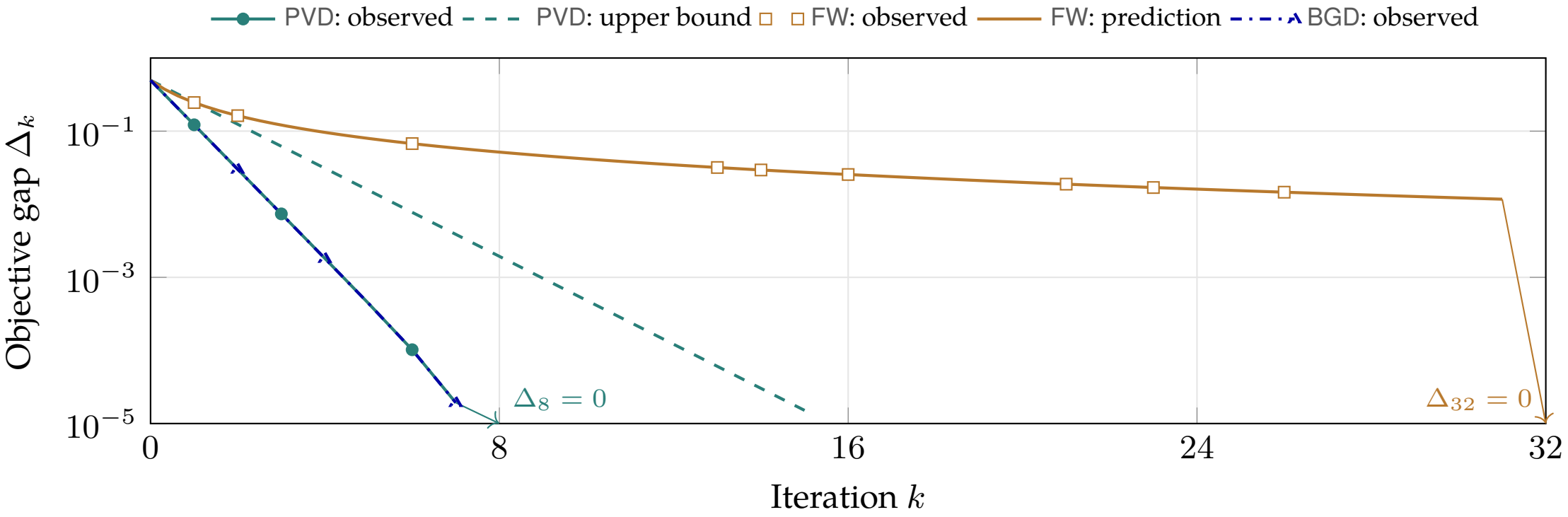
\begin{figure}[H]
\centering
\begin{minipage}[c]{\linewidth}
\input{experiments/convergence.tex}
\end{minipage}
\caption{Convergence on the simplex in Example~\ref{ex:simplex}, with $d=32$ and $x_0=v_1$. \algname{PVD} and \algname{BGD} use the radius policy of Subsection~\ref{sec:algorithm-equivalence} with $L=2$, recomputed at their own iterates. \algname{FW} uses exact line search. The curves show objective errors and the bounds in \eqref{eq:sep-adaptive-rate} and \eqref{eq:sep-fw-lower}. The \algname{PVD} and \algname{BGD} trajectories overlap. Arrows mark recorded zero errors, and positive errors below the logarithmic plotting range are omitted. Markers are staggered for visibility.}\label{fig:convergence}
\end{figure}

\paragraph{Results.}
For $d=32$, Figure~\ref{fig:convergence} shows that \algname{PVD} reaches $\Delta_k\le1/256$ in four updates, compared with the seven-update upper bound. Its plotted objective errors overlap those of \algname{BGD}. Both methods record zero objective error after eight updates, while \algname{FW} requires 32 updates.

Table~\ref{tab:experiments} shows the dependence on dimension. For the quadratic with the rank-one term, \algname{PVD} and \algname{BGD} reach the target in 3, 4, and 5 updates at dimensions 8, 32, and 128, respectively. The corresponding \algname{PVD} guarantees are 5, 7, and 9 updates. For the isotropic variant, both methods reach the optimum in one update. \algname{FW} takes exactly $d$ updates on both objectives, as predicted by the analysis.

\begin{table}[ht]
\centering
\caption{Updates required to reach $\Delta_k\le1/(8d)$ on the simplex examples. The method columns give measured counts, and the last column gives the \algname{PVD} guarantee: $\lceil\log_2(4d-1)\rceil$ for \eqref{eq:sep-objective} and one update for \eqref{eq:sep-one-objective}. All methods start at $v_1$.}\label{tab:experiments}
\begin{tabular}{lrrrrr}\toprule
Objective & $d$ & \algname{PVD} & \algname{BGD} & \algname{FW} & \algname{PVD} bound\\\midrule
Quadratic with rank-one term & 8 & 3 & 3 & 8 & 5\\
\eqref{eq:sep-objective}, $L=2$ & 32 & 4 & 4 & 32 & 7\\
 & 128 & 5 & 5 & 128 & 9\\\midrule
Isotropic quadratic & 8 & 1 & 1 & 8 & 1\\
\eqref{eq:sep-one-objective}, $L=1$ & 32 & 1 & 1 & 32 & 1\\
 & 128 & 1 & 1 & 128 & 1\\\bottomrule
\end{tabular}
\end{table}

On these simplex instances, \algname{PVD} matches the update counts of exact \algname{BGD} using only the vertex-segment scan. For the rank-one family, it reaches the target earlier than its theoretical upper bound predicts.

\paragraph{Reproducibility.}
The runs are deterministic and use double precision, with ties resolved by the first computed minimizer in index order. The \href{https://anonymous.4open.science/r/PVD_code-C09E/}{accompanying code} reproduces the trajectories, figure, and table and checks the optimality conditions for the local \algname{BGD} solves. Implementation details and numerical residuals are provided in the accompanying code documentation.

\section{Extending the simplex comparison}\label{app:geometric-separation}
We extend the comparison in Section~\ref{sec:separation} from a simplex to pyramids with more general bases. Theorem~\ref{thm:geometric-separation} gives a geometric condition under which \algname{FW} requires many updates to select the minimizing vertex, while \algname{PVD} halves the objective error at each update. We apply this condition to products of simplices and recover the original simplex example, including its constants and trajectories. We then examine how vertex perturbations and affine changes of coordinates affect the bounds. Throughout, we use the Euclidean norm.

\subsection{Comparison on pyramids}\label{sec:geometric-separation}
In the simplex example, \algname{FW} cannot select the minimizing vertex while an unselected vertex has a smaller linear-model value. We extend this argument to a pyramid whose apex is the minimizer. The condition below ensures that, whenever the iterate is a convex combination of only a few base vertices, at least one base vertex has a smaller linear-model value than the apex.

\begin{assumption}[Pyramid geometry]\label{ass:pyramid}
Let $d\ge2$ and let $u_1,\ldots,u_M$ be the vertices of a full-dimensional polytope $\mathcal U\eqdef\operatorname{conv}\{u_1,\ldots,u_M\}\subset\R^{d-1}$ containing $0$ in its interior. Fix $h>0$. The supplied points are the apex $v_0=0$ and the base vertices $v_i=(u_i,h)$ for $1\le i\le M$, and the feasible set is $X=\operatorname{conv}\{v_0,\ldots,v_M\}$. Both methods start at the same base vertex.
\end{assumption}
Write $x=(u,z)$, where $z$ is the height above the apex. For a fixed $c\ge0$, define
\begin{equation}\label{eq:pyramid-objective}
 f(u,z)\eqdef\frac12\norm{u}_2^2+z^2+cz,\qquad a\eqdef h^2+ch,\qquad b\eqdef2h^2+ch.
\end{equation}
The unique minimizer is $v_0=0$, and the strong convexity and smoothness constants are $\mu=1$ and $L=2$. On the base, $f(u,h)=\frac12\norm{u}_2^2+a$, so $a$ is a lower bound on the objective error there. The constant $b$ is the contribution of the height coordinate to the linear-model value of a base vertex, as shown in \eqref{eq:pyramid-oracle} below.

To quantify how long the oracle can be kept from selecting the apex, we consider combinations of at most $s$ base points. For $1\le s\le M$, define
\begin{equation}\label{eq:sparse-base}
 \mathcal U_s\eqdef\bigcup_{1\le|S|\le s}\operatorname{conv}\{u_i:i\in S\},\quad
 \tau_s\eqdef\min_{u\in\mathcal U_s}\max_j\{-\ip u{u_j}\},\quad
 \sigma_s\eqdef\min_{u\in\mathcal U_s}\norm{u}_2,
\end{equation}
where the union is over subsets $S\subseteq\{1,\ldots,M\}$. For every $u\in\mathcal U_s$, some base point satisfies $\ip u{u_j}\le-\tau_s$. Thus $\tau_s>b$ makes the corresponding vertex's linear-model value negative, while the apex has value zero. The quantity $\sigma_s$ is the smallest distance to $0$ achievable using at most $s$ base points. It bounds the objective error while the iterate remains on the base. Both minima are attained because $\mathcal U_s$ is compact. For a method $A$, let $N_A(\varepsilon)\eqdef\min\{k\ge0:\Delta_k^A\le\varepsilon\}$ be the number of updates needed to reach objective error at most $\varepsilon$, with $N_A(\varepsilon)=\infty$ if this never occurs.

\begin{theorem}[Comparison on pyramids]\label{thm:geometric-separation}
Under \Cref{ass:pyramid}, consider the objective \eqref{eq:pyramid-objective}. Suppose $1\le s<M$ and $\tau_s>b$. Then ordinary \algname{FW} stays in the base for its first $s$ updates. For every $0\le k\le s$ and $0<\varepsilon<a$,
\begin{equation*}
 \Delta_k^{\mathrm{FW}}\ge a+\frac12\sigma_{k+1}^2,\qquad
 N_{\mathrm{FW}}(\varepsilon)\ge s+1.
\end{equation*}
These bounds hold for any step sizes in $[0,1]$ and any choice among tied vertices. They also hold when each update selects one vertex by minimizing the linear model at the current iterate and then chooses any convex combination of the initial vertex and the vertices selected so far.

For \algname{PVD} with update \eqref{eq:intro-rule} and $L=2$, the objective error is at least halved at each update. Consequently, for every $0<\varepsilon<\Delta_0$,
\begin{equation}\label{eq:geometric-upper}
 N_{\mathrm{PVD}}(\varepsilon)\le\left\lceil\log_2\frac{\Delta_0}{\varepsilon}\right\rceil.
\end{equation}
\end{theorem}
\begin{proof}[Proof of Theorem~\ref{thm:geometric-separation}]
\emph{Geometry and objective.} Under \Cref{ass:pyramid}, the base is the face $X\cap\{z=h\}$, with vertices $(u_i,h)$, and the apex is the only feasible point with $z=0$. Thus the supplied points are precisely the vertices of $X$. Since $0\le z\le h$ on $X$ and $c\ge0$,
\begin{equation}\label{eq:pyramid-hessian}
 \nabla^2f\finalrel{\eqref{eq:pyramid-objective}}{=} \operatorname{diag}(\mathbf{I}_{d-1},2),\qquad
 f(u,z)\finalrel{\eqref{eq:pyramid-objective}}{\ge} \frac12(\norm{u}_2^2+z^2)\qquad((u,z)\in X).
\end{equation}
The Hessian gives $\mu=1$ and $L=2$, and the objective bound shows that $0$ is the unique minimizer, with $f(0)=0$. Hence the objective error at any feasible point equals its objective value.

Each $\mathcal U_s$ is a nonempty finite union of compact convex hulls, so the minima defining $\tau_s$ and $\sigma_s$ are attained. Allowing more points enlarges $\mathcal U_s$, making both quantities nonincreasing in $s$. Also, $0\in\mathcal U$ implies $\min_j\ip u{u_j}\le0$. Therefore
\begin{equation*}
 \max_j\{-\ip u{u_j}\}\ge0\qquad(u\in\mathcal U),\qquad
 \tau_1\ge\cdots\ge\tau_M=0.
\end{equation*}
Taking $u=0\in\mathcal U_M$ gives $\tau_M=0$. More generally, if $0\in\mathcal U_s$, then $\tau_s=0$, so the condition $\tau_s>b$ cannot hold.

\emph{The \algname{FW} lower bound.} At a base point $x=(u,h)$, the gradient is $(u,2h+c)$, so
\begin{equation}\label{eq:pyramid-oracle}
 \ip{\nabla f(u,h)}{v_j}\finalrel{\eqref{eq:pyramid-objective}}{=}\ip u{u_j}+b,\qquad
 \ip{\nabla f(u,h)}{v_0}=0.
\end{equation}
If the current base point uses at most $s$ vertices, then $u\in\mathcal U_s$, and
\begin{equation}\label{eq:base-negative-oracle}
 \min_{1\le j\le M}\ip{\nabla f(u,h)}{v_j}
 \finalrel{\eqref{eq:pyramid-oracle}}{=} b-\max_j\{-\ip u{u_j}\}
 \finalrel{\eqref{eq:sparse-base}}{\le} b-\tau_s<0.
\end{equation}
The apex has linear value zero, so it cannot be returned by the oracle, irrespective of ties between the other vertices.

We now apply this observation to the first $s$ updates. Initially, $x_0$ is one base vertex. Suppose $x_k$ is a convex combination of at most $k+1$ selected base vertices, with $k<s$. Then $k+1\le s$, so \eqref{eq:base-negative-oracle} forces the next selected vertex to lie in the base. Any convex combination of the available vertices, including one obtained by reoptimizing their weights, uses at most $k+2$ base vertices. By induction, $x_k=(u_k,h)$ with $u_k\in\mathcal U_{k+1}$ for every $0\le k\le s$. Substituting into the objective gives
\begin{equation*}
 \Delta_k=f(u_k,h)\finalrel{\eqref{eq:pyramid-objective}}{=} a+\frac12\norm{u_k}_2^2
 \finalrel{\eqref{eq:sparse-base}}{\ge} a+\frac12\sigma_{k+1}^2\ge a\qquad(0\le k\le s).
\end{equation*}
Thus $\Delta_k>\varepsilon$ for every $k\le s$ whenever $0<\varepsilon<a$, proving $N_{\mathrm{FW}}(\varepsilon)\ge s+1$. The argument covers both ordinary \algname{FW} steps and the permitted reweighting of selected vertices.

\emph{The \algname{PVD} upper bound.} We compare the chosen update with the halfway point toward the apex. For $x=(u,z)$,
\begin{equation*}
 \ip{\nabla f(x)}x\finalrel{\eqref{eq:pyramid-objective}}{=} f(x)+\frac12\norm{x}_2^2+\frac12z^2
 \ge f(x)+\frac12\norm{x}_2^2.
\end{equation*}
The point $x/2$ belongs to $[x,v_0]$. Since \algname{PVD} minimizes the model over all vertex segments, its model value is no larger than the value at $x/2$. Smoothness with $L=2$ then gives
\begin{equation}\label{eq:pyramid-contraction}
 f(x^+)\finalrel{\eqref{eq:master}}{\le}
 f(x)-\frac12\ip{\nabla f(x)}x+\frac14\norm{x}_2^2
 \le \frac12f(x).
\end{equation}
Iteration yields $\Delta_k^{\mathrm{PVD}}\le2^{-k}\Delta_0$, which proves \eqref{eq:geometric-upper}.
\end{proof}

The lower bound obtained from this condition is limited by the dimension. By Carath\'eodory's theorem, the base center can be represented using at most $d$ vertices, so $\tau_d=0$. Thus the condition can establish a delay of at most $d$ updates, although \algname{FW} may take longer to converge.

\subsection{Products of regular simplices}\label{app:product-simplices}
We apply Theorem~\ref{thm:geometric-separation} to pyramids whose bases are products of regular simplices, extending the comparison beyond simplex domains.

Fix integers $q\ge2$ and $r\ge1$. In the subspace $\boldsymbol1^\perp\subset\R^q$, set $w_j\eqdef e_j-\boldsymbol1/q$. In the orthogonal direct sum of $r$ such subspaces, supply the base vertices
\begin{equation}\label{eq:product-base}
 u_{\boldsymbol\alpha}\eqdef\frac1{\sqrt r}(w_{\alpha_1},\ldots,w_{\alpha_r}),\qquad
 \boldsymbol\alpha\in\{1,\ldots,q\}^r.
\end{equation}
Each block lies in a $(q-1)$-dimensional subspace, so the pyramid has dimension $d=r(q-1)+1$ and $q^r+1$ vertices. For the objective in \eqref{eq:pyramid-objective}, choose
\begin{equation}\label{eq:product-parameters}
 h\eqdef\frac1{2\sqrt q},\qquad c\eqdef\frac1{4\sqrt q},\qquad\varepsilon_q\eqdef\frac1{8q}.
\end{equation}
\begin{proposition}[Comparison on product bases]\label{prop:product-separation}
For \eqref{eq:product-base}--\eqref{eq:product-parameters}, \Cref{ass:pyramid} holds, $D=\sqrt2$, and $\Delta_0=1/2-1/(8q)$. For $1\le s<q$, $\tau_s=1/q$, while $\sigma_s^2=1/s-1/q$ for $1\le s\le q$. Consequently,
\begin{equation}\label{eq:product-counts}
 N_{\mathrm{FW}}(\varepsilon_q)\ge q,\qquad
 N_{\mathrm{PVD}}(\varepsilon_q)\le\lceil\log_2(4q-1)\rceil.
\end{equation}
For every ordinary \algname{FW} trajectory and every $0\le k<q$,
\begin{equation}\label{eq:product-gaps}
 \Delta_k^{\mathrm{FW}}\ge\frac1{2(k+1)}-\frac1{8q}.
\end{equation}
With exact line search, equality holds in \eqref{eq:product-gaps} and \algname{FW} reaches the apex on update $q$, regardless of how vertex ties are resolved. If $z^2$ is replaced by $z^2/2$ in the objective, \algname{PVD} with $L=1$ reaches the minimizer in one update, while \algname{FW} with exact line search still requires exactly $q$ updates to attain objective error at most $\varepsilon_q$.
\end{proposition}
\begin{proof}[Proof of Proposition~\ref{prop:product-separation}]
\emph{Geometry of the base.} The vectors $w_i=e_i-\boldsymbol1/q$ satisfy
\begin{equation*}
 \ip{w_i}{w_j}=\mathbf1_{\{i=j\}}-\frac1q,\qquad
 \sum_{i=1}^q w_i=0,\qquad
 \norm{w_i-w_j}_2^2=2\quad(i\ne j).
\end{equation*}
These vectors form a regular simplex in $\boldsymbol1^\perp$ with center $0$. The convex hull of the product vertices equals the Cartesian product of the scaled factor simplices: every convex combination belongs to the product, and any point in the product is a convex combination of the tuples, obtained by multiplying the weights from its blocks. Each tuple is a vertex because a linear functional can be chosen to attain its unique maximum at the specified vertex in each block. Thus the base has $q^r$ vertices, dimension $r(q-1)$, and $0$ in its interior. Thus \Cref{ass:pyramid} holds.

For tuples $\boldsymbol\alpha,\boldsymbol\beta$, the orthogonality of the blocks gives
\begin{equation}\label{eq:product-norms}
 \norm{u_{\boldsymbol\alpha}}_2^2\finalrel{\eqref{eq:product-base}}{=}1-\frac1q,\qquad
 \norm{u_{\boldsymbol\alpha}-u_{\boldsymbol\beta}}_2^2
 \finalrel{\eqref{eq:product-base}}{=}
 \frac2r\bigl|\{\ell:\alpha_\ell\ne\beta_\ell\}\bigr|.
\end{equation}
The base diameter is therefore $\sqrt2$, attained by tuples differing in every block. The apex-to-base squared distance is $1-3/(4q)$ by \eqref{eq:product-norms} and \eqref{eq:product-parameters}, so the entire pyramid also has diameter $\sqrt2$.

\emph{The quantities $\tau_s$ and $\sigma_s$.} Let $u=\sum_{\boldsymbol\alpha}\lambda_{\boldsymbol\alpha}u_{\boldsymbol\alpha}$ be a convex combination of at most $s$ product vertices. For each block $\ell$, let $p_j^{(\ell)}$ be the total weight assigned to tuples whose $\ell$th coordinate is $j$. Thus
\begin{equation*}
 p_j^{(\ell)}\eqdef\sum_{\boldsymbol\alpha:\alpha_\ell=j}\lambda_{\boldsymbol\alpha},\qquad
 p_j^{(\ell)}\ge0,\qquad\sum_{j=1}^q p_j^{(\ell)}=1.
\end{equation*}
Each block weight vector has at most $s$ positive entries. For a candidate tuple $\boldsymbol\beta$,
\begin{equation}\label{eq:product-linear-values}
 \ip u{u_{\boldsymbol\beta}}
 \finalrel{\eqref{eq:product-base}}{=}
 \frac1r\sum_{\ell=1}^r\left(p_{\beta_\ell}^{(\ell)}-\frac1q\right).
\end{equation}
If $s<q$, every block has a zero entry. A tuple choosing one such entry in every block attains $-1/q$, and no tuple has a smaller value because the entries are nonnegative. Thus every $u\in\mathcal U_s$ has the same minimum inner product $-1/q$, proving $\tau_s=1/q$ for $s<q$.

The corresponding norm identity and Cauchy--Schwarz give, for $1\le s\le q$,
\begin{equation}\label{eq:product-sparse-norm}
 \norm{u}_2^2\finalrel{\eqref{eq:product-base}}{=}
 \frac1r\sum_{\ell=1}^r\left(\sum_{j=1}^q(p_j^{(\ell)})^2-\frac1q\right)
 \ge\frac1s-\frac1q.
\end{equation}
Equality is attained by uniformly averaging the $s$ diagonal tuples $(j,\ldots,j)$, $j=1,\ldots,s$. Hence $\sigma_s^2=1/s-1/q$. At $s=q$, this average is $0$, so $\tau_s=0$ for $q\le s\le q^r$. Together, these calculations give
\begin{equation}\label{eq:product-geometric-values}
 \tau_s\finalrel{\eqref{eq:product-linear-values}}{=}\frac1q\ (1\le s<q),\qquad
 \tau_s=0\ (q\le s\le q^r),\qquad
 \sigma_s^2\finalrel{\eqref{eq:product-sparse-norm}}{=}\frac1s-\frac1q\ (1\le s\le q).
\end{equation}

\emph{Iteration bounds.} Substituting \eqref{eq:product-parameters} into the objective gives
\begin{equation}\label{eq:product-objective-values}
 a\finalrel{\eqref{eq:pyramid-objective},\eqref{eq:product-parameters}}{=}\frac3{8q},\qquad
 b\finalrel{\eqref{eq:pyramid-objective},\eqref{eq:product-parameters}}{=}\frac5{8q},\qquad
 \Delta_0\finalrel{\substack{\eqref{eq:product-norms},\eqref{eq:pyramid-objective}\\\eqref{eq:product-parameters}}}{=}\frac12-\frac1{8q}.
\end{equation}
In particular, $\tau_{q-1}>b$ and $\varepsilon_q<a$. Theorem~\ref{thm:geometric-separation} yields \eqref{eq:product-counts}, and for $0\le k<q$ it gives
\begin{equation*}
 \Delta_k^{\mathrm{FW}}\finalrel{\eqref{eq:product-geometric-values},\eqref{eq:product-objective-values}}{\ge}
 \frac3{8q}+\frac12\left(\frac1{k+1}-\frac1q\right)
 =\frac1{2(k+1)}-\frac1{8q}.
\end{equation*}

\emph{Exact line search.} We show that after $j-1$ updates, $1\le j\le q$, each block weight vector is uniform on $j$ coordinates. This holds at the initial vertex. If $j<q$, equations~\eqref{eq:product-linear-values} and \eqref{eq:pyramid-oracle} show that the linear minimizers are exactly the tuples choosing a missing coordinate in every block. Their value $b-1/q$ is negative. Along any such segment, with fraction $\gamma$, the objective is
\begin{equation*}
 f\bigl((1-\gamma)x+\gamma v_{\boldsymbol\beta}\bigr)
 \finalrel{\substack{\eqref{eq:pyramid-objective},\eqref{eq:product-sparse-norm}\\\eqref{eq:product-parameters}}}{=}
 \frac12\left(\frac{(1-\gamma)^2}{j}+\gamma^2\right)-\frac1{8q}.
\end{equation*}
Here we use the norm identity in \eqref{eq:product-sparse-norm}: the new block weights are $(1-\gamma)/j$ on the $j$ old coordinates and $\gamma$ on the new one. Differentiating the scalar quadratic gives its unique minimizer $\gamma=1/(j+1)$. This makes every block uniform on $j+1$ coordinates and proves the invariant. Substitution gives equality in \eqref{eq:product-gaps} for $0\le k<q$. At $j=q$ the base vector is $u=0$, all base vertices have linear value $b>0$, and the apex is uniquely selected. Exact line search takes a full step to the unique minimizer, completing update $q$. Specifically, every tied vertex adds a missing coordinate in each block, and exact line search assigns it weight $1/(j+1)$. Thus every tie choice preserves the uniform block weights and gives the same objective errors.

\emph{The one-update variant.} Finally, consider
\begin{equation}\label{eq:pyramid-unit-objective}
 f_1(u,z)\eqdef\frac12(\norm{u}_2^2+z^2)+cz.
\end{equation}
Its Hessian is $\mathbf I$, so the quadratic model with $L=1$ equals the objective difference. Since the segment to the apex contains the unique minimizer, \algname{PVD} reaches it in one update. On the base, direct substitution gives
\begin{equation*}
 f_1(u,h)\finalrel{\eqref{eq:pyramid-unit-objective},\eqref{eq:product-parameters}}{=}\frac12\norm{u}_2^2+\frac1{4q},\qquad
 \ip{\nabla f_1(u,h)}{v_{\boldsymbol\beta}}
 \finalrel{\eqref{eq:pyramid-unit-objective},\eqref{eq:product-parameters}}{=}\ip u{u_{\boldsymbol\beta}}+\frac3{8q}.
\end{equation*}
Thus a tuple of missing coordinates still has a strictly smaller linear value than the apex. The same scalar minimization gives the same block weights, with exact-line-search objective errors, for $0\le k<q$,
\begin{equation}\label{eq:product-unit-gaps}
 \Delta_k^{\mathrm{FW}}=
 \frac1{2(k+1)}-\frac1{4q}\ge\frac1{4q}>\varepsilon_q.
\end{equation}
At update $q$, the apex is again uniquely selected and attained. The support argument also gives the first expression in \eqref{eq:product-unit-gaps} as a lower bound for arbitrary fraction schedules. Thus the modified objective requires one update for \algname{PVD} and exactly $q$ updates for \algname{FW} with exact line search at accuracy $\varepsilon_q$.
\end{proof}

For fixed $r\ge2$, the base is not a simplex. As $q$ grows, Proposition~\ref{prop:product-separation} gives a lower bound for \algname{FW} that grows linearly with the dimension and an upper bound for \algname{PVD} that grows logarithmically. At fixed $q$, increasing $r$ increases the number of vertices exponentially but leaves the exact-line-search update count $q$ unchanged.

\paragraph{When the lower bound applies.}
The product base alone does not determine the number of \algname{FW} updates. Keeping this base fixed, let $h>0$ and $c\ge0$ vary in \eqref{eq:pyramid-objective}. If $b=2h^2+ch<1/q$, Theorem~\ref{thm:geometric-separation} requires at least $q$ updates to reach objective error below $a=h^2+ch$. In contrast, if $b>1/q$, \algname{FW} selects the apex immediately and exact line search reaches the minimizer in one update. Indeed, by \eqref{eq:product-linear-values} and \eqref{eq:pyramid-oracle}, at any initial base vertex the smallest linear-model value among base vertices is $b-1/q$, whereas the apex has value zero. When $b=1/q$, the apex ties with base vertices and may be selected immediately. Thus the strict inequality is necessary for this lower bound to hold for every tie choice.

\subsection{Recovering the simplex}\label{app:recovery}
We show that the construction in \eqref{eq:product-base} includes the simplex example of Section~\ref{sec:separation}. With $r=1$ and $q=d$, a distance-preserving change of coordinates gives the same vertices, objective, and iterates for both \algname{PVD} and \algname{FW}.

\emph{Vertices and objective.} Set $r=1$ and $q=d$, and define
\begin{equation*}
 \mathbf{T}:\boldsymbol1^\perp\times\R\longrightarrow\R^d,\qquad
 \mathbf{T}(u,z)\eqdef u+\frac z{\sqrt d}\boldsymbol1,\qquad
 \norm{\mathbf{T}(u,z)}_2^2=\norm{u}_2^2+z^2.
\end{equation*}
Since $u$ is orthogonal to $\boldsymbol1$, the last identity holds and $\mathbf{T}$ is a linear isometry onto $\R^d$. It maps the apex to $0$. Using the height in \eqref{eq:product-parameters}, each base vertex maps to
\begin{equation*}
 \mathbf{T}(w_i,h)\finalrel{\eqref{eq:product-parameters}}{=}e_i-\frac1d\boldsymbol1+\frac1{2d}\boldsymbol1
 =e_i-\frac1{2d}\boldsymbol1\finalrel{\eqref{eq:sep-vertices}}{=}v_i,
\end{equation*}
where $v_i$ is the vertex in \eqref{eq:sep-vertices}. For $x=\mathbf{T}(u,z)$, we have $z=\boldsymbol1^\top x/\sqrt d$ and $\norm{u}_2^2=\norm{x}_2^2-z^2$. Substituting into \eqref{eq:pyramid-objective} gives
\begin{equation*}
 f(u,z)\finalrel{\eqref{eq:pyramid-objective},\eqref{eq:product-parameters}}{=}\frac12\norm{x}_2^2+\frac1{2d}(\boldsymbol1^\top x)^2+\frac1{4d}\boldsymbol1^\top x,
\end{equation*}
which is the objective in \eqref{eq:sep-objective}. Starting at $(w_1,h)$ also gives the same initial point $x_0=v_1$.

\emph{Algorithm steps.} To compare the updates, write $F(x)\eqdef f(\mathbf{T}^{-1}x)$ and $\xi=(u,z)$. The chain rule gives $\nabla F(\mathbf{T}\xi)=\mathbf{T}\nabla f(\xi)$. Because $\mathbf{T}$ preserves inner products and distances, every candidate vertex $v$ satisfies
\begin{equation*}
 \ip{\nabla F(\mathbf{T}\xi)}{\mathbf{T}v-\mathbf{T}\xi}=\ip{\nabla f(\xi)}{v-\xi},\qquad
 \norm{\mathbf{T}v-\mathbf{T}\xi}_2^2=\norm{v-\xi}_2^2.
\end{equation*}
Thus the linear and quadratic models have the same values in both coordinate systems when the same $L$ is used. Moreover, $\mathbf{T}((1-\beta)\xi+\beta v)=(1-\beta)\mathbf{T}\xi+\beta\mathbf{T}v$ for every $\beta\in[0,1]$, so objective values along corresponding segments also agree. Therefore \algname{FW} selects corresponding vertices and exact line-search steps, while \algname{PVD} selects corresponding segment-model minimizers. Starting from corresponding points and resolving ties consistently gives corresponding iterates at every update. Setting $q=d$ in \eqref{eq:product-counts} and \eqref{eq:product-gaps} consequently recovers the iteration bounds and exact-line-search \algname{FW} trajectory in Theorem~\ref{thm:separation}.

\emph{The one-update variant.} Under the same change of coordinates, the modified objective in \eqref{eq:pyramid-unit-objective} becomes
\begin{equation*}
 f_1(u,z)\finalrel{\eqref{eq:pyramid-unit-objective},\eqref{eq:product-parameters}}{=}\frac12\norm{x}_2^2+\frac1{4d}\boldsymbol1^\top x,
\end{equation*}
which is exactly \eqref{eq:sep-one-objective}. The same correspondence with $L=1$ gives one \algname{PVD} update to the minimizer. For \algname{FW} with exact line search, it gives the objective errors in \eqref{eq:sep-one-lower} and arrival at the minimizer on update $d$.

\subsection{Vertex perturbations}\label{app:perturbations}
We show that the comparison in Theorem~\ref{thm:geometric-separation} survives small perturbations of the supplied vertices. The apex remains fixed, but the other vertices may move in any direction and need not remain in a common hyperplane. The strict inequality $\tau_s>b$ ensures that, after sufficiently small perturbations, \algname{FW} still cannot select the apex during its first $s$ updates. The linear convergence bound for \algname{PVD} is also preserved.

\begin{proposition}[Perturbation stability]\label{prop:perturbed-separation}
Suppose \Cref{ass:pyramid} holds. Choose $1\le s<M$ with $\delta\eqdef\tau_s-b>0$, and let $R_v\eqdef\max_i\norm{v_i}_2$. Keep the apex $v_0=0$ fixed and move each other supplied point to $\widetilde v_i$ with $\norm{\widetilde v_i-v_i}_2\le\eta$, where
\begin{equation}\label{eq:perturbation-condition}
 0\le\eta<h,\qquad (4R_v+c)\eta+2\eta^2<\delta.
\end{equation}
Minimize the objective in \eqref{eq:pyramid-objective} over $\widetilde X\eqdef\operatorname{conv}\{0,\widetilde v_1,\ldots,\widetilde v_M\}$, with both methods starting at the same nonzero vertex of this hull. Let $\widetilde\Delta_0$ denote the initial objective error. The objective remains $2$-smooth after perturbation, and \algname{PVD} uses this smoothness constant. Then, for $0<\varepsilon<(h-\eta)^2+c(h-\eta)$,
\begin{equation}\label{eq:perturbation-counts}
 N_{\mathrm{FW}}(\varepsilon)\ge s+1,\qquad
 N_{\mathrm{PVD}}(\varepsilon)\le\left\lceil\log_2\frac{\widetilde\Delta_0}{\varepsilon}\right\rceil.
\end{equation}
As in Theorem~\ref{thm:geometric-separation}, the lower bound also holds when each update obtains one vertex by minimizing the linear model at the current iterate and then chooses any convex combination of the initial and previously returned vertices. Perturbed points that are not vertices of $\widetilde X$ may be discarded.
\end{proposition}
\begin{proof}
\emph{The apex remains unavailable to \algname{FW}.} Write $\mathbf{H}\eqdef\operatorname{diag}(\mathbf{I}_{d-1},2)$ and $e_z\eqdef(0,\ldots,0,1)$. Then $\nabla f(x)=\mathbf{H}x+ce_z$ and $\norm{\mathbf{H}}_2=2$ by \eqref{eq:pyramid-objective}. Let $x$ be a convex combination of original base vertices, and form $\widetilde x$ using the same weights on their perturbed copies. Then $\norm{\widetilde x-x}_2\le\eta$ and $\norm{x}_2\le R_v$. The change in the linear-model value of each candidate is bounded by
\begin{align}
 \left|\ip{\mathbf{H}\widetilde x+ce_z}{\widetilde v_j}-\ip{\mathbf{H}x+ce_z}{v_j}\right|
 &=\left|\ip{\mathbf{H}(\widetilde x-x)}{\widetilde v_j}+\ip{\mathbf{H}x+ce_z}{\widetilde v_j-v_j}\right|\nonumber\\
 &\le2\eta(R_v+\eta)+(2R_v+c)\eta
 =(4R_v+c)\eta+2\eta^2\finalrel{\eqref{eq:perturbation-condition}}{<}\delta.\label{eq:perturbed-oracle-error}
\end{align}
The final inequality follows from \eqref{eq:perturbation-condition}. If $x$ uses at most $s$ base vertices, \eqref{eq:base-negative-oracle} gives a candidate whose linear-model value is at most $-\delta$. By \eqref{eq:perturbed-oracle-error}, the corresponding perturbed candidate still has a negative value at $\widetilde x$, whereas the apex has value zero. Starting from one vertex, each oracle call adds at most one vertex. The same induction as in Theorem~\ref{thm:geometric-separation} therefore excludes the apex during the first $s$ updates. If a negative candidate is redundant, the minimum over the genuine vertices is no larger, since linear minimization over a finite hull attains a vertex minimum. This justifies discarding redundant points.

\emph{Iteration bounds.} Every perturbed nonapex point has height at least $h-\eta>0$, as does any convex combination of those points. Until the apex is returned,
\begin{equation*}
 f(\widetilde u,\widetilde z)\finalrel{\eqref{eq:pyramid-objective}}{\ge}
 \widetilde z^2+c\widetilde z\ge(h-\eta)^2+c(h-\eta).
\end{equation*}
Thus the first $s$ updates cannot attain the prescribed accuracy, proving the \algname{FW} lower bound. Every point in $\widetilde X$ has nonnegative height, so $0$ remains the unique minimizer by \eqref{eq:pyramid-hessian}. It is still supplied, and the Hessian is unchanged. The \algname{PVD} contraction in \eqref{eq:pyramid-contraction} therefore still halves the objective error at each update, giving the upper bound in \eqref{eq:perturbation-counts}.
\end{proof}

\paragraph{Perturbing the product examples.} The comparison in Subsection~\ref{app:product-simplices} persists when each nonapex vertex moves by at most $1/(32q)$. We now verify that these perturbations satisfy Proposition~\ref{prop:perturbed-separation} at the same accuracy $\varepsilon_q$. Take $s=q-1$. The margin is $\delta=3/(8q)$ by \eqref{eq:product-geometric-values} and \eqref{eq:product-objective-values}, and $R_v<1$, $c\le1/4$. Every $0\le\eta\le1/(32q)$ satisfies $\eta<h$ and
\begin{equation*}
 (4R_v+c)\eta+2\eta^2
 \le\frac{17}{128q}+\frac1{512q^2}
 \le\frac{137}{1024q}<\frac3{8q}=\delta.
\end{equation*}
The objective error before the apex is selected remains above $\varepsilon_q$, since
\begin{equation*}
 (h-\eta)^2+c(h-\eta)
 \finalrel{\eqref{eq:product-parameters}}{\ge}\frac3{8q}-\frac5{128q\sqrt q}
 \ge\frac{43}{128q}>\varepsilon_q.
\end{equation*}
For any perturbed initial vertex, the quadratic expansion and $\norm{\nabla f(v_i)}_2\le2R_v+c\le9/4$ give
\begin{equation*}
 \widetilde\Delta_0\le
 \frac12+\frac94\eta+\eta^2
 \le\frac12+\frac9{256}+\frac1{4096}<1.
\end{equation*}
The perturbation condition and the required accuracy bound are therefore both satisfied. Proposition~\ref{prop:perturbed-separation} gives
\begin{equation*}
 N_{\mathrm{FW}}(\varepsilon_q)\finalrel{\eqref{eq:perturbation-counts}}{\ge} q,\qquad
 N_{\mathrm{PVD}}(\varepsilon_q)\finalrel{\eqref{eq:perturbation-counts},\eqref{eq:product-parameters}}{\le}\lceil\log_2(8q)\rceil.
\end{equation*}
These bounds do not require the moved vertices to lie in a common base hyperplane. For $r\ge2$, sufficiently small generic perturbations can also make every facet a simplex while preserving all original vertices, so the perturbed examples need not be pyramids. To see why vertices are preserved, choose for each original vertex a linear functional uniquely maximized there. Its strict inequalities persist under sufficiently small perturbations. The allowable displacement decreases with $q$, reflecting the margin $\delta=3/(8q)$.

\subsection{Affine transformations}\label{app:affine}
We now show how an invertible affine change of coordinates affects the comparison. The \algname{FW} lower bounds remain unchanged. The \algname{PVD} convergence bound depends on the condition number of the transformation, so transformations with bounded condition number preserve the comparison.

\emph{The transformed objective.} Translations preserve the candidate displacements and objective values, so it suffices to consider an invertible linear map $\mathbf{T}:\R^d\to\R^d$. Set $y=\mathbf{T}x$, transform the feasible set to $\mathbf{T}X$, and define $F(y)\eqdef f(\mathbf{T}^{-1}y)$. By the chain rule,
\begin{equation*}
 \nabla F(\mathbf{T}x)=\mathbf{T}^{-\top}\nabla f(x),\qquad
 \nabla^2F\finalrel{\eqref{eq:pyramid-hessian}}{=}\mathbf{T}^{-\top}\operatorname{diag}(\mathbf{I}_{d-1},2)\mathbf{T}^{-1}.
\end{equation*}
For every vector $a$, we therefore have $\norm{\mathbf{T}^{-1}a}_2^2\le a^\top\nabla^2F\,a\le2\norm{\mathbf{T}^{-1}a}_2^2$. Let $\operatorname{cond}_2(\mathbf{T})\eqdef\norm{\mathbf{T}}_2\norm{\mathbf{T}^{-1}}_2$, where both norms are Euclidean operator norms. Valid strong convexity and smoothness constants are
\begin{equation}\label{eq:affine-constants}
 \mu_{\mathbf{T}}\eqdef\norm{\mathbf{T}}_2^{-2},\qquad L_{\mathbf{T}}\eqdef2\norm{\mathbf{T}^{-1}}_2^2,\qquad
 \frac{L_{\mathbf{T}}}{\mu_{\mathbf{T}}}=2\operatorname{cond}_2(\mathbf{T})^2.
\end{equation}
These bounds need not be the smallest and largest eigenvalues of the transformed Hessian.

\emph{The \algname{FW} lower bound.} At corresponding iterates, every candidate vertex has the same linear-model value in both coordinate systems:
\begin{equation*}
 \ip{\nabla F(\mathbf{T}x)}{\mathbf{T}v}=\ip{\nabla f(x)}v.
\end{equation*}
Thus the oracle selects corresponding vertices when ties are resolved consistently. Since $\mathbf{T}((1-\beta)x+\beta v)=(1-\beta)\mathbf{T}x+\beta\mathbf{T}v$ and $F(\mathbf{T}x)=f(x)$, using the same step fractions gives corresponding iterates with identical objective errors. Exact line search also selects the same fractions. The \algname{FW} lower bounds in Theorem~\ref{thm:geometric-separation} and Proposition~\ref{prop:product-separation} therefore hold with the same update counts. The same reasoning applies to the methods in Theorem~\ref{thm:geometric-separation} that reoptimize over the initial and previously returned vertices, because convex combinations are preserved by $\mathbf{T}$.

\emph{The \algname{PVD} upper bound.} The transformed minimizer remains a supplied vertex. Using the smoothness bound $L_{\mathbf{T}}$ in \algname{PVD}, equations~\eqref{eq:linear} and \eqref{eq:affine-constants} give
\begin{equation}\label{eq:affine-adaptive-rate}
 \Delta_k^{\mathrm{PVD}}\finalrel{\eqref{eq:linear},\eqref{eq:affine-constants}}{\le}
 \left(1-\frac1{2\operatorname{cond}_2(\mathbf{T})^2}\right)^k\Delta_0
 \le\exp\left(-\frac{k}{2\operatorname{cond}_2(\mathbf{T})^2}\right)\Delta_0.
\end{equation}
Hence $\lceil2\operatorname{cond}_2(\mathbf{T})^2\log(\Delta_0/\varepsilon)\rceil$ updates suffice to reach objective error at most $\varepsilon$, for $0<\varepsilon<\Delta_0$. If the transformation's condition number stays bounded across the examples, this count remains logarithmic while the \algname{FW} lower bound is unchanged.

The transformed \algname{PVD} iterates need not be affine images of the original iterates. A general affine map changes Euclidean squared distances and hence the quadratic models used to select an update. Isometries preserve these models exactly. Although every nondegenerate simplex is an affine image of the original example, a transformation with a large condition number can weaken the \algname{PVD} bound enough that it no longer gives a useful comparison with \algname{FW}.

\section{Convergence proofs}\label{app:objective-proofs}\label{app:individual-smoothness}

\subsection{Convex convergence}\label{app:diameter-free-proof}
We prove both bounds in Proposition~\ref{prop:convex}.

\begin{proof}[Proof of Proposition~\ref{prop:convex}]
Write $g_k=\nabla f(x_k)$. Comparing the selected model value with the zero step in \eqref{eq:intro-rule} and using \eqref{eq:smooth} gives $f(x_{k+1})\le f(x_k)$. Thus every iterate belongs to the initial sublevel set $\mathcal L_0$.

\emph{The diameter bound \eqref{eq:baseline}.} Choose a supplied point $v_i$ minimizing $\ip{g_k}{v_i}$. Since a minimizer $x_\star$ belongs to the convex hull of the supplied points, convexity gives $\ip{g_k}{v_i-x_k}\le\ip{g_k}{x_\star-x_k}\le-\Delta_k$. Also $\norm{v_i-x_k}\le D$. Comparing the selected update with $x_k+\beta(v_i-x_k)$ therefore gives, for every $\beta\in[0,1]$,
\begin{equation}\label{eq:fwrec}
 \Delta_{k+1}\finalrel{\eqref{eq:master},\eqref{eq:smooth}}{\le}(1-\beta)\Delta_k+\frac{LD^2}{2}\beta^2.
\end{equation}
Take $\beta_k=2/(k+2)$. At $k=0$, this yields $\Delta_1\le LD^2/2\le2LD^2/3$. If $\Delta_k\le2LD^2/(k+2)$ for $k\ge1$, then
\[
 \Delta_{k+1}\finalrel{\eqref{eq:fwrec}}{\le}\frac{2LD^2(k+1)}{(k+2)^2}\le\frac{2LD^2}{k+3}.
\]
Induction proves \eqref{eq:baseline}.

\emph{The diameter-free bound \eqref{eq:diameter-free}.} Fix any minimizer $x_\star$. The weights representing it form a nonempty compact set, so the minimum in \eqref{eq:variance} is attained. Choose weights $\lambda$ attaining this minimum. The initial sublevel set $\mathcal L_0$ is also compact, so its radius $R_0$ is finite. At any iterate and for every comparison fraction $\beta\in[0,1]$, the minimum segment model is at most its weighted average:
\begin{align}
 \Delta_{k+1}
 &\finalrel{\eqref{eq:master}}{\le}
 \Delta_k+\sum_i\lambda_i q_i(\beta)\nonumber\\
 &\finalrel{\eqref{eq:model},\eqref{eq:variance}}{=}
 \Delta_k-\beta\ip{g_k}{x_k-x_\star}
    +\frac{L\beta^2}{2}\sum_i\lambda_i\norm{v_i-x_k}^2\nonumber\\
 &\finalrel{\substack{\eqref{eq:smooth},\eqref{eq:norm-average}\\\eqref{eq:variance}}}{\le}
 (1-\beta)\Delta_k+\frac{\rho L\beta^2}{2}
    \bigl(\norm{x_k-x_\star}^2+V_\star\bigr)\nonumber\\
 &\finalrel{\eqref{eq:level-radius},\eqref{eq:master}}{\le}
 (1-\beta)\Delta_k+\frac{A}{2}\beta^2,
 \qquad A\eqdef\rho L(R_0^2+V_\star).\label{eq:diameter-free-rec}
\end{align}
Here the averaging inequality \eqref{eq:norm-average}, proved in Subsection~\ref{app:representation-rate}, applies with $u=x_\star-x_k$ and $z_i=v_i-x_\star$. For an inner-product norm it is an equality with $\rho=1$. Every norm permits $\rho=2$.

Take the comparison fractions $\beta_k=2/(k+2)$. At $k=0$, \eqref{eq:diameter-free-rec} gives $\Delta_1\le A/2\le2A/3$. If $\Delta_k\le2A/(k+2)$ for $k\ge1$, then
\[
 \Delta_{k+1}\finalrel{\eqref{eq:diameter-free-rec}}{\le}
 \left(1-\frac2{k+2}\right)\frac{2A}{k+2}
    +\frac{2A}{(k+2)^2}
 =\frac{2A(k+1)}{(k+2)^2}\le\frac{2A}{k+3}.
\]
This proves \eqref{eq:diameter-free}.
\end{proof}

\begin{example}[A distant unused vertex]
The two bounds in Proposition~\ref{prop:convex} can differ substantially: moving a vertex farther from the minimizer can increase $D$ without changing $R_0$ or $V_\star$. For $M\ge2$, consider the Euclidean problem
\begin{equation*}
 X_M\eqdef\operatorname{conv}\{(-1,0),(1,0),(0,M)\},\qquad
 f(u,y)\eqdef\frac12(u^2+y^2),\qquad x_0=(0,1).
\end{equation*}
The unique minimizer is $(0,0)$. Its only convex representation assigns weight $1/2$ to each bottom vertex and zero to the top vertex, so $V_\star=1$. Since $f(x_0)=1/2$, the initial sublevel set is the intersection of $X_M$ with the unit disk. It contains $x_0$, giving $R_0=1$. Here $L=1$ and $\rho=1$, so the diameter-free bound \eqref{eq:diameter-free} gives $\Delta_k\le4/(k+2)$ for every $M\ge2$. In comparison, $D^2=M^2+1$, and \eqref{eq:baseline} gives $\Delta_k\le2(M^2+1)/(k+2)$. Thus moving the top vertex farther away weakens the diameter-based bound while leaving the diameter-free bound unchanged.
\end{example}

\subsection{Linear convergence}\label{app:coverage-proof}
We prove Theorem~\ref{thm:coverage}.

\begin{proof}[Proof of Theorem~\ref{thm:coverage}]
\emph{A reference point at smaller radii.} Fix $x\ne x_\star$ and write $r=\norm{x-x_\star}$. The maximum defining $\eta(x)$ in \eqref{eq:coverage} is attained because the projected hull is compact. It is positive: Lemma~\ref{lem:nesting} gives the feasible value $\min\{1,r/d_{\max}\}>0$, where $d_{\max}=\max_i\norm{v_i-x}$.

The definition of $\eta(x)$ gives a reference point at radius $r$. To compare the guaranteed decrease at smaller radii, we first show that
\begin{equation}\label{eq:coverage-scaling}
 x+\frac tr\bigl(\RPVD(x,r)-x\bigr)\finalrel{\eqref{eq:project},\eqref{eq:nesting}}{\subseteq}\RPVD(x,t)\qquad(0<t\le r).
\end{equation}
Write $p_i(t)=x+\alpha_i(t)(v_i-x)$, where $\alpha_i(t)=\min\{1,t/\norm{v_i-x}\}$ if $v_i\ne x$, and $\alpha_i(t)=1$ otherwise. Then $(t/r)\alpha_i(r)\le\alpha_i(t)$, so $x+(t/r)(p_i(r)-x)$ lies on $[x,p_i(t)]$. Both endpoints belong to $\RPVD(x,t)$ by Lemma~\ref{lem:nesting}. Taking convex combinations proves \eqref{eq:coverage-scaling}, and hence
\begin{equation}\label{eq:coverage-all-radii}
 x+\eta(x)\frac tr(x_\star-x)\finalrel{\eqref{eq:coverage},\eqref{eq:coverage-scaling}}{\in}\RPVD(x,t)\qquad(0<t\le r).
\end{equation}

\emph{The contraction bound \eqref{eq:coverage-rate}.} Put $\eta=\eta(x)$ and $\Delta=f(x)-f_\star$. By Theorem~\ref{thm:equivalence}, the decrease obtained by the update is at least $\Psi_x(t)$ for every radius $t$. The minimum linear-model value over $\RPVD(x,t)$ is no larger than its value at the reference point in \eqref{eq:coverage-all-radii}. Thus, for $0<t\le r$,
\begin{align*}
 f(x^+)-f_\star
 &\finalrel{\eqref{eq:master},\eqref{eq:equivalence}}{\le}\Delta-\Psi_x(t)\\
 &\finalrel{\eqref{eq:radius-certificate},\eqref{eq:coverage-all-radii}}{\le}\Delta-\eta\frac tr\ip{\nabla f(x)}{x-x_\star}+\frac L2t^2\\
 &\finalrel{\eqref{eq:strong}}{\le}\left(1-\eta\frac tr\right)\Delta-\frac{\eta\mu tr}{2}+\frac L2t^2.
\end{align*}
The last inequality uses strong convexity in \eqref{eq:strong}. Choose $t=\eta\mu r/L$, which belongs to $(0,r]$ because $0<\eta\le1$ and $\mu\le L$. The last two terms cancel, yielding $f(x^+)-f_\star\le(1-\mu\eta^2/L)\Delta$, as claimed. At $x=x_\star$, the update remains at the minimizer by Theorem~\ref{thm:equivalence}.

\emph{The bound from a surrounding subset.} Suppose \eqref{eq:covering-subset} holds, and let $e=(x_\star-x)/r$. The point $z=x_\star+\delta e$ lies in the convex hull of the points indexed by $I$. Choose weights $\lambda_i\ge0$ with $\sum_{i\in I}\lambda_i=1$ and $\sum_{i\in I}\lambda_i v_i=z$. We reweight these points so that their radial projections have an average on the segment from $x$ to $x_\star$. Define
\begin{equation*}
 W\eqdef\sum_{i\in I}\lambda_i\max\{r,\norm{v_i-x}\},\qquad
 \theta_i\eqdef\frac{\lambda_i\max\{r,\norm{v_i-x}\}}{W}.
\end{equation*}
Since $r>0$, these weights are well defined, nonnegative, and sum to one. The triangle inequality and $\norm{v_i-x_\star}\le B$ give
\begin{equation}\label{eq:coverage-W}
 r+\delta=\norm{z-x}\le\sum_{i\in I}\lambda_i\norm{v_i-x}\le W\finalrel{\eqref{eq:covering-subset}}{\le} r+B.
\end{equation}
For each $i$, the factor $\max\{r,\norm{v_i-x}\}$ in $\theta_i$ cancels the denominator in the radial fraction $r/\max\{r,\norm{v_i-x}\}$. Therefore
\begin{equation*}
 \sum_{i\in I}\theta_i p_i(r)
 \finalrel{\eqref{eq:project}}{=}x+\frac rW\sum_{i\in I}\lambda_i(v_i-x)
 =x+\frac{r+\delta}{W}(x_\star-x).
\end{equation*}
This point belongs to the projected hull, and $(r+\delta)/W\le1$ by \eqref{eq:coverage-W}. The definition of $\eta(x)$ consequently gives
\[
 \eta(x)\finalrel{\eqref{eq:coverage}}{\ge}\frac{r+\delta}{W}\finalrel{\eqref{eq:coverage-W}}{\ge}\frac{r+\delta}{r+B}\ge\frac\delta B.
\]
Here $0<\delta\le B$, since the radius-$\delta$ ball in \eqref{eq:covering-subset} lies in the convex hull of points at distance at most $B$ from its center. Substituting $\eta(x_k)\ge\delta/B$ into \eqref{eq:coverage-rate} and iterating proves \eqref{eq:coverage-linear}.

\emph{A supplied minimizer.} If $x_\star$ is supplied, its radial projection at radius $r=\norm{x-x_\star}$ is $x_\star$ itself. Hence $\eta(x)=1$, and \eqref{eq:coverage-rate} gives $\Delta_k\le(1-\mu/L)^k\Delta_0$. In particular, when $\mu=L$, one update reaches the minimizer.
\end{proof}

\paragraph{Interior and boundary solutions.}
Condition~\eqref{eq:covering-subset} places $x_\star$ in the relative interior of $X$. The same proof applies within a face if the iterates remain in that face and the required supplied points are available there. Ordinary \algname{FW} also has linear convergence guarantees for interior solutions \citep{lacostejaggi2014}. In \eqref{eq:coverage-linear}, the geometric factor $\delta/B$ depends only on the chosen subset. Adding distant supplied points leaves this bound unchanged if the affine hull, $L$, and $\mu$ remain the same. Theorem~\ref{thm:unsupplied-separation}, proved in Subsection~\ref{app:unsupplied-separation-proof}, shows that such additions can nevertheless increase the number of exact-line-search \algname{FW} updates without bound.

For a boundary minimizer, $\eta(x_k)$ can approach zero, so \eqref{eq:coverage-rate} need not give a uniform linear rate. Consider the triangle in Theorem~\ref{thm:diameter-lower}. Let $x=(u,y)$ with $0<y\le1$, $r=\norm{x}_2$, and $r<d_{\min}\eqdef\min\{\norm{x-(-R,0)}_2,\norm{x-(R,0)}_2\}$. Each projected bottom endpoint has height at least $y(1-r/d_{\min})$, and the projected top endpoint has height at least $y$. The point defining \eqref{eq:coverage} has height $(1-\eta(x))y$. Thus
\begin{equation*}
 \eta(x)\finalrel{\eqref{eq:coverage},\eqref{eq:project}}{\le} \frac r{d_{\min}}.
\end{equation*}
Along the positive-height trajectory of Theorem~\ref{thm:diameter-lower}, $r\to0$ and $d_{\min}\to R$. The coverage therefore vanishes. Although coverage is positive at every iterate, it has no uniform positive lower bound along this trajectory.

\subsection{Comparison in three dimensions}\label{app:unsupplied-separation-proof}
We prove Theorem~\ref{thm:unsupplied-separation}.

\begin{proof}[Proof of Theorem~\ref{thm:unsupplied-separation}]
Use Euclidean coordinates $(u,y,z)$ and write $a=(0,1,0)$, $w_{s,t}=(s/2,-1/2,t/2)$ for $s,t\in\{-1,1\}$, and $b_s=(sR,-1,0)$ for the seven supplied points in \eqref{eq:unsupplied-polytope}.

\emph{Geometry and the minimizer.} All seven points are extreme. The point $a$ uniquely maximizes $y$, and $b_s$ uniquely maximizes $su$. For a fixed $w_{s,t}$, the functional $tz+su/(4R)$ takes value $1/2+1/(8R)$ there. Its values at the other three $w$'s are strictly smaller, at either $b$ are at most $1/4$, and at $a$ are zero. Thus this functional is uniquely maximized at $w_{s,t}$, proving that it is a vertex.

The five nearby vertices span the pyramid
\begin{equation*}
 T\eqdef\operatorname{conv}\{a,w_{s,t}:s,t\in\{-1,1\}\}
 =\{(u,y,z):y\ge-1/2,\ y+3|u|\le1,\ y+3|z|\le1\}.
\end{equation*}
This identity follows by taking horizontal sections: at height $y\in[-1/2,1]$, the square has half-side $(1-y)/3$. All its listed vertices have norm at most one. The distances from zero to the base and the four side planes are respectively $1/2$ and $1/\sqrt{10}$. Consequently
\begin{equation*}
 B_2(0,1/\sqrt{10})\subseteq
 T\subseteq B_2(0,1).
\end{equation*}
In particular, zero is an interior point of $X_R$, is not supplied, and is the unique minimizer of $f(x)=\norm{x}_2^2/2$. The Hessian is $\mathbf I$, so $L=\mu=1$.

\emph{The \algname{PVD} bounds.} Applying \eqref{eq:coverage-linear} to these five points, with $\delta=1/\sqrt{10}$ and $B=1$, gives $\Delta_k^{\mathrm{PVD}}\le\frac12(9/10)^k$ for every minimizing choice, since $\Delta_0=1/2$.

The first update can also be computed exactly. Since $L=1$, the quadratic model equals the objective change. The best point on a segment to $w_{s,t}$ has fraction $6/11$, while the best point on a segment to $b_s$ has fraction $2/(R^2+4)$. Their objective values are
\begin{equation}\label{eq:unsupplied-first}
 f\left(a+\frac6{11}(w_{s,t}-a)\right)=\frac1{11},
 \qquad
 f\left(a+\frac2{R^2+4}(b_s-a)\right)=\frac{R^2}{2(R^2+4)}>\frac1{11}.
\end{equation}
The current point has value $1/2$. Thus every \algname{PVD} first step chooses one of the four nearby vertices and reaches $(3s/11,2/11,3t/11)$. Every tie choice therefore gives $\Delta_1^{\mathrm{PVD}}=1/11<1/4$. Since $\Delta_0=1/2$, exactly one update is needed to reach the target.

\emph{The \algname{FW} lower bound.} We show that the linear oracle repeatedly selects a distant vertex and that exact line search then takes a step of size at most $4/R^2$. This keeps the height, and hence the objective error, above the required threshold. Put $K=\lfloor R^2/32\rfloor$. We prove by induction that, for $0\le k\le K$, $x_k=(u_k,y_k,0)$ and
\begin{equation}\label{eq:unsupplied-invariant}
 h_k\eqdef u_k^2+y_k^2\le1,\qquad
 y_k\ge1-\frac{8k}{R^2}\ge\frac34,
 \qquad R|u_k|=h_k+y_k\quad(k\ge1).
\end{equation}
At $k=0$, $x_0=a$. The linear values of $a$, the four nearby vertices, and the two distant vertices are respectively $1$, $-1/2$, and $-1$. Thus the first selected vertex is either $b_{-1}$ or $b_1$. Exact line search toward $b_s$ gives the fraction in \eqref{eq:unsupplied-first}, so the first step lies in the plane $z=0$.

Suppose these assertions hold at update $k<K$, with the last identity required only when $k\ge1$. At a point $(u,y,0)$ with $y>0$, the smallest linear values among the distant and nearby points are
\begin{equation*}
 \min_s\ip{(u,y,0)}{b_s}\finalrel{\eqref{eq:unsupplied-polytope}}{=}-R|u|-y
 \finalrel{\eqref{eq:unsupplied-invariant}}{<}-\frac{|u|}{2}-\frac y2
 \finalrel{\eqref{eq:unsupplied-polytope}}{=}\min_{s,t}\ip{(u,y,0)}{w_{s,t}}.
\end{equation*}
The linear-model value at $a$ is $y>0$. Hence the oracle chooses the distant vertex opposite to the sign of $u$, with either sign allowed when $u=0$. Writing $h=u^2+y^2$, exact line search gives
\begin{equation*}
 \beta=\frac{h+R|u|+y}{(R+|u|)^2+(y+1)^2},\qquad 0<\beta<1,
 \qquad \beta\finalrel{\eqref{eq:unsupplied-invariant}}{\le} \frac4{R^2}.
\end{equation*}
For $k=0$, the last bound follows directly from $\beta=2/(R^2+4)$. For $k\ge1$, its numerator is $2(h+y)\le4$, and the denominator is at least $R^2$. The numerator is positive, and the denominator exceeds it by $R^2+1+R|u|+y>0$, so the minimizing fraction lies strictly between zero and one. Exact line search cannot increase the objective, so $h_{k+1}\le h_k\le1$. In particular, $y_k\le1$. Moreover,
\begin{equation*}
 y_{k+1}=y_k-\beta(y_k+1)
 \finalrel{\eqref{eq:unsupplied-invariant}}{\ge}
 1-\frac{8(k+1)}{R^2}\ge\frac34.
\end{equation*}
Because the minimizing fraction lies in $(0,1)$, the derivative along the selected segment vanishes: $\ip{x_{k+1}}{b_s-x_k}=0$ for the selected sign $s$. Multiplying this identity by $1-\beta$ yields $\ip{x_{k+1}}{b_s-x_{k+1}}=0$, and hence $sRu_{k+1}-y_{k+1}=h_{k+1}$. The positive height implies $su_{k+1}>0$, proving the last identity of \eqref{eq:unsupplied-invariant}. The induction therefore holds for either initially selected vertex. Consequently,
\begin{equation*}
 \Delta_k^{\mathrm{FW}}=\frac{h_k}{2}\ge\frac{y_k^2}{2}
 \finalrel{\eqref{eq:unsupplied-invariant}}{\ge}
 \frac12\left(1-\frac{8k}{R^2}\right)^2\ge\frac9{32}>\frac14
 \qquad(0\le k\le K).
\end{equation*}
Thus reaching objective error at most $1/4$ requires at least $\lfloor R^2/32\rfloor+1$ updates, which is strictly more than $R^2/32$.
\end{proof}

The comparison varies only $R$: the dimension, number of vertices, objective conditioning, initial error, and target accuracy remain fixed. As the two distant vertices move farther away, the \algname{FW} update count grows without bound, while \algname{PVD} reaches the target in one update. All supplied points are vertices, and the minimizer is not among them.

\subsection{Matching lower bound}\label{app:diameter-lower-proof}
We prove Theorem~\ref{thm:diameter-lower}.

\begin{proof}[Proof of Theorem~\ref{thm:diameter-lower}]
\emph{Geometry and objective.} Denote the three supplied points in Theorem~\ref{thm:diameter-lower} by $v_-=(-R,0)$, $v_+=(R,0)$, and $w=(0,1)$. The Hessian of $f$ is $\mathbf I$, so $L=\mu=1$. The origin is feasible, is the unique minimizer, and is not supplied. Its unique convex representation assigns zero weight to $w$ and equal weights to $v_-$ and $v_+$. Consequently, $V_\star=R^2$, $\Delta_0=1/2$, $\norm{x_0-x_\star}_2=R_0=1$, and $D=2R$. Indeed, the initial sublevel set lies in the unit disk and contains $x_0$. The diameter is attained between the two bottom vertices because $2R>\sqrt{R^2+1}$ for $R>1$.

\emph{The update recurrence.} With $L=1$, the quadratic model equals the objective change:
\begin{equation}\label{eq:triangle-exact-model}
 f(x+\beta(v_i-x))-f(x)
 = q_i(\beta)
 \qquad(0\le\beta\le1).
\end{equation}
Thus \algname{PVD} minimizes the objective over all vertex segments. At the initial point $w$, the two bottom segments give the same decrease. Suppose the first update selects $v_+$. The other choice gives a reflected trajectory with the same objective values. Direct minimization gives
\begin{equation}\label{eq:triangle-first}
 \beta_0\finalrel{\eqref{eq:triangle-exact-model},\eqref{eq:beta}}{=} \frac1{R^2+1},\qquad
 x_1=(u_1,y_1)=\left(\frac R{R^2+1},\frac{R^2}{R^2+1}\right),\qquad
 h_1\eqdef\norm{x_1}_2^2=\frac{R^2}{R^2+1}.
\end{equation}
Write $x_k=(u_k,y_k)$ and $h_k\eqdef u_k^2+y_k^2$. We show by induction that, for every $k\ge1$,
\begin{equation}\label{eq:triangle-invariant}
 0<h_k=R|u_k|\le y_k,\qquad h_k<\min\{1,R^2\}.
\end{equation}
It holds at $k=1$ by \eqref{eq:triangle-first}. Suppose it holds at the current point $x=(u,y)$, and write $h=u^2+y^2$ and $\sigma=\operatorname{sign}(u)$. For each candidate $v$, write $a_v=\ip{x}{x-v}$ for its linear-model decrease. The bottom vertex with the same sign as $u$, the opposite bottom vertex, and the top vertex $w$ give, respectively,
\begin{equation*}
 a_{\rm same}\finalrel{\eqref{eq:triangle-invariant}}{=} 0,
 \qquad a_{\rm opp}\finalrel{\eqref{eq:triangle-invariant}}{=} 2h>0,
 \qquad a_w\finalrel{\eqref{eq:triangle-invariant}}{=} h-y\le0.
\end{equation*}
Thus only the segment toward the opposite bottom vertex can decrease the objective. Its squared length and its unique minimizing fraction are
\begin{equation*}
 d_{\rm opp}^2\finalrel{\eqref{eq:triangle-invariant}}{=} R^2+3h,
 \qquad \beta\finalrel{\eqref{eq:beta},\eqref{eq:triangle-invariant}}{=} \frac{2h}{R^2+3h}\in(0,1).
\end{equation*}
Substitution into $x^+=(1-\beta)x+\beta(-\sigma R,0)$ gives
\begin{equation}\label{eq:triangle-recurrence}
 h^+=
 \frac{h(R^2-h)}{R^2+3h},\qquad
 y^+= \frac{y(R^2+h)}{R^2+3h},\qquad
 u^+= -\sigma\frac{h^+}{R}.
\end{equation}
For the first equality, exact segment minimization reduces the squared norm by $(2h)^2/(R^2+3h)$. For the last equality, substitute $u=\sigma h/R$ into the first coordinate of the update. In particular $0<h^+<h<\min\{1,R^2\}$, and
\[
 \frac{h^+}{y^+}\finalrel{\eqref{eq:triangle-recurrence}}{=}
 \frac h y\frac{R^2-h}{R^2+h}
 \finalrel{\eqref{eq:triangle-invariant}}{\le} 1.
\]
This proves \eqref{eq:triangle-invariant} and \eqref{eq:triangle-recurrence} for every update. After the first tie, \algname{PVD} uniquely selects the opposite bottom vertex.

\emph{Agreement with \algname{FW}.} The \algname{FW} linear-model values for the opposite, same-sign, and top vertices are $-h,h,y$, respectively, so its oracle chooses the same opposite vertex. Exact line search gives the same fraction by \eqref{eq:triangle-exact-model}. Its first tie is the same bottom-vertex tie. Thus the two methods have identical iterates when the initial tie is resolved in the same way.

\emph{The asymptotic rate.} The positive decreasing sequence $h_k$ tends to zero: passing its limit through \eqref{eq:triangle-recurrence} leaves zero as the only nonnegative fixed point. Moreover,
\begin{equation}\label{eq:triangle-reciprocal}
 \frac1{h_{k+1}}-\frac1{h_k}
 \finalrel{\eqref{eq:triangle-recurrence}}{=} \frac4{R^2-h_k}
 \longrightarrow\frac4{R^2}.
\end{equation}
Summing this identity from $1$ to $k-1$ and taking arithmetic means yields $(1/h_k)/k\to4/R^2$. Since $\Delta_k=h_k/2$ and $V_\star=R^2$, we obtain $k\Delta_k\to R^2/8=V_\star/8$, proving \eqref{eq:diameter-lower-limit}.

\emph{The number of updates.} To bound the updates needed for $\Delta_k\le1/4$, use $h_j<1$ in \eqref{eq:triangle-reciprocal}. Summing gives
 \begin{equation*}
 \frac1{h_k}\finalrel{\substack{\eqref{eq:triangle-first},\eqref{eq:triangle-reciprocal}\\\eqref{eq:triangle-invariant}}}{\le}
 1+R^{-2}+\frac{4(k-1)}{R^2-1}\qquad(k\ge1).
\end{equation*}
Since $\Delta_k=h_k/2$, this yields the explicit lower bound
\begin{equation*}
 \Delta_k\finalrel{\substack{\eqref{eq:triangle-first},\eqref{eq:triangle-reciprocal}\\\eqref{eq:triangle-invariant}}}{\ge} \frac1{2\left(1+R^{-2}+4(k-1)/(R^2-1)\right)}\qquad(k\ge1).
\end{equation*}
Therefore $\Delta_k\le1/4$ requires $1+R^{-2}+4(k-1)/(R^2-1)\ge2$. Rearranging yields $k\ge1+(R^2-1)^2/(4R^2)$, completing the proof.
\end{proof}

\paragraph{Sharpness of the bound.}
The required number of updates grows with $R$, although $L$, $\mu$, $\Delta_0$, the initial distance, $R_0$, the dimension, and the number of vertices remain fixed. In fact, \eqref{eq:triangle-first} and \eqref{eq:triangle-recurrence} give $\Delta_k\to1/2$ as $R\to\infty$ for every fixed $k$. Thus these fixed quantities alone cannot give a convergence bound that tends uniformly to zero.

Theorem~\ref{thm:rates} below gives $\Delta_k\le2V_\star/(k+2)+2/(k+2)^2$ on this family, while \eqref{eq:diameter-lower-limit} shows that $\Delta_k\sim V_\star/(8k)$. Thus its leading $V_\star/k$ term is sharp up to an absolute constant.

\subsection{Representation bounds}\label{app:representation-rate}
Under strong convexity, the minimizer $x_\star$ is unique. The following bound separates a term proportional to $V_\star/k$ from a term depending on the initial error that decays as $1/k^2$.

\begin{theorem}[Representation bounds]\label{thm:rates}
Under \Cref{ass:hull,ass:smooth,ass:strong}, let $\kappa\eqdef L/\mu$ and let $\rho=1$ for an inner-product norm and $\rho=2$ otherwise. Rule \eqref{eq:intro-rule} satisfies, for every $k\ge0$,
\begin{equation}\label{eq:rate}
 \Delta_k\le\frac{2\rho LV_\star}{k+2\rho\kappa}+\Delta_0\left(\frac{2\rho\kappa}{k+2\rho\kappa}\right)^2.
\end{equation}
If there exists $j\in\{1,\ldots,m\}$ such that $x_\star=v_j$ (the algorithm need not know $j$), then
\begin{equation}\label{eq:linear}
 \Delta_k\le(1-\mu/L)^k\Delta_0.
\end{equation}
For $\mu=L$, the last conclusion means exact optimality after at most one update.
\end{theorem}
\begin{proof}[Proof of Theorem~\ref{thm:rates}]
\emph{Averaging squared distances.} We use the inequality below with $\rho=1$ for an inner-product norm and $\rho=2$ otherwise. More generally, the argument applies to any $\rho\in[1,2]$ satisfying it: for every integer $r\ge1$, every $u,z_1,\ldots,z_r\in\R^d$, and all weights $\lambda_i\ge0$ with $\sum_i\lambda_i=1$ and $\sum_i\lambda_i z_i=0$,
\begin{equation}\label{eq:norm-average}
 \sum_i\lambda_i\norm{u+z_i}^2\le\rho\left(\norm{u}^2+\sum_i\lambda_i\norm{z_i}^2\right).
\end{equation}
Every norm admits $\rho=2$ by the triangle inequality and $(a+b)^2\le2a^2+2b^2$. An inner-product norm admits $\rho=1$ by cancellation of the mean-zero cross term. These justify the main-text choices. Any smaller valid constant also gives the stated bounds. The proof establishes the more informative recurrence, for every $k\ge0$ and $\beta\in[0,1/(\rho\kappa)]$,
\begin{equation}\label{eq:varrec}
 \Delta_{k+1}\le(1-\beta)\Delta_k+\frac{\rho L}{2}\beta^2 V_\star.
\end{equation}

\emph{The recurrence.} Fix weights attaining \eqref{eq:variance}. At an iterate $x$, write $g=\nabla f(x)$, $a_i=\ip{g}{x-v_i}$, and $d_i=\norm{v_i-x}$. Since $\sum_i\lambda_i(v_i-x_\star)=0$, the linear identity and squared-norm comparison are
\begin{equation}\label{eq:identities}
 \sum_i\lambda_i a_i\finalrel{\eqref{eq:variance}}{=} \ip g{x-x_\star},\qquad
 \sum_i\lambda_i d_i^2\finalrel{\eqref{eq:variance},\eqref{eq:norm-average}}{\le} \rho\bigl(\norm{x-x_\star}^2+V_\star\bigr).
\end{equation}
For any $\beta\in[0,1]$, the minimum model value is no greater than the weighted average at this common $\beta$. Writing $\Delta=f(x)-f_\star$ and $\Delta^+=f(x^+)-f_\star$ gives
\begin{align}
 \Delta^+&\finalrel{\eqref{eq:master}}{\le} \Delta+\sum_i\lambda_i q_i(\beta)\nonumber\\
 &\finalrel{\eqref{eq:model},\eqref{eq:identities}}{=} \Delta-\beta\ip g{x-x_\star}+\frac{L\beta^2}{2}\sum_i\lambda_i d_i^2\nonumber\\
 &\finalrel{\eqref{eq:identities},\eqref{eq:strong}}{\le} (1-\beta)\Delta+\frac{\beta(\rho L\beta-\mu)}2\norm{x-x_\star}^2+\frac{\rho L\beta^2}{2}V_\star.\label{eq:beforecancel}
\end{align}
For $\beta\le\mu/(\rho L)$ the distance term is nonpositive, proving \eqref{eq:varrec}.

\emph{The representation bound.} Set $a\eqdef2\rho\kappa\ge2$, $C\eqdef2\rho LV_\star$, and use the comparison values $\beta_k\eqdef2/(k+a)$. They belong to $[0,\mu/(\rho L)]$. Define $u_k\eqdef C/(k+a)$. Direct algebra, with $s=k+a$, yields
\begin{equation}\label{eq:super}
 (1-2/s)u_k+C/s^2=C/s-C/s^2\le C/(s+1)=u_{k+1}.
\end{equation}
Since $1-\beta_k\ge0$, induction gives
\[
 \Delta_k\finalrel{\eqref{eq:varrec},\eqref{eq:super}}{\le} u_k+\Delta_0\prod_{j=0}^{k-1}\left(1-\frac2{j+a}\right)
 \le u_k+\Delta_0\left(\frac a{k+a}\right)^2.
\]
The product bound follows by multiplying $1-2/s\le(s/(s+1))^2$ for $s\ge2$. An empty product is one. This proves \eqref{eq:rate}.

\emph{A supplied minimizer.} If $x_\star=v_j$ is supplied, compare the selected model with the segment toward $x_\star$. For every $\beta\in[0,1]$,
\begin{equation}\label{eq:single-comparison}
 \Delta^+\finalrel{\eqref{eq:master},\eqref{eq:strong}}{\le}
 (1-\beta)\Delta+\frac{\beta(L\beta-\mu)}2\norm{x-x_\star}^2.
\end{equation}
Taking $\beta=\mu/L$ cancels the last term and iterating proves \eqref{eq:linear} in any norm. If $\mu=L$, one comparison with $\beta=1$ proves optimality after one update.
\end{proof}

\paragraph{Relation to the diameter.}
For any solution representation supported on points of diameter $D_\star$, convexity of the squared norm gives
\begin{equation}\label{eq:variance-diameter}
 \sum_i\lambda_i\norm{v_i-x_\star}^2
 \finalrel{\eqref{eq:variance}}{=}\sum_i\lambda_i\norm{\sum_j\lambda_j(v_i-v_j)}^2
 \le\sum_{i,j}\lambda_i\lambda_j\norm{v_i-v_j}^2\le D_\star^2.
\end{equation}
Thus $V_\star\le D^2$ in every norm. The minimum is attained, and a zero value forces every positive-weight point to equal $x_\star$. Conversely a supplied solution has a one-point representation of zero variance. In an inner-product norm, expansion gives the sharper identity
\begin{equation}\label{eq:pairvariance}
 \sum_i\lambda_i\norm{v_i-x_\star}^2=\frac12\sum_{i,j}\lambda_i\lambda_j\norm{v_i-v_j}^2.
\end{equation}
Indeed, expanding the double sum leaves twice $\sum_i\lambda_i\norm{v_i}^2-\norm{x_\star}^2$, which is twice the variance. Thus $V_\star\le D_\star^2/2$ in an inner-product norm.

\subsection{Conditioning and choice of norm}\label{app:conditioning}
Theorem~\ref{thm:rates} depends on the condition number $\kappa=L/\mu$. We examine the case $\kappa=1$ and how the choice of norm affects these constants.

\paragraph{Condition number one.}
Suppose $L=\mu$. For every $x\in X$, supplied point $v_i$, and $\beta\in[0,1]$, the smoothness bound \eqref{eq:smooth} and strong convexity \eqref{eq:strong} give
\begin{equation}\label{eq:condition-one-exact}
 f(x+\beta(v_i-x))-f(x)
 \finalrel{\eqref{eq:smooth},\eqref{eq:strong}}{=}
 \beta\ip{\nabla f(x)}{v_i-x}+\frac\mu2\beta^2\norm{v_i-x}^2.
\end{equation}
Thus the model with a single smoothness constant is exact on every candidate segment. If $x_\star$ is supplied, minimizing that model attains $f_\star$. When the minimizer is not supplied, condition number one alone does not ensure a one-step solution.

\begin{example}[Choice of norm]
A matched inner-product norm can have a much smaller condition number than the Euclidean norm. Let $M>1$, supply $0,e_1,e_2$ in $\R^2$, and set
\begin{equation*}
 f(x)\eqdef\frac12(Mx_1^2+x_2^2),\qquad
 \norm{x}\eqdef\sqrt{Mx_1^2+x_2^2},\qquad
 X\eqdef\operatorname{conv}\{0,e_1,e_2\}.
\end{equation*}
Expansion of this explicit quadratic gives
\begin{equation*}
 f(z)-f(x)-\ip{\nabla f(x)}{z-x}
 = \frac12\norm{z-x}^2.
\end{equation*}
Hence $L=\mu=1$ and $\rho=1$ in the chosen norm. The Euclidean constants are $L_2=M$ and $\mu_2=1$, so its Euclidean condition number is $M$. Because $0$ is supplied, its segment is available from every iterate, and the exact model returns it in one update.
\end{example}

\paragraph{The $\ell_1$ norm.} The possibility of $L=\mu$ also depends on the norm. For $\norm{\cdot}=\norm{\cdot}_1$, equality $L=\mu>0$ is impossible when the affine dimension of $X$ is at least two, even under the segment-only upper assumption. To see this, fix any supplied $v$. Equation~\eqref{eq:condition-one-exact} makes the restriction to $[v,x]$ a quadratic with second derivative $\mu\norm{x-v}_1^2$. Differentiating this one-dimensional quadratic at $v$ gives
\begin{equation}\label{eq:condition-one-centered}
 f(x)\finalrel{\eqref{eq:condition-one-exact}}{=}
 f(v)+\ip{\nabla f(v)}{x-v}+\frac\mu2\norm{x-v}_1^2\qquad(x\in X).
\end{equation}
Choose a relatively open neighborhood inside $X$ avoiding the finitely many coordinate hyperplanes $x_j=v_j$ that do not contain its affine hull. On this neighborhood the coordinate signs are fixed, so $\norm{x-v}_1=s^\top(x-v)$ for a fixed sign vector $s$ (identically zero coordinates may be assigned sign zero). The last term of \eqref{eq:condition-one-centered} is therefore a quadratic of rank at most one on the affine hull. Since the direction space of the affine hull has dimension at least two, the single linear equation $s^\top h=0$ has a nonzero solution $h$ in that space. Along a sufficiently short segment in that direction, \eqref{eq:condition-one-centered} is affine, contradicting \Cref{ass:strong}. In affine dimension one, all norms are constant multiples of absolute value along the feasible line, so the intrinsic condition number does not change with the norm.

\subsection{Individual smoothness constants}\label{sec:individual-smoothness}
We extend the radius rule by allowing a separate smoothness constant $L_i$ for each supplied point $v_i$. Each constant bounds the objective along every segment from a current point $x\in X$ toward $v_i$.

\begin{assumption}[Smoothness along vertex segments]\label{ass:vertex-smooth}
The objective is differentiable on a neighborhood of $X$ and convex on $X$. For each supplied point $v_i$, a known constant $L_i>0$ satisfies
\begin{equation}\label{eq:vertex-smooth}
 f(x+\beta(v_i-x))\le f(x)+\beta\ip{\nabla f(x)}{v_i-x}+\frac{L_i\beta^2}{2}\norm{v_i-x}^2
\end{equation}
for every $x\in X$ and $\beta\in[0,1]$.
\end{assumption}
Global $L$-smoothness in \Cref{ass:smooth} implies \Cref{ass:vertex-smooth} with $L_i=L$: substitute $z=x+\beta(v_i-x)$ into \eqref{eq:smooth}. The new assumption requires the upper bound only along segments toward supplied points and permits smaller constants for individual points. If a global bound $L$ is also known, each $L_i$ may be replaced by $\min\{L_i,L\}$.

These segment bounds are related to the curvature constant $C_f$ used in Frank--Wolfe analysis \citep{jaggi}. That constant controls the linearization error uniformly over all feasible segments and satisfies $C_f\le LD^2$ under global $L$-smoothness. Using a separate coefficient $L_i$ for each supplied point allows the update to exploit differences between these segments, with displacement measured in the chosen norm.

At a current point $x$, write $g=\nabla f(x)$. We retain the linear minimization in Algorithm~\ref{alg:projected-vertices}: for each radius $t$, only projected endpoints with the smallest linear-model value are eligible. Among these endpoints and all radii, we maximize the guaranteed decrease using the corresponding $L_i$:
\begin{equation}\label{eq:individual-radius}
 I_x(t)\eqdef\argmax_i\ip g{x-p_i(t)},\qquad
 (t_\star,i_\star)\in\argmax_{\substack{t\ge0\\i\in I_x(t)}}\left\{\ip g{x-p_i(t)}-\frac{L_i}{2}t^2\right\}.
\end{equation}
The update is $x^+=p_{i_\star}(t_\star)$. If all $L_i=L$, this rule recovers \eqref{eq:intro-rule}. If each $L_i\le L$, its guaranteed decrease is at least as large as that of the common-$L$ rule at the same current point.

The following proposition establishes these claims and extends the convergence bounds to this rule. Define
\begin{equation}\label{eq:individual-certificate}
 H_i(t)\eqdef\ip g{x-p_i(t)},\qquad
 \Phi_i(t)\eqdef H_i(t)-\frac{L_i}{2}t^2,\qquad
 \Gamma_x\eqdef\max_{\substack{t\ge0\\i\in I_x(t)}}\Phi_i(t).
\end{equation}
The restriction $i\in I_x(t)$ ensures that the selected endpoint minimizes the linear model, as required by Algorithm~\ref{alg:projected-vertices}. Among tied linear minimizers, \eqref{eq:individual-radius} chooses a pair with the largest guaranteed decrease.

\begin{proposition}[Individual radius selection]\label{prop:individual-radius}
Under \Cref{ass:hull,ass:vertex-smooth}, the maximum in \eqref{eq:individual-certificate} is attained. Every maximizing pair in \eqref{eq:individual-radius} gives a valid update of Algorithm~\ref{alg:projected-vertices}. Let $\Lambda$ be any common upper bound on the individual constants, so $\Lambda\ge\max_i L_i$. Then
\begin{equation}\label{eq:individual-master}
 f(x^+)\le f(x)-\Gamma_x
 \le f(x)+\min_{i,\,0\le\beta\le1}\left\{-\beta \ip{g}{x-v_i}+\frac{\Lambda\beta^2}{2}\norm{v_i-x}^2\right\}\le f(x).
\end{equation}
If all $L_i=L$, the policy gives exactly the updates of \eqref{eq:intro-rule}. Writing $\overline L\eqdef\max_i L_i$, its iterates satisfy both convex bounds \eqref{eq:baseline}--\eqref{eq:diameter-free} with $L=\overline L$. If \Cref{ass:strong} also holds, then, for any $\rho$ satisfying \eqref{eq:norm-average}, the recurrence \eqref{eq:varrec} and bounds \eqref{eq:rate}--\eqref{eq:linear} hold with the common coefficient $\overline L$.
\end{proposition}

\begin{proof}
\emph{Existence of a maximizing pair.} Each $H_i$ is continuous. Put $R_x\eqdef\max_i \norm{v_i-x}$. For $t\ge R_x$, every projection equals its supplied point, so every $H_i(t)$ and the index set $I_x(t)$ are constant. Replacing such $t$ by $R_x$ cannot reduce any $\Phi_i(t)$. Thus it suffices to maximize over $0\le t\le R_x$. For each index, the set of radii where $H_i(t)\ge H_j(t)$ for every $j$ is closed. The feasible set is therefore a finite union of compact sets, and is nonempty because all indices are feasible at $t=0$. Continuity proves attainment.

\emph{Descent.} For any feasible pair $(t,i)$, write $y=p_i(t)$. Its displacement is $\alpha_i(t)(v_i-x)$ and has length at most $t$. Consequently,
\begin{equation}\label{eq:individual-descent}
 f(y)\finalrel{\eqref{eq:vertex-smooth}}{\le} f(x)+\ip g{y-x}+\frac{L_i}{2}\norm{y-x}^2
 \finalrel{\eqref{eq:project},\eqref{eq:individual-certificate}}{\le} f(x)-H_i(t)+\frac{L_i}{2}t^2\finalrel{\eqref{eq:individual-certificate}}{=}f(x)-\Phi_i(t).
\end{equation}
This proves the first inequality in \eqref{eq:individual-master}.

\emph{Comparison with a common coefficient.} Let $\Psi_x^{\Lambda}$ denote \eqref{eq:radius-certificate} with $L$ replaced by $\Lambda$. If $i\in I_x(t)$, then
\begin{equation}\label{eq:individual-dominance}
 \Phi_i(t)\finalrel{\eqref{eq:individual-radius},\eqref{eq:individual-certificate}}{=}
 \max_j H_j(t)-\frac{L_i}{2}t^2
 \ge\max_j H_j(t)-\frac{\Lambda}{2}t^2
 \finalrel{\eqref{eq:radius-certificate}}{=} \Psi_x^{\Lambda}(t).
\end{equation}
The model-equivalence identity \eqref{eq:equivalence} holds for any positive quadratic coefficient. Applying it with coefficient $\Lambda$ gives
\begin{equation*}
 \Gamma_x\finalrel{\eqref{eq:individual-dominance}}{\ge}
 \max_{t\ge0}\Psi_x^{\Lambda}(t)
 \finalrel{\eqref{eq:equivalence}}{=}
 -\min_{i,\,0\le\beta\le1}\left\{-\beta \ip{g}{x-v_i}+\frac{\Lambda\beta^2}{2}\norm{v_i-x}^2\right\}.
\end{equation*}
Together with \eqref{eq:individual-descent}, this gives \eqref{eq:individual-master}. Choosing $\beta=0$ gives model value zero, so the minimum in \eqref{eq:individual-master} is nonpositive and $f(x^+)\le f(x)$. If all constants are $L$, equality holds in \eqref{eq:individual-dominance} for every admissible endpoint, so the maximizing radii and endpoint choices are exactly those of Theorem~\ref{thm:equivalence}.

\emph{Convergence bounds.} The proofs in Subsections~\ref{app:diameter-free-proof} and \ref{app:representation-rate} apply to this extension after replacing their initial model comparison by \eqref{eq:individual-master} with $\Lambda=\overline L=\max_i L_i$. The resulting recurrences are unchanged, with $L$ replaced by $\overline L$. For the baseline convex rate, choose a global linear-minimizing vertex and use $\ip{g}{x-v_i}\ge f(x)-f_\star$ and $\norm{v_i-x}\le D$ in \eqref{eq:individual-master}. This gives precisely \eqref{eq:fwrec} with $L=\overline L$, so the same induction proves \eqref{eq:baseline}. For \eqref{eq:diameter-free}, replace the first model comparison in \eqref{eq:diameter-free-rec} by \eqref{eq:individual-master} with $\Lambda=\overline L$. The rest uses only convexity, the mean-zero representation, and objective monotonicity, all of which remain valid. Hence its recurrence and induction give the identical bound. Under \Cref{ass:strong}, average the model minimum over a representation attaining \eqref{eq:variance}. The representation comparison \eqref{eq:identities} and calculation \eqref{eq:beforecancel} then hold with $L=\overline L$ and any $\rho$ satisfying \eqref{eq:norm-average}. Their scalar recurrence proves \eqref{eq:rate}. The direct supplied-solution comparison \eqref{eq:single-comparison} proves \eqref{eq:linear}.
\end{proof}

\paragraph{Extension of the iteration comparisons.}
The individual-coefficient rule also satisfies the upper bounds on \algname{PVD} updates in Theorem~\ref{thm:separation}, Theorem~\ref{thm:geometric-separation}, Proposition~\ref{prop:product-separation}, and Proposition~\ref{prop:perturbed-separation} whenever $L_i\le2$ for every supplied point. Applying \eqref{eq:individual-master} with $\Lambda=2$ permits the same comparison with a half-step toward the supplied minimizer. Each update therefore reduces the objective error by at least a factor of $1/2$, giving the same iteration bounds. For the variants with condition number one, $L_i\le1$ gives convergence in one update. Under the affine transformation in Subsection~\ref{app:affine}, the condition $L_i\le L_T$ similarly preserves \eqref{eq:affine-adaptive-rate}. The accompanying \algname{FW} lower bounds and exact line-search trajectories remain unchanged.

The restriction $i\in I_x(t)$ keeps the selected endpoint a minimizer of the linear model at radius $t$. The following example shows why independently minimizing the segment models with their own $L_i$ can give a different update.

\begin{example}[Independent model minimization]\label{app:individual-counterexample}
Independently minimizing the segment models can give an update that Algorithm~\ref{alg:projected-vertices} cannot produce at any radius. At a point $x$, with $g=\nabla f(x)$, this alternative chooses
\begin{equation}\label{eq:individual-joint}
 (i,\beta)\in\argmin_{\substack{1\le i\le m\\0\le\beta\le1}}
 \left\{-\beta \ip{g}{x-v_i}+\frac{L_i\beta^2}{2}\norm{v_i-x}^2\right\},\qquad
 x^+=x+\beta(v_i-x).
\end{equation}
Its explicit fractions and gains, for $\norm{v_i-x}>0$, are
\begin{equation*}
 \widehat\beta_i\eqdef\min\left\{1,\frac{\max\{\ip{g}{x-v_i},0\}}{L_i\norm{v_i-x}^2}\right\},\qquad
 \widehat G_i\eqdef\widehat\beta_i \ip{g}{x-v_i}-\frac{L_i}{2}\widehat\beta_i^2\norm{v_i-x}^2.
\end{equation*}
For $\norm{v_i-x}=0$, set both quantities to zero. For each segment, $\widehat\beta_i$ minimizes its quadratic model, and $\widehat G_i$ is the corresponding predicted decrease. Thus choosing an index with the largest $\widehat G_i$ solves \eqref{eq:individual-joint}. Since the zero step is feasible, this gain is nonnegative. The upper bound \eqref{eq:vertex-smooth} then gives $f(x^+)\le f(x)-\widehat G_i\le f(x)$. However, Algorithm~\ref{alg:projected-vertices} need not produce this point for any radius. Consider the Euclidean example
\begin{equation*}
 X\eqdef\operatorname{conv}\{v_0=0,v_1=(1,0),v_2=(0,1)\},\qquad
 f(u,w)\eqdef\frac12(u^2+3w^2)-u-\frac65w.
\end{equation*}
Valid constants for all required segments are $L_0=L_2=3$ and $L_1=2$. To check the sharper bound, every $(u,w)\in X$ satisfies $0\le w\le1-u$, so the curvature ratio toward $v_1$ is
\begin{equation*}
 \frac{(1-u)^2+3w^2}{(1-u)^2+w^2}\le2
 \qquad\bigl((u,w)\ne v_1\bigr).
\end{equation*}
At $x=0$, the linear decreases toward $v_1$ and $v_2$ are $1$ and $6/5$, respectively, and both vertices are at unit distance. The best fractions and model decreases in \eqref{eq:individual-joint} are
\begin{equation*}
 (\widehat\beta_1,\widehat G_1)
 = \left(\frac12,\frac14\right),\qquad
 (\widehat\beta_2,\widehat G_2)
 = \left(\frac25,\frac6{25}\right).
\end{equation*}
Since $1/4>6/25$, the individual quadratic rule uniquely returns $(1/2,0)$. But for every $t>0$,
\begin{equation*}
 H_2(t)\finalrel{\eqref{eq:individual-certificate}}{=} \frac65\min\{1,t\}
 >\min\{1,t\}
 \finalrel{\eqref{eq:individual-certificate}}{=} H_1(t)>H_0(t)=0.
\end{equation*}
Algorithm~\ref{alg:projected-vertices} therefore always selects the projection of $v_2$ at a positive radius. At radius zero it stays at $0$. Thus the independently selected update violates the linear-minimization requirement in \eqref{eq:individual-radius}.
\end{example}

If $L=\mu$ and $x_\star$ is supplied, the common-coefficient model reaches the minimizer in one update, as shown in Subsection~\ref{app:conditioning}. By \eqref{eq:individual-master}, the individual-coefficient rule with $L_i\le L$ has at least the same guaranteed decrease and also reaches the minimizer in one update.

\paragraph{Computing the radius.}
The maximization in \eqref{eq:individual-radius} can be solved by checking finitely many candidate radii. As shown in the proof above, it suffices to consider $0\le t\le R_x$. First divide this range at the breakpoints and pairwise intersections of the functions $H_i(t)$. These functions are affine on each resulting interval, so the indices that maximize the linear decrease remain fixed in its interior. For each such index, maximize the quadratic $\Phi_i(t)=H_i(t)-L_it^2/2$ by checking its stationary point, if it lies in the interval, and the interval endpoints. At each boundary radius, check all tied linear maximizers. The pair with the largest value of $\Phi_i(t)$ solves \eqref{eq:individual-radius}. This procedure searches across the intervals in addition to evaluating the supplied points.

\subsection{Improvement from individual constants}\label{app:radius-example}
We give an example in which the individual-coefficient rule reaches the minimizer in one update, while the rule using the global smoothness constant takes only a partial step toward it. Both rules select the same projected vertex at every positive radius. The improvement comes from using a smaller smoothness constant along the segment toward the minimizer.

In the Euclidean norm, fix $M\ge2$ and set
\begin{equation}\label{eq:individual-example}
 \epsilon\eqdef M^{-2},\qquad
 X\eqdef\operatorname{conv}\{v_0=(0,0),v_+=(1,\epsilon),v_-=(1,-\epsilon)\},\qquad
 f(u,w)\eqdef\frac12(u^2+Mw^2).
\end{equation}
The global smoothness constant is $M$, and the unique minimizer is $v_0$. However, every $(u,w)\in X$ satisfies $|w|\le\epsilon u$, so the directions toward $v_0$ have much smaller curvature. For $(u,w)\ne0$, the curvature along this direction, divided by its squared Euclidean length, is $(u^2+Mw^2)/(u^2+w^2)$. Its maximum over $X$ is attained when $|w|=\epsilon u$, including at $v_+$ and $v_-$. Thus valid constants in \Cref{ass:vertex-smooth} are
\begin{equation}\label{eq:individual-example-constants}
 L_0\eqdef\frac{1+M\epsilon^2}{1+\epsilon^2},\qquad L_+=L_-=M,\qquad
 1\le L_0\le 1+M^{-3}.
\end{equation}
The constants for $v_+$ and $v_-$ follow from global smoothness. In particular, $L_0$ stays close to one as $M$ grows.

Start at $x=v_+$, and write $a\eqdef1+M\epsilon^2$ and $d\eqdef\norm{x}_2=\sqrt{1+\epsilon^2}$. The linear decreases at the projected vertices are
\begin{equation}\label{eq:individual-example-linear}
 H_0(t)\finalrel{\eqref{eq:individual-example},\eqref{eq:individual-certificate}}{=}a\min\{1,t/d\},\qquad
 H_-(t)\finalrel{\eqref{eq:individual-example},\eqref{eq:individual-certificate}}{=}2M\epsilon^2\min\{1,t/(2\epsilon)\},\qquad H_+(t)=0.
\end{equation}
For $0<t\le2\epsilon$, we have $H_0(t)>H_-(t)$ because $2\epsilon<d$ and $a/d>1/2\ge M\epsilon$. For $t>2\epsilon$, $H_-(t)$ is constant and $H_0(t)$ is nondecreasing, so the strict inequality persists. The projection of $v_0$ therefore uniquely minimizes the linear model at every positive radius.

The individual-coefficient rule maximizes $a\min\{1,t/d\}-L_0t^2/2$. Since $L_0=a/d^2$, the unique maximizing radius is $t_\star=d$, giving $x^+=v_0$ and guaranteed decrease $\Gamma_x=a/2=f(x)$. Hence this rule reaches the minimizer in one update. Using the global constant $L=M$ instead gives
\begin{equation*}
 t_M=\frac{a}{Md}\finalrel{\eqref{eq:individual-example-constants}}{=}\frac{L_0}{M}d<d,\qquad
 x_M^+=\left(1-\frac{L_0}{M}\right)x,\qquad
 f(x_M^+)=\left(1-\frac{L_0}{M}\right)^2f(x)>0.
\end{equation*}
Its largest guaranteed decrease is $\max_{t\ge0}\Psi_x^M(t)=a^2/(2Md^2)$. Consequently, as $M\to\infty$,
\begin{equation*}
 \frac{\Gamma_x}{\max_{t\ge0}\Psi_x^M(t)}
 =\frac{Md^2}{a}\finalrel{\eqref{eq:individual-example-constants}}{=}\frac{M}{L_0}\longrightarrow\infty.
\end{equation*}
Thus individual constants can improve the guaranteed decrease by an arbitrarily large factor, while preserving the projected vertex selected at each radius.

\section{Convergence bounds using weighted smoothness}\label{app:sharp}
The convergence bounds in Subsection~\ref{sec:individual-smoothness} use the largest individual smoothness constant. Here we refine those bounds by using a weighted average of coefficients that control the selected endpoints along the trajectory, with weights from a convex representation of the minimizer. This average can be smaller than the largest constant and yield a sharper convergence bound for the same individual-coefficient rule. Theorem~\ref{thm:sharp-rates} gives the weighted bounds, and Corollary~\ref{cor:weighted-improvement} states when they improve the earlier guarantees.

\subsection{Effective coefficients}\label{sec:weighted}
At a fixed radius $t$, the rule \eqref{eq:individual-radius} first restricts attention to the indices $I_x(t)$ that maximize the linear decrease. Among these indices, a smaller $L_j$ gives a larger guaranteed decrease. The coefficient used at that radius is therefore
\begin{equation}\label{eq:sharp-ell}
 \ell_x(t)\eqdef\min_{j\in I_x(t)}L_j.
\end{equation}
To compare the chosen update with a step toward $v_i$, we need to bound $\ell_x(t)$ for radii up to $\norm{v_i-x}$. We use a constant $c_i$ for this bound. It controls the coefficients of the eligible endpoints over these radii, so it need not equal the supplied coefficient $L_i$.

\begin{assumption}[Bounds on selected coefficients]\label{ass:selected-coefficients}
Along the trajectory of \eqref{eq:individual-radius}, there exist fixed positive constants $c_1,\ldots,c_m$ such that, for every $k\ge0$, $1\le i\le m$, and $0<t\le\norm{v_i-x_k}$,
\begin{equation}\label{eq:sharp-envelope}
 \ell_{x_k}(t)\le c_i.
\end{equation}
When $v_i=x_k$, the radius interval is empty. Under \Cref{ass:strong}, also require $c_i\ge\mu$ for every $i$.
\end{assumption}
The choice $c_i=L\ge\max_j L_j$ satisfies \eqref{eq:sharp-envelope}. Smaller coefficients can sharpen the bounds, provided they satisfy the same condition at every iterate.

Fix any representation $x_\star=\sum_i\lambda_i v_i$ with nonnegative weights summing to one. Define
\begin{equation}\label{eq:sharp-parameters}
 C_\lambda\eqdef\sum_i\lambda_i c_i,\qquad
 V_\lambda\eqdef\sum_i\lambda_i\norm{v_i-x_\star}^2,\qquad
 \kappa_\lambda\eqdef C_\lambda/\mu.
\end{equation}
Here $C_\lambda$ averages the effective coefficients over the points representing $x_\star$, and $V_\lambda$ measures their spread around $x_\star$. The bounds below hold for every convex representation of $x_\star$.

\begin{theorem}[Convergence with weighted smoothness]\label{thm:sharp-rates}
Under \Cref{ass:hull,ass:vertex-smooth,ass:strong,ass:selected-coefficients}, fix $\rho$ satisfying \eqref{eq:norm-average} and a convex representation of $x_\star$. The iterates of \eqref{eq:individual-radius} satisfy, for every $k\ge0$ and $0\le\beta\le\mu/(\rho C_\lambda)$,
\begin{equation}\label{eq:sharp-rec}
 \Delta_{k+1}\le(1-\beta)\Delta_k+\frac{\rho C_\lambda\beta^2}{2}V_\lambda.
\end{equation}
Consequently, for all $k\ge0$,
\begin{equation}\label{eq:sharp-rate}
 \Delta_k\le\frac{2\rho C_\lambda V_\lambda}{k+2\rho\kappa_\lambda}
 +\Delta_0\left(\frac{2\rho\kappa_\lambda}{k+2\rho\kappa_\lambda}\right)^2.
\end{equation}
If the minimizer is a supplied point $x_\star=v_j$, then
\begin{equation}\label{eq:sharp-linear}
 \Delta_k\le(1-\mu/c_j)^k\Delta_0.
\end{equation}
\end{theorem}
When the minimizer is a supplied point $v_j$ and $c_j=\mu$, \eqref{eq:sharp-linear} guarantees that the algorithm reaches it in at most one update. At $k=0$, the right-hand side is understood as $\Delta_0$. The bound \eqref{eq:sharp-rate} covers minimizers that are not supplied. In either case, the minimizer and its representation are used only in the analysis and need not be known to run the algorithm. We defer the proof to Subsection~\ref{app:weighted-proof}.

\paragraph{Comparison with the earlier bounds.}
Fix $L\ge\max_i L_i$. Choosing $c_i=L$ and a representation attaining $V_\star$ gives $C_\lambda=L$ and $\kappa_\lambda=L/\mu$. With the same $\rho$, Theorem~\ref{thm:sharp-rates} then recovers the recurrence \eqref{eq:varrec} and bounds \eqref{eq:rate}--\eqref{eq:linear}. Lemma~\ref{lem:sharp-master} also recovers \eqref{eq:baseline}. The following corollary identifies when smaller effective coefficients improve these guarantees.

\begin{corollary}[Improvement over a common constant]\label{cor:weighted-improvement}
Under the assumptions of Theorem~\ref{thm:sharp-rates}, fix $L\ge\max_i L_i$ and use the same $\rho$ in both bounds. The effective coefficients can be chosen to satisfy $c_i\le L$. For any representation attaining $V_\star$, the weighted bound \eqref{eq:sharp-rate} is no larger than \eqref{eq:rate}. If $\Delta_0>0$ and $C_\lambda<L$, it is strictly smaller for every $k\ge1$. If the minimizer is a supplied point $v_j$ and $c_j<L$, the linear contraction factor improves from $1-\mu/L$ to $1-\mu/c_j$.
\end{corollary}
We defer the proof to Subsection~\ref{app:weighted-proof}. With $c_i\le L$, the condition $C_\lambda<L$ holds precisely when the representation assigns positive weight to an index with $c_i<L$. Subsection~\ref{app:weighted-examples} gives examples of strict improvement.

\subsection{Proofs of the weighted bounds}\label{app:weighted-proof}
We first bound the objective after one update by comparing it with a step toward any supplied point. At a fixed positive radius, all indices in $I_x(t)$ give the same linear decrease, so the largest guaranteed decrease uses the smallest coefficient $\ell_x(t)$. Hence
\begin{equation*}
 \Gamma_x\finalrel{\eqref{eq:individual-certificate},\eqref{eq:sharp-ell}}{=}
 \max_{t\ge0}\left\{\max_j H_j(t)-\frac{\ell_x(t)}2t^2\right\},
\end{equation*}
The expression at $t=0$ is defined to be zero, corresponding to leaving the iterate unchanged.

\begin{lemma}[Model comparison]\label{lem:sharp-master}
Under \Cref{ass:hull,ass:vertex-smooth,ass:selected-coefficients}, each iterate satisfies
\begin{equation}\label{eq:sharp-master}
 f(x_{k+1})\le f(x_k)+\min_{\substack{1\le i\le m\\0\le b\le1}}
 \left\{-b a_i+\frac{c_i b^2}{2}d_i^2\right\},
\end{equation}
where $a_i\eqdef\ip{\nabla f(x_k)}{x_k-v_i}$ and $d_i\eqdef\norm{v_i-x_k}$.
\end{lemma}
\begin{proof}
Fix an index $i$ and a step fraction $b\in[0,1]$. If $b>0$ and $d_i>0$, take $t=bd_i$, so $p_i(t)=x_k+b(v_i-x_k)$. The maximum linear decrease at this radius is at least $ba_i$, and \Cref{ass:selected-coefficients} gives $\ell_{x_k}(t)\le c_i$. Therefore
\begin{equation*}
 \Gamma_{x_k}\finalrel{\substack{\eqref{eq:individual-certificate},\eqref{eq:project}\\\eqref{eq:sharp-ell}}}{\ge}
 b a_i-\frac{\ell_{x_k}(bd_i)}2b^2d_i^2
 \finalrel{\eqref{eq:sharp-envelope}}{\ge} b a_i-\frac{c_i b^2}{2}d_i^2.
\end{equation*}
If $b=0$ or $v_i=x_k$, the comparison gives zero decrease, which is available at radius zero. Thus the inequality holds for every $i$ and $b\in[0,1]$. Combining it with $f(x_{k+1})\le f(x_k)-\Gamma_{x_k}$ from \eqref{eq:individual-descent}, and minimizing over these choices, proves \eqref{eq:sharp-master}.
\end{proof}

\begin{proof}[Proof of Theorem~\ref{thm:sharp-rates}]
\emph{The recurrence.} Fix an admissible $\beta$. To average the comparisons in Lemma~\ref{lem:sharp-master}, set $w_i\eqdef\lambda_i c_i/C_\lambda$ and $b_i\eqdef\beta C_\lambda/c_i$. These choices give $w_i b_i=\beta\lambda_i$ and $w_i c_i b_i^2=\beta^2C_\lambda\lambda_i$.
The weights are nonnegative and sum to one. Since $\beta C_\lambda\le\mu/\rho\le\mu\le c_i$, every $b_i$ belongs to $[0,1]$. Averaging the admissible model comparisons in \eqref{eq:sharp-master} gives
\begin{equation}
 \Delta_{k+1}
 \finalrel{\eqref{eq:sharp-master}}{\le} \Delta_k+
 \sum_iw_i\left(-b_i a_i+\frac{c_i b_i^2}{2}d_i^2\right)
 = \Delta_k-\beta\sum_i\lambda_i a_i
 +\frac{\beta^2C_\lambda}{2}\sum_i\lambda_i d_i^2.\label{eq:sharp-average}
\end{equation}
Since $\sum_i\lambda_i v_i=x_\star$, the linear terms average to the direction toward the minimizer. Applying \eqref{eq:norm-average} to the squared distances gives
\begin{equation*}
 \sum_i\lambda_i a_i= \ip{\nabla f(x_k)}{x_k-x_\star},\qquad
 \sum_i\lambda_i d_i^2\finalrel{\eqref{eq:norm-average},\eqref{eq:sharp-parameters}}{\le} \rho\bigl(\norm{x_k-x_\star}^2+V_\lambda\bigr).
\end{equation*}
Strong convexity gives $\ip{\nabla f(x_k)}{x_k-x_\star}\ge\Delta_k+\mu\norm{x_k-x_\star}^2/2$. Substituting into \eqref{eq:sharp-average} yields
\begin{equation}
 \Delta_{k+1}
 \finalrel{\substack{\eqref{eq:sharp-average},\eqref{eq:norm-average}\\\eqref{eq:strong}}}{\le}
 (1-\beta)\Delta_k+
 \frac{\beta(\rho\beta C_\lambda-\mu)}2\norm{x_k-x_\star}^2
 +\frac{\rho\beta^2C_\lambda}{2}V_\lambda
 \le(1-\beta)\Delta_k+\frac{\rho\beta^2C_\lambda}{2}V_\lambda.\label{eq:sharp-cancel}
\end{equation}
The coefficient of $\norm{x_k-x_\star}^2$ is nonpositive because $\rho\beta C_\lambda\le\mu$. This proves \eqref{eq:sharp-rec}.

\emph{The convergence bound.} Put $A\eqdef2\rho\kappa_\lambda\ge2$, $B\eqdef2\rho C_\lambda V_\lambda$, and choose the comparison fractions $\beta_k=2/(k+A)$. Since $A=2\rho C_\lambda/\mu$, these fractions satisfy $\beta_k\le\mu/(\rho C_\lambda)$. For $u_k=B/(k+A)$, direct algebra with $s=k+A$ gives
\begin{equation}\label{eq:sharp-super}
 (1-2/s)u_k+B/s^2=B(s-1)/s^2\le B/(s+1)=u_{k+1}.
\end{equation}
Because $1-\beta_k\ge0$, induction in \eqref{eq:sharp-rec}, using \eqref{eq:sharp-super}, gives
\begin{equation*}
 \Delta_k\finalrel{\eqref{eq:sharp-rec},\eqref{eq:sharp-super}}{\le}
 u_k+\Delta_0\prod_{r=0}^{k-1}\left(1-\frac2{r+A}\right)
 \le u_k+\Delta_0\left(\frac A{k+A}\right)^2.
\end{equation*}
The product is bounded by multiplying $1-2/s\le(s/(s+1))^2$ for $s=r+A\ge2$ and telescoping. At $k=0$, the product is one. Substituting $u_k=B/(k+A)$ proves \eqref{eq:sharp-rate}.

\emph{A supplied minimizer.} If $x_\star=v_j$, apply \eqref{eq:sharp-master} to the segment toward $v_j$. Strong convexity then gives, for every $b\in[0,1]$,
\begin{equation}\label{eq:sharp-single}
 \Delta_{k+1}\finalrel{\eqref{eq:sharp-master},\eqref{eq:strong}}{\le}
 (1-b)\Delta_k+\frac{b(c_jb-\mu)}2\norm{x_k-x_\star}^2.
\end{equation}
Taking $b=\mu/c_j\le1$ gives $\Delta_{k+1}\le(1-\mu/c_j)\Delta_k$. Iterating proves \eqref{eq:sharp-linear}. When $c_j=\mu$, the first update has zero objective error.
\end{proof}

\begin{proof}[Proof of Corollary~\ref{cor:weighted-improvement}]
Since $\ell_{x_k}(t)\le L$ and $\mu\le L$, replacing each valid $c_i$ by $\min\{c_i,L\}$ preserves \Cref{ass:selected-coefficients}. Thus $C_\lambda\le L$. Set $V_\lambda=V_\star$. For fixed $\rho$ and $k>0$, $C/(k+2\rho C/\mu)$ is strictly increasing in $C>0$. The two terms in \eqref{eq:sharp-rate} are therefore nondecreasing in $C$, and the initial-error term is strictly increasing when $\Delta_0>0$. Comparing $C=C_\lambda$ with $C=L$ proves the claimed inequalities for $k\ge1$. At $k=0$, both right-hand sides equal $\mu V_\star+\Delta_0$. For a supplied minimizer, $\mu\le c_j<L$ gives $0\le1-\mu/c_j<1-\mu/L$, proving the improvement in the linear factor.
\end{proof}

\subsection{Examples of improved bounds}\label{app:weighted-examples}\label{app:simple-weighted}
Both examples use the Euclidean norm and $\rho=1$. The first shows how smaller effective coefficients sharpen the linear bound along a trajectory that never reaches the minimizer in finitely many updates. The second shows why weighting can improve the bound when no single smaller coefficient is valid for all the comparison directions.

\paragraph{A sharper linear bound.}
\begin{example}\label{ex:weighted-linear}
Consider the triangle and objective in \eqref{eq:individual-example}, now with $M\ge4$. Write $\lambda_M\eqdef(1+M\epsilon^2)/(1+\epsilon^2)$ and use the coefficients $L_0\eqdef2\lambda_M$ and $L_+=L_-=M$.
They satisfy \Cref{ass:vertex-smooth} by \eqref{eq:individual-example-constants}. The global smoothness constant is $M$, the strong convexity constant is $\mu=1$, and $2\lambda_M<M$. Doubling the coefficient toward $v_0$ changes the one-update solution in Subsection~\ref{app:radius-example} into a sequence of half-steps.

Starting at $x_0=v_+$, the individual-coefficient rule generates $x_k=2^{-k}v_+$ and has objective errors $\Delta_k=4^{-k}\Delta_0$. Along this trajectory, $c_i=2\lambda_M$ is valid for every index. The resulting linear bound \eqref{eq:sharp-linear} is strictly smaller than \eqref{eq:linear} with $L=M$ for every $k\ge1$.
\end{example}
\begin{proof}
At $k=0$, the proof following \eqref{eq:individual-example-linear} already establishes that the projection of $v_0$ uniquely minimizes the linear model at every positive radius. At a subsequent point $x=s v_+$ with $0<s\le1/2$, put $r=M\epsilon^2=M^{-3}$ and define $a_i=\ip{\nabla f(x)}{x-v_i}$. Then
\begin{equation*}
 (a_0,a_+,a_-)\finalrel{\eqref{eq:individual-example}}{=} \bigl(s^2(1+r),-s(1-s)(1+r),s((s-1)+r(s+1))\bigr).
\end{equation*}
Here $a_0>0$ and $a_+<0$. Also $a_-<0$ because $(s-1)+r(s+1)\le-1/2+3/128<0$. Each projected decrease is $a_i\min\{1,t/\norm{v_i-x}\}$. Thus only the projection of $v_0$ gives a positive decrease, and it uniquely minimizes the linear model at every positive radius.

At $s=1$ and at each $0<s\le1/2$, let $d_s=s\sqrt{1+\epsilon^2}$. Along this ray $a_0=\lambda_M d_s^2$. Therefore the radius objective is $a_0\min\{1,t/d_s\}-\lambda_M t^2$, uniquely maximized at $t=d_s/2$. The selected point is $x/2$. Induction gives $x_k=2^{-k}v_+$, so the minimizer is approached but never reached in finitely many updates. The exact objective errors are $\Delta_k=4^{-k}\Delta_0$.

At every iterate and every positive radius, \eqref{eq:sharp-ell} equals $2\lambda_M$. Thus the fixed choice $c_i=2\lambda_M$ for all indices satisfies \Cref{ass:selected-coefficients} along the entire trajectory. Since the minimizer is $v_0$, the bounds \eqref{eq:sharp-linear} and \eqref{eq:linear} give, respectively
\begin{equation*}
 \Delta_k\finalrel{\eqref{eq:sharp-linear}}{\le}
 \left(1-\frac1{2\lambda_M}\right)^k\Delta_0,
 \qquad
 \Delta_k\finalrel{\eqref{eq:linear}}{\le}
 \left(1-\frac1M\right)^k\Delta_0.
\end{equation*}
The weighted bound is strictly smaller for every $k\ge1$. As $M\to\infty$, we have $\lambda_M\to1$, so its contraction factor tends to $1/2$, while the factor based on $M$ tends to one.\qedhere
\end{proof}

\paragraph{Unequal effective coefficients.}
In Example~\ref{ex:weighted-linear}, one smaller effective coefficient suffices for every comparison direction. The next example shows that weighting can improve the convergence bound when some effective coefficients are as large as the global smoothness constant.
\begin{example}\label{app:weighted-example}\label{prop:weighted-example}
Fix $M\ge4$, put $h\eqdef M^{-1}$, and supply the four vertices
\begin{equation}\label{eq:weighted-vertices}
 A\eqdef(2,0,0),\qquad B\eqdef(3,1,0),\qquad C\eqdef(-4,-1,0),\qquad E\eqdef(3,1,h).
\end{equation}
Let $X$ be their convex hull and consider
\begin{equation*}
 f(u,v,w)\eqdef\frac12\bigl((u-1)^2+v^2+Mw^2\bigr),\qquad
 x_0\eqdef(0,0,0),\qquad x_\star\eqdef(1,0,0).
\end{equation*}
Both $x_0$ and $x_\star$ are feasible. Their respective barycentric weights on $(A,B,C,E)$ are $(1/5,2/5,2/5,0)$ and $(3/5,1/5,1/5,0)$. The four vertices are affinely independent, so both representations are unique. Notice that the unconstrained minimizer $x_\star$ belongs to $X$ but is not one of the four supplied vertices. Use the coefficients
\begin{equation}\label{eq:weighted-inputs}
 L_A=L_C\eqdef2,\qquad L_B=L_E\eqdef M.
\end{equation}

The coefficients in \eqref{eq:weighted-inputs} satisfy \Cref{ass:vertex-smooth}, and the sharp global smoothness and strong convexity constants are $M$ and $1$. Starting at $x_0$, rule \eqref{eq:individual-radius} generates, for every $k\ge0$,
\begin{equation}\label{eq:weighted-trajectory}
 x_k=(1-2^{-k},0,0),\qquad \Delta_k=\frac12\,4^{-k}.
\end{equation}
Along this trajectory, the smallest coefficients satisfying \Cref{ass:selected-coefficients} are
\begin{equation}\label{eq:weighted-effective}
 c_A=2,\qquad c_B=c_C=c_E=M.
\end{equation}
For the unique representation of $x_\star$, the weighted parameters are
\begin{equation*}
 C_\lambda\finalrel{\eqref{eq:weighted-effective},\eqref{eq:sharp-parameters}}{=}\frac{6+2M}{5}<M,\qquad V_\lambda=V_\star\finalrel{\eqref{eq:weighted-vertices},\eqref{eq:sharp-parameters}}{=}\frac{34}{5},\qquad \mu=1.
\end{equation*}
Consequently, the bound \eqref{eq:sharp-rate} is strictly smaller than \eqref{eq:rate} with $L=M$ at every $k\ge1$. Neither the global smoothness constant nor a common bound on the effective coefficients can be reduced below $M$.
\end{example}

\begin{proof}
\emph{Validity of the smoothness constants.} The Hessian is $\operatorname{diag}(1,1,M)$. It gives strong convexity with $\mu=1$ and smoothness with $M$. Horizontal feasible segments and the vertical edge $[B,E]$ show sharpness. In particular, neither $L_B$ nor $L_E$ can be smaller than $M$.

To justify $L_A=L_C=2$, we bound the curvature along every feasible segment toward $A$ or $C$. Write an arbitrary $x\in X$ with barycentric weights $(\theta_A,\theta_B,\theta_C,\theta_E)$ and put $b=\theta_B+\theta_E$. Its displacement from $A$ has horizontal part $(b-6\theta_C,b-\theta_C)$ and vertical part $h\theta_E$. Completing the square gives
\begin{equation*}
 (b-6\theta_C)^2+(b-\theta_C)^2
 =37(\theta_C-7b/37)^2+\frac{25}{37}b^2
 \ge\frac{25}{37}b^2.
\end{equation*}
For a nonzero displacement $q=x-A$, its quadratic curvature therefore satisfies
\begin{equation*}
 \frac{q^\top\nabla^2 f\,q}{\norm{q}_2^2}
 =1+(M-1)\frac{h^2\theta_E^2}{\norm{q}_2^2}
 \le 1+\frac{37(M-1)h^2}{25}<2.
\end{equation*}
If $b=0$, the vertical part vanishes and the same bound holds directly. For $q=x-C$, the first coordinate is $6\theta_A+7b\ge7b$, and the vertical part is again $h\theta_E$. Thus, for $b>0$,
\begin{equation*}
 \frac{q^\top\nabla^2 f\,q}{\norm{q}_2^2}
 =1+(M-1)\frac{h^2\theta_E^2}{\norm{q}_2^2}
 \le1+\frac{(M-1)h^2}{49}<2.
\end{equation*}
The case $b=0$ again has no vertical displacement. The exact quadratic expansion of $f$ now proves the smoothness bounds along the segments with \eqref{eq:weighted-inputs}. For zero displacement, the segment inequality holds with equality.

\emph{Endpoint selection and the trajectory.} Fix $x=(s,0,0)$ with $0\le s<1$ and put $r=1-s>0$. The gradient is $(-r,0,0)$. Denote the distances to the four vertices by $d_A,d_B,d_C,d_E$. Explicitly,
\begin{equation*}
 d_A\finalrel{\eqref{eq:weighted-vertices}}{=}2-s,\qquad d_B\finalrel{\eqref{eq:weighted-vertices}}{=}\sqrt{(3-s)^2+1},\qquad
 d_C\finalrel{\eqref{eq:weighted-vertices}}{=}\sqrt{(4+s)^2+1},\qquad d_E\finalrel{\eqref{eq:weighted-vertices}}{=}\sqrt{d_B^2+h^2}.
\end{equation*}
The projected decreases are
\begin{align*}
 H_A(t)&\finalrel{\eqref{eq:individual-certificate},\eqref{eq:weighted-vertices}}{=} r\min\{t,d_A\}, &
 H_B(t)&\finalrel{\eqref{eq:individual-certificate},\eqref{eq:weighted-vertices}}{=} r(3-s)\min\{1,t/d_B\},\\
 H_C(t)&\finalrel{\eqref{eq:individual-certificate},\eqref{eq:weighted-vertices}}{=} -r(4+s)\min\{1,t/d_C\}, &
 H_E(t)&\finalrel{\eqref{eq:individual-certificate},\eqref{eq:weighted-vertices}}{=} r(3-s)\min\{1,t/d_E\}.
\end{align*}
Here $H_C(t)<0$ for $t>0$, and $H_E(t)\le H_B(t)$. Since $(3-s)/d_B<1$, the projection of $A$ uniquely maximizes the linear decrease for $0<t<\tau_s$, where
\begin{equation}\label{eq:weighted-crossing}
 \tau_s\eqdef\frac{d_A d_B}{3-s},\qquad d_A<\tau_s<d_B.
\end{equation}
For $0<t\le d_A$, $H_A(t)>H_B(t)$ because $H_A$ has the larger slope. For $d_A<t<d_B$, $H_A$ is constant and $H_B$ increases, giving their unique crossing at $\tau_s$. At $\tau_s$ the $A$ and $B$ endpoints tie. Beyond it, only $B$ or $E$ can minimize the linear model. The smaller coefficient resolves the crossing tie, giving
\begin{equation}\label{eq:weighted-ell}
 \ell_x(t)\finalrel{\substack{\eqref{eq:sharp-ell},\eqref{eq:weighted-inputs}\\\eqref{eq:weighted-crossing}}}{=}
 \begin{cases}2,&0<t\le\tau_s,\\M,&t>\tau_s.\end{cases}
\end{equation}

We next maximize the guaranteed decrease over the radius. The radius $t=r/2<d_A$ selects the $A$ endpoint and has guaranteed decrease $r^2/4$. For any radius, Cauchy--Schwarz gives $\max_i H_i(t)\le rt$, while every coefficient is at least $2$. Hence
\begin{equation*}
 \max_i H_i(t)-\frac{\ell_x(t)}2t^2\finalrel{\eqref{eq:weighted-ell}}{\le}  rt-t^2\le\frac{r^2}{4}.
\end{equation*}
The quadratic $rt-t^2$ has its unique maximum at $t=r/2$, where both inequalities are equalities. The endpoint update is $(s+r/2,0,0)$. Induction proves \eqref{eq:weighted-trajectory}, including nontermination and the exact objective errors.

\emph{Effective coefficients.} We now verify \eqref{eq:weighted-effective} and show that none of its entries can be reduced. All radii up to $d_A$ have coefficient $2$ by \eqref{eq:weighted-crossing}--\eqref{eq:weighted-ell}. The other three indices are bounded by $M$ at all radii. Thus \eqref{eq:weighted-effective} satisfies \Cref{ass:selected-coefficients} throughout the trajectory. To show that these coefficients cannot be reduced, consider $k=0$, where
\begin{equation*}
 \tau_0\finalrel{\eqref{eq:weighted-crossing}}{=} \frac{2\sqrt{10}}3<\min\{d_B,d_C,d_E\},\qquad
 d_A=2<\tau_0.
\end{equation*}
For each of $B,C,E$, its interval of relevant radii therefore includes a radius with coefficient $M$. Each corresponding $c_i$ must be at least $M$, while the positive small radii force $c_A\ge2$. Thus none of the effective coefficients can be reduced. In particular, $c_C=M$ is necessary even though the supplied smoothness coefficient is only $L_C=2$. The effective coefficient bounds can therefore differ from the supplied smoothness constants.

\emph{Comparison of the bounds.} The unique solution representation has weights $(3/5,1/5,1/5,0)$. Its squared distances to $A,B,C$ are $1,5,26$, respectively. Consequently, $C_\lambda=(6+2M)/5$ and $V_\lambda=34/5$.
Uniqueness gives $V_\lambda=V_\star$. To compare the complete bounds, define, for $c>0$,
\begin{equation*}
 F_k(c)\eqdef\frac{2cV_\star}{k+2c}+\frac12\left(\frac{2c}{k+2c}\right)^2.
\end{equation*}
For each $k>0$, the ratio $c/(k+2c)$ is strictly increasing in $c$, so $F_k$ is strictly increasing. Since $C_\lambda<M$, \eqref{eq:sharp-rate} gives $\Delta_k\le F_k(C_\lambda)<F_k(M)$ for every $k\ge1$, improving the bound $\Delta_k\le F_k(M)$ from \eqref{eq:rate}.
\end{proof}

This example shows an improvement that cannot be obtained by lowering a common effective coefficient. That coefficient must remain $M$, whereas weighting the smallest valid individual coefficients gives $C_\lambda=(6+2M)/5$. For fixed $M$, the ratio of the complete upper bounds tends to $C_\lambda/M$ as $k\to\infty$, and this ratio tends to $2/5$ as $M\to\infty$. The exact trajectory converges linearly, so both variance-based bounds overestimate its asymptotic error.

\section{Connections to prior methods}\label{app:related}
We relate the Euclidean \algname{PVD} update to the nearest-extreme-point method of \citet{garberwolf} and identify convergence bounds shared by the two methods. We then compare \algname{PVD} with away-step methods \citep{lacoste2015}, focusing on their convergence guarantees when the minimizer is not a supplied vertex.
The local linear-minimization viewpoint also connects \algname{PVD} to the method of \citet{garberhazan2016}. They approximate minimization over $X\cap B(x,r)$ by allowing a larger displacement: their oracle returns a feasible point within distance $\rho r$, where $\rho\ge1$, whose linear value is no larger than the minimum over the original ball. In \algname{PVD}, the projected hull approximates the same local region from within. Its coverage condition measures how far this hull extends toward the solution, linking the quality of this inner approximation to the convergence rate.

\subsection{Nearest-extreme-point updates}\label{app:gw-embedding}
In the Euclidean norm, the vertex selected by \algname{PVD} can also be selected by the nearest-extreme-point oracle with an adaptively chosen parameter. We establish this correspondence for the rule \eqref{eq:intro-rule}, which uses a single smoothness constant and optimizes the radius. Throughout this subsection, $\rho=1$.

\paragraph{The nearest-extreme-point rule.}
At a current point $x$, write $g=\nabla f(x)$. For a specified parameter $\eta\in(0,1]$, Algorithm~1 of \citet{garberwolf} selects $v_\eta=v_{i_\eta}$ by
\begin{equation}\label{eq:nep}
 i_\eta\in\argmin_i\left\{\ip g{v_i-x}+\frac{L\eta}2\norm{v_i-x}_2^2\right\}
 =\argmin_i\norm{v_i-(x-g/(L\eta))}_2^2.
\end{equation}
Thus the oracle returns a vertex nearest to $x-g/(L\eta)$. Garber and Wolf show that this oracle has a cost comparable to linear minimization on several structured sets. After selecting the vertex, their algorithm permits a final step whose objective value is no larger than both $f(x)$ and $f(x+\eta(v_\eta-x))$. The parameter $\eta$ therefore specifies an oracle query and a comparison step, while the final step may be chosen separately.

\paragraph{The connection to \algname{PVD}.}
The rule \eqref{eq:intro-rule} jointly minimizes the segment model over the vertex and step fraction. Write this model as $q_i(\beta)=\beta\ip g{v_i-x}+(L\beta^2/2)\norm{v_i-x}_2^2$. If the selected fraction $\beta^\circ$ is positive and its vertex index is $i^\circ$, then
\begin{equation}\label{eq:nepembed}
 i^\circ\finalrel{\eqref{eq:intro-rule}}{\in}\argmin_i q_i(\beta^\circ)
 \finalrel{\eqref{eq:model}}{=}\argmin_i\left\{\ip g{v_i-x}+\frac{L\beta^\circ}{2}\norm{v_i-x}_2^2\right\}.
\end{equation}
Indeed, a smaller model value at the same fraction would contradict joint minimization. Dividing by $\beta^\circ>0$ gives the oracle in \eqref{eq:nep} with $\eta=\beta^\circ$. The resulting update is $x^+=x+\beta^\circ(v_{i^\circ}-x)$, and \eqref{eq:master} gives $f(x^+)\le f(x)$. It therefore satisfies the final-step condition as well. When the supplied points are extreme points and the initial point is a vertex, each nonzero \algname{PVD} update is an update permitted by their Algorithm~1. At an optimum, the method may stop.

This correspondence chooses $\eta$ from the joint model minimization. A single oracle call with a prescribed $\eta$ need not produce the same update. If the supplied list contains redundant points, \eqref{eq:nepembed} still gives the corresponding minimization over that list.

\paragraph{Shared convergence bounds.}
Theorem~2 of \citet{garberwolf} uses a prescribed parameter schedule and quadratic growth to obtain a bound involving the diameter of a set representing a solution, with a logarithmic lower-order term. Their Algorithm~2 additionally corrects the iterate over the convex hull of previously selected vertices. The following proposition gives bounds for the scheduled updates under the strong convexity assumption used here.

\begin{proposition}[Scheduled nearest-point rates]\label{prop:shared}
Under \Cref{ass:hull,ass:vertex-smooth,ass:strong}, use the Euclidean norm and choose $L\ge\max_i L_i$. At each iterate $\widehat x_k$, select $v_{\eta_k}$ by \eqref{eq:nep} and choose $\widehat x_{k+1}\in[\widehat x_k,v_{\eta_k}]$ satisfying
\begin{equation}\label{eq:safeguard}
 f(\widehat x_{k+1})\le\min\{f(\widehat x_k),f(\widehat x_k+\eta_k(v_{\eta_k}-\widehat x_k))\}.
\end{equation}
If $0<\eta_k\le\mu/L$, the objective errors satisfy \eqref{eq:varrec} with $\beta=\eta_k$ and $\rho=1$. Consequently, the schedule $\eta_k=2/(k+2\kappa)$ gives \eqref{eq:rate}. If $V_\star=0$, the constant choice $\eta_k=\mu/L$ gives \eqref{eq:linear}.
\end{proposition}
Condition~\eqref{eq:safeguard} can be met by choosing whichever of the current point and the candidate has the smaller objective value.

\begin{proof}
Fix an iterate $\widehat x_k$ and evaluate each segment model $q_i$ at this point. Applying \Cref{ass:vertex-smooth} to the candidate $\widehat x_k+\eta_k(v_{\eta_k}-\widehat x_k)$, then using \eqref{eq:safeguard} and the oracle minimization, gives
\[
 f(\widehat x_{k+1})\finalrel{\substack{\eqref{eq:vertex-smooth},\eqref{eq:safeguard}\\\eqref{eq:nep}}}{\le} f(\widehat x_k)+\min_i q_i(\eta_k).
\]
The minimum is no larger than the average over a representation attaining $V_\star$. Using \eqref{eq:identities} and strong convexity, the calculation in \eqref{eq:beforecancel} therefore gives \eqref{eq:varrec} with $\beta=\eta_k$. The condition $\eta_k\le\mu/L$ makes the coefficient of the squared distance nonpositive. The recurrence argument in the proof of Theorem~\ref{thm:rates} yields \eqref{eq:rate} for $\eta_k=2/(k+2\kappa)$. When $V_\star=0$, setting $\eta_k=\mu/L$ gives the contraction \eqref{eq:linear}.
\end{proof}

The scheduled nearest-point method also achieves the iteration bounds in Theorems~\ref{thm:separation} and \ref{thm:geometric-separation}. The choices $\eta_k=1/2$ and $\eta_k=1$ give, respectively, the stated contractions and one-update convergence for the variants with condition number one.

\subsection{Diameter-free bounds}\label{app:gw-diameter}
Garber and Wolf obtain bounds based on a set of vertices representing the solutions and on the initial sublevel set, rather than on the diameter of the whole polytope \citep{garberwolf}. We first state their published bound. Proposition~\ref{prop:gw-diameter} then sharpens it to the variance bound \eqref{eq:diameter-free} for the same scheduled nearest-point updates. To compare this guarantee with that of \algname{PVD}, we use the Euclidean norm, the same smoothness constant $L$, and the same initial vertex for both methods, with the supplied points taken to be the extreme points of the polytope. Let $X_\star=\argmin_X f$ and define
\begin{equation}\label{eq:gw-diameters}
 D_{\mathcal L}\eqdef\operatorname{diam}(\mathcal L_0),\qquad
 D_{\rm GW}\eqdef\min_{\substack{S\subseteq\{v_1,\ldots,v_m\}\\X_\star\subseteq\operatorname{conv}(S)}}\operatorname{diam}(S).
\end{equation}
Here $D_{\mathcal L}$ is the diameter of the initial sublevel set, and $D_{\rm GW}$ is the smallest diameter of a vertex set whose convex hull contains every minimizer. The convex bound in their Theorem~2 uses the oracle schedule $\eta_k=2/(k+2)$ after translating their initialization index $1$ to our index $0$. In our notation, it gives, for every $k\ge1$,
\begin{equation}\label{eq:gw-published-convex}
 \widehat\Delta_k\le\frac{2L(D_{\rm GW}^2+D_{\mathcal L}^2)}{k+2}.
\end{equation}
The next proposition sharpens this estimate by averaging the squared distances over a representation of the minimizer.

\Needspace{4\baselineskip}
\begin{proposition}[A shared variance bound]\label{prop:gw-diameter}
Under \Cref{ass:hull,ass:smooth}, use the Euclidean norm, the oracle \eqref{eq:nep}, the objective-decrease condition \eqref{eq:safeguard}, and $\eta_k=2/(k+2)$. For any fixed minimizer, with $R_0,V_\star$ defined by \eqref{eq:level-radius} and \eqref{eq:variance} at the initial point, the objective errors $\widehat\Delta_k=f(\widehat x_k)-f_\star$ satisfy, for every $k\ge1$,
\begin{equation}\label{eq:gw-refined-convex}
 \widehat\Delta_k\le\frac{2L(R_0^2+V_\star)}{k+2}.
\end{equation}

\end{proposition}

\begin{proof}
Fix weights $\lambda_i$ attaining \eqref{eq:variance}. At $x=\widehat x_k$, let $\eta=\eta_k$ and $\widehat\Delta=f(x)-f_\star$, and evaluate the segment models $q_i$ at $x$. The segment smoothness bound and \eqref{eq:safeguard} bound the next objective error by the minimum model value. This minimum is no larger than the weighted average, giving
\begin{align*}
 \widehat\Delta_{k+1}
 &\finalrel{\substack{\eqref{eq:smooth},\eqref{eq:safeguard}\\\eqref{eq:nep}}}{\le}
 \widehat\Delta+\min_i q_i(\eta)
 \le\widehat\Delta+\sum_i\lambda_i q_i(\eta)\\
 &\finalrel{\substack{\eqref{eq:model},\eqref{eq:variance}\\\eqref{eq:pairvariance}}}{=}
 \widehat\Delta-\eta\ip{\nabla f(x)}{x-x_\star}
    +\frac{L\eta^2}{2}\bigl(\norm{x-x_\star}_2^2+V_\star\bigr)\\
 &\finalrel{\substack{\eqref{eq:smooth},\eqref{eq:level-radius}\\\eqref{eq:safeguard}}}{\le}
 (1-\eta)\widehat\Delta+\frac{L\eta^2}{2}(R_0^2+V_\star).
\end{align*}
The equality uses $\sum_i\lambda_i v_i=x_\star$ and the Euclidean identity $\sum_i\lambda_i\norm{v_i-x}_2^2=\norm{x-x_\star}_2^2+V_\star$. Convexity gives $\ip{\nabla f(x)}{x-x_\star}\ge\widehat\Delta$. Condition~\eqref{eq:safeguard} keeps every iterate in $\mathcal L_0$, so $\norm{x-x_\star}_2\le R_0$. These two bounds give the final inequality. Substituting $\eta_k=2/(k+2)$ yields the recurrence used in the proof of \eqref{eq:diameter-free}, with $\rho=1$. Its base case and induction prove \eqref{eq:gw-refined-convex}.
\end{proof}

\paragraph{Comparison with the published bound.}
A set attaining $D_{\rm GW}$ in \eqref{eq:gw-diameters} contains a convex representation of the chosen minimizer $x_\star$. Let $\lambda$ be any such representation. Since $x_\star\in\mathcal L_0$, we have
\begin{equation*}
 R_0\finalrel{\eqref{eq:level-radius},\eqref{eq:gw-diameters}}{\le} D_{\mathcal L},\qquad
 V_\star\finalrel{\eqref{eq:variance},\eqref{eq:pairvariance}}{\le}
 \frac12\sum_{i,j}\lambda_i\lambda_j\norm{v_i-v_j}_2^2
 \finalrel{\eqref{eq:gw-diameters}}{\le} \frac{D_{\rm GW}^2}{2}.
\end{equation*}
Using the representation variance gives both algorithms the bound \eqref{eq:gw-refined-convex}, which is at least as tight as \eqref{eq:gw-published-convex}. The following example shows a strict improvement.

For the triangle in Theorem~\ref{thm:diameter-lower}, $D_{\mathcal L}=2$: the sublevel set lies in the unit disk and contains $(-1,0)$ and $(1,0)$. Also $D_{\rm GW}=2R$, because every representation of zero needs both bottom vertices. Thus the published convex bound is $8(R^2+1)/(k+2)$, while the shared refinement is $2(R^2+1)/(k+2)$, exactly one quarter as large. Both methods therefore admit the smaller bound on this example.

For the three-dimensional example in Theorem~\ref{thm:unsupplied-separation}, the minimizer has a convex representation with weight $1/3$ on $(0,1,0)$ and $1/6$ on each of the four nearby vertices. Thus $V_\star\le5/6$ and $R_0=1$. Bound~\eqref{eq:gw-refined-convex} gives an $R$-independent $O(1/k)$ rate for the scheduled nearest-point updates satisfying \eqref{eq:safeguard}, while Theorem~\ref{thm:coverage} gives \algname{PVD} a uniform linear rate. Classical interior linear convergence guarantees for \algname{FW} \citep{lacostejaggi2014} allow slower convergence as $R$ grows, so they are consistent with the lower bound in Theorem~\ref{thm:unsupplied-separation}.

\paragraph{Stronger assumptions and corrective updates.}
Under quadratic growth, Theorem~2 of \citet{garberwolf} bounds the initialization contribution by a term of order $\log(k)/k^2$. Our \eqref{eq:rate} uses the stronger assumption of strong convexity and a different comparison schedule. Proposition~\ref{prop:shared} transfers that bound to scheduled nearest-point updates.

The lower bound in Theorem~\ref{thm:diameter-lower} concerns the adaptive endpoint update. Garber and Wolf's corrective Algorithm~2 can instead reoptimize over previously selected vertices. On this triangle, once both bottom vertices have been selected, minimizing the objective over their convex hull gives the minimizer.

\subsection{Away-step methods}\label{app:away}
Away-step methods can reduce the weights of previously selected vertices, allowing them to converge linearly on a polytope even when the minimizer is not a vertex. We compare their guarantees with those of \algname{PVD} in the Euclidean norm.

Assume that $\nabla f$ is $L$-Lipschitz on $X+X-X$ and that $f$ is $\mu$-strongly convex on $X$. Under these assumptions, Theorem~1 of \citet{lacoste2015} gives the contraction
\begin{equation}\label{eq:awayrate}
 \Delta_{k+1}\le(1-\rho_{\rm away})\Delta_k,\qquad \rho_{\rm away}\eqdef\frac\mu{4L}\left(\frac\delta D\right)^2,
\end{equation}
on the iterations classified as good steps in their analysis. Here $D$ is the polytope diameter and $\delta$ is the pyramidal width of the vertex set, a geometric quantity defined in that work. Drop and swap steps are treated separately. For the away-step variant started at a vertex, at least half of the iterations are good steps, giving $\Delta_k\le\Delta_0\exp(-\rho_{\rm away}k/2)$.

Other linear-rate analyses exploit additional structure. \citet{garber2020} uses strict complementarity to obtain dependence on the optimal face, while \citet{garbermeshi2016} obtains sparsity-dependent guarantees for structured polytopes with decomposition-invariant updates. These results concern different update rules and assumptions from the coverage bound.

\paragraph{When the minimizer is a supplied vertex.}
The \algname{PVD} bound \eqref{eq:linear} gives the contraction factor $1-\mu/L$ at every iteration. This factor depends only on the objective's conditioning, whereas \eqref{eq:awayrate} also depends on the ratio $\delta/D$. Proposition~\ref{prop:shared} gives the same factor $1-\mu/L$ for scheduled nearest-point updates. A related guarantee follows from the weak proximal oracle framework \citep{garber2026weak}. When the unique minimizer is a supplied vertex, the nearest-vertex oracle returns a point at least as close to any query as that minimizer and hence satisfies the weak proximal condition for the indicator of $X$. The resulting method has contraction factor $1-\mu/(4L)$ under strong convexity, using a prescribed step depending on $\mu$. Our optimized update instead gives $1-\mu/L$ without requiring $\mu$.

\paragraph{When the minimizer is not a supplied vertex.}
The linear guarantees for away-step methods still apply. In contrast, the triangle in Subsection~\ref{app:slow} has $L=\mu=1$, but the adaptive \algname{PVD} update started at a supplied vertex satisfies $k\Delta_k\to1/2$. Theorem~\ref{thm:all-radii} gives another fixed polytope on which no choice of radii yields linear convergence when each update selects one projected endpoint. These quadratic examples satisfy the smoothness and strong convexity assumptions above and show a limitation of endpoint updates.

The cost of selecting a vertex also depends on how the polytope is represented. The \algname{PVD} scan examines all $m$ supplied points. For an implicitly represented polytope, a linear minimization oracle may select a vertex without enumerating the full vertex set. When every vertex has coordinates in $\{0,1\}$, the identity $v_j^2=v_j$ makes the squared-distance term linear in $v$ up to a constant independent of $v$. The nearest-extreme-point oracle then reduces to linear minimization with a modified cost \citep{garberwolf}. Thus an explicit scan and a structured oracle can have very different costs. Pairwise updates are included in the numerical comparison in Subsection~\ref{app:design-numerics}.

\section{Derivative-free optimization}\label{app:dfo}
We extend the projected-vertex construction to optimization using only function values. At each iteration, the method evaluates the objective at the projected vertices and the current point, then selects a point with the smallest value. All candidates are feasible, and including the current point ensures that the objective does not increase. We establish convergence for prescribed and adaptive radii in Theorems~\ref{thm:dfo-schedule} and \ref{thm:dfo-adaptive}, and linear convergence when the minimizer is a supplied vertex in Theorem~\ref{thm:dfo-linear}. The adaptive-radius analysis uses a sufficient-decrease argument related to Simplified Direct Search (\algname{SDS}) \citep{konecny2014sds}, with feasible directions that depend on the current point. We also compare with \algname{BLDS-SIMPLEX} \citep{pernini2026direct}, obtaining the same worst-case order of function evaluations for convex objectives with exact values, despite different constructions of the candidate points.

\subsection{Polling and radius selection}\label{app:dfo-method}
We use the supplied points and feasible initial point from \Cref{ass:hull}, in the chosen norm. The method selects updates by evaluating the objective at finitely many feasible points. We assume that exact objective values are available at feasible points. We introduce the following assumption for its analysis.
\begin{assumption}[Segment smoothness]\label{ass:dfo}
The function is differentiable on a neighborhood of $X$ and convex on $X$. There exists $L>0$ such that, for every $x\in X$, $i\in\{1,\ldots,m\}$, and $\beta\in[0,1]$,
\begin{equation*}
 f(x+\beta(v_i-x))\le f(x)+\beta\ip{\nabla f(x)}{v_i-x}
    +\frac L2\beta^2\norm{v_i-x}^2.
\end{equation*}
\end{assumption}
The segment bound is the condition in \Cref{ass:vertex-smooth} with a common constant $L\ge\max_i L_i$. We emphasize that the algorithm requires neither derivatives nor knowledge of $L$.

\paragraph{The polling step.}
At each iteration, the derivative-free method performs a \emph{poll}: it evaluates the objective at the current point $x$ and the vertices projected into the ball of radius $t$, then selects a point with the smallest value. Writing the projections from \eqref{eq:project} as $p_i(x,t)$ to make the center explicit, define
\begin{equation}\label{eq:dfo-poll}
 p_i(x,t)\eqdef x+\min\{1,t/\norm{v_i-x}\}(v_i-x),\qquad
 y(x,t)\in\argmin_{z\in\{x,p_1(x,t),\ldots,p_m(x,t)\}} f(z).
\end{equation}
When $v_i=x$, set $p_i(x,t)=x$. If candidates tie for the smallest objective value, we keep $x$ when it is among them. Otherwise, we choose the projected point with the smallest index. The convergence guarantees hold for any choice among tied minimizers.

A poll requires at most $m$ new function evaluations because $f(x)$ is already stored. Forming the projected candidates requires $m$ norm evaluations and $O(md)$ additional arithmetic operations. Including $x$ in the candidate set ensures $f(y(x,t))\le f(x)$. To see why it is needed, consider $X=[-1,1]$, $f(x)=x^2/2$, and $x=0$. For every $t\in(0,1]$, both projected vertices have positive objective values, so selecting only among them would move away from the minimizer.

The poll uses the same projected points as \algname{PVD}. Each candidate moves toward a supplied vertex up to the radius limit or the vertex itself, and the next point is selected by objective value.

\paragraph{Choosing the radius.}
We consider two ways to choose the polling radius: a prescribed schedule and an adaptive rule based on the observed objective decrease. In either case, the next iterate is $x_{k+1}=y(x_k,t_k)$.

The prescribed schedule sets $t_k=2D/(k+2)$ at iteration $k$.

The adaptive policy chooses the next radius from the decrease observed in the current poll. Fix $c>0$ and an initial radius $t_0\in(0,D]$. After selecting $x_{k+1}$, keep the radius if the decrease is at least $ct_k^2$, and halve it otherwise:
\begin{equation}\label{eq:dfo-adaptive}
 x_{k+1}\eqdef y(x_k,t_k),\qquad
 t_{k+1}\eqdef
 \begin{cases}
 t_k,&f(x_k)-f(x_{k+1})\ge ct_k^2,\\
 t_k/2,&f(x_k)-f(x_{k+1})<ct_k^2.
 \end{cases}
\end{equation}
We call a poll with $f(x_k)-f(x_{k+1})<ct_k^2$ an \emph{insufficient-decrease poll}. The current point $x_k$ is always a candidate, so $x_{k+1}=x_k$ if no projected point has a smaller objective value. Otherwise, we accept the best projected point, even when its improvement is less than $ct_k^2$. This threshold determines only the radius of the next poll. Algorithm~\ref{alg:dfo} summarizes the two policies.

\begin{algorithm}[t]
\caption{Projected-vertex polling}\label{alg:dfo}
\begin{algorithmic}[1]
\Require Explicit points $v_1,\ldots,v_m$, $x_0\in X$, diameter bound $D>0$, integer budget $N\ge0$
\Require Policy: prescribed, or adaptive with $c>0$ and $t_0\in(0,D]$
\State Evaluate and cache $f(x_0)$
\For{$k=0,\ldots,N-1$}
 \If{policy is prescribed}
 \State $t_k\gets 2D/(k+2)$
 \EndIf
 \State Compute $p_i(x_k,t_k)$ and evaluate $f(p_i(x_k,t_k))$ for every $i$
 \State $x_{k+1}\gets y(x_k,t_k)$ by \eqref{eq:dfo-poll}, and cache its value
 \If{policy is adaptive}
 \State Update $t_{k+1}$ by \eqref{eq:dfo-adaptive}
 \EndIf
\EndFor
\State \Return $x_N$ and $f(x_N)$
\end{algorithmic}
\end{algorithm}

Both policies can use a known upper bound on the diameter in place of $D$, and the convergence guarantees hold with the same substitution. For example, the triangle inequality gives $D\le 2\max_i\norm{v_i-x_0}$, which requires only distances from the initial point.

\subsection{Decrease from one poll}\label{app:dfo-comparison}
We first bound the objective decrease from one poll, then apply this bound to the prescribed radius schedule. Write
\begin{equation}\label{eq:dfo-gap}
 G(x)\eqdef\max_i\ip{\nabla f(x)}{x-v_i},\qquad
 \Delta(x)\eqdef f(x)-f_\star,\qquad 0\le\Delta(x)\le G(x).
\end{equation}
Here $G(x)$ is the \algname{FW} gap. Convexity gives $\Delta(x)\le\ip{\nabla f(x)}{x-x_\star}\le G(x)$ because $x_\star$ is a convex combination of the supplied points.

\begin{lemma}[One-poll decrease]\label{lem:dfo-poll}
Under \Cref{ass:hull,ass:dfo}, for every $x\in X$ and $0<t\le D$,
\begin{equation*}
 f(y(x,t))\le\min\left\{f(x),\ f(x)-\frac tD G(x)+\frac L2t^2\right\}.
\end{equation*}
\end{lemma}
\begin{proof}
Since $x$ is a candidate, $f(y(x,t))\le f(x)$. This also gives the second bound when $G(x)=0$.

For $G(x)>0$, choose a supplied point $v_j$ attaining $G(x)$. Its projected point is $p_j(x,t)=x+\alpha(v_j-x)$, where $\alpha=\min\{1,t/\norm{v_j-x}\}$. Since $\norm{v_j-x}\le D$ and $t\le D$, we have $\alpha\ge t/D$ and $\alpha\norm{v_j-x}\le t$. The poll selects a point whose objective value is no greater than that of $p_j(x,t)$. Applying \Cref{ass:dfo} along this segment gives
\[
 f(y(x,t))\finalrel{\eqref{eq:dfo-poll}}{\le} f(p_j(x,t))\le f(x)-\alpha G(x)+\frac L2\alpha^2\norm{v_j-x}^2
 \finalrel{\eqref{eq:dfo-poll},\eqref{eq:dfo-gap}}{\le} f(x)-\frac tD G(x)+\frac L2t^2.
\]
\end{proof}

\begin{theorem}[Prescribed radii]\label{thm:dfo-schedule}
Under \Cref{ass:hull,ass:dfo}, Algorithm~\ref{alg:dfo} with $t_k=2D/(k+2)$ produces feasible iterates with nonincreasing objective values. For every $k\ge1$,
\begin{equation}\label{eq:dfo-scheduled-rate}
 \Delta_k\eqdef f(x_k)-f_\star\le\frac{2LD^2}{k+2}.
\end{equation}
After $N$ polls, the algorithm has used at most $1+mN$ function evaluations. For any $\varepsilon>0$, taking $N=\max\{1,\lceil2LD^2/\varepsilon\rceil\}$ ensures $\Delta_N\le\varepsilon$.
\end{theorem}
\begin{proof}
Every candidate is feasible, and including $x_k$ in each poll ensures $f(x_{k+1})\le f(x_k)$. Set $\gamma_k=t_k/D=2/(k+2)$. Lemma~\ref{lem:dfo-poll} and $G(x_k)\ge\Delta_k$ give
\begin{equation}\label{eq:dfo-recurrence}
 \Delta_{k+1}\finalrel{\eqref{eq:dfo-gap}}{\le} (1-\gamma_k)\Delta_k+\frac{LD^2}{2}\gamma_k^2.
\end{equation}
At $k=0$, $\gamma_0=1$, so $\Delta_1\le LD^2/2\le2LD^2/3$. If \eqref{eq:dfo-scheduled-rate} holds for some $k\ge1$, then
\[
 \Delta_{k+1}\finalrel{\eqref{eq:dfo-recurrence}}{\le}\frac{2LD^2(k+1)}{(k+2)^2}\le\frac{2LD^2}{k+3},
\]
where $(k+1)(k+3)\le(k+2)^2$. Induction proves \eqref{eq:dfo-scheduled-rate}. The stated choice of $N$ makes its right-hand side at most $\varepsilon$. One initial function evaluation and at most $m$ new evaluations per poll give the evaluation count.
\end{proof}

\subsection{Adaptive radii}\label{app:dfo-adaptive}
When a poll triggers a radius reduction, Lemma~\ref{lem:dfo-poll} bounds the objective error in terms of the current radius. This gives convergence as the radius decreases and a bound on the number of polls needed to reach a given accuracy.

\begin{theorem}[Adaptive radii]\label{thm:dfo-adaptive}
Under \Cref{ass:hull,ass:dfo}, the adaptive policy, run indefinitely, produces nonincreasing objective values converging to $f_\star$, and every cluster point of its iterates is optimal. Let $C\eqdef c+L/2$. At each insufficient-decrease poll with current point $x$, radius $t$, and accepted point $y=y(x,t)$,
\begin{equation}\label{eq:dfo-failure}
 \Delta(y)\le\Delta(x)\le G(x)<CDt.
\end{equation}
For $\varepsilon>0$, let $P_\varepsilon\eqdef\min\{N\in\mathbb{Z}_{\ge0}:\Delta_N\le\varepsilon\}$ be the number of polls needed to reach objective error at most $\varepsilon$, and set
\begin{equation}\label{eq:dfo-J}
 J_\varepsilon\eqdef\max\{0,\lceil\log_2(CDt_0/\varepsilon)\rceil\}.
\end{equation}
Then
\begin{equation}\label{eq:dfo-complexity}
 P_\varepsilon\le\frac{\Delta_0}{ct_0^2}+J_\varepsilon+1+\frac{8C^2D^2}{c\varepsilon}.
\end{equation}
The corresponding number of function evaluations is at most $1+mP_\varepsilon$.
\end{theorem}
\begin{proof}
\emph{Objective error when the radius is halved.}
At an insufficient-decrease poll, $f(x)-f(y)<ct^2$. Lemma~\ref{lem:dfo-poll} therefore gives
\[
 f(x)-ct^2\finalrel{\eqref{eq:dfo-adaptive}}{<}f(y)\le f(x)-\frac tD G(x)+\frac L2t^2.
\]
Rearranging yields $G(x)<(c+L/2)Dt=CDt$. Together with $\Delta(y)\le\Delta(x)\le G(x)$, this proves \eqref{eq:dfo-failure}.

\emph{Convergence.}
Call the consecutive polls at radius $r_j\eqdef t_0/2^j$ phase $j$. Each sufficient-decrease poll in this phase reduces the objective by at least $cr_j^2$. Since the objective is bounded below by $f_\star$, only finitely many such polls can occur before an insufficient-decrease poll halves the radius. Thus every phase ends, and $r_j\to0$. By \eqref{eq:dfo-failure}, the objective error at the end of phase $j$ is less than $CDr_j$. These errors tend to zero. Monotonicity then gives $f(x_k)\to f_\star$, and continuity of $f$ implies that every cluster point is optimal.

\emph{Number of polls.}
Let $s_j$ be the number of sufficient-decrease polls in phase $j$. In the first phase, $s_0ct_0^2\le\Delta_0$. For $j\ge1$, the preceding phase ended with an insufficient-decrease poll at radius $2r_j$. By \eqref{eq:dfo-failure}, phase $j$ therefore starts with objective error at most $2CDr_j$. Summing its sufficient decreases gives
\begin{equation}\label{eq:dfo-phase}
 s_jcr_j^2\finalrel{\eqref{eq:dfo-failure},\eqref{eq:dfo-adaptive}}{\le}2CDr_j,\qquad s_j\le\frac{2CD}{cr_j}\quad(j\ge1).
\end{equation}
The definition of $J_\varepsilon$ ensures $CDr_{J_\varepsilon}\le\varepsilon$, so the target is reached by the end of phase $J_\varepsilon$. Each phase contains $s_j$ sufficient-decrease polls and one final insufficient-decrease poll. Hence
\[
 P_\varepsilon\le\sum_{j=0}^{J_\varepsilon}(s_j+1)
 \finalrel{\eqref{eq:dfo-phase}}{\le}\frac{\Delta_0}{ct_0^2}+J_\varepsilon+1+\frac{4CD}{ct_0}(2^{J_\varepsilon}-1).
\]
If $J_\varepsilon=0$, the final term vanishes. Otherwise, \eqref{eq:dfo-J} gives $2^{J_\varepsilon}<2CDt_0/\varepsilon$. This proves \eqref{eq:dfo-complexity}. The evaluation count follows from one initial evaluation and at most $m$ new evaluations per poll.
\end{proof}

\subsection{Supplied minimizers}\label{app:dfo-supplied}
If a minimizer is one of the supplied points, a radius of at least $D$ makes it a candidate in the first poll. For smaller radii, strong convexity yields a linear convergence rate.

\begin{proposition}[One full-radius poll]\label{prop:dfo-one-poll}
Under \Cref{ass:hull}, suppose that $f$ attains its minimum over $X$ at a supplied point. For any $x\in X$ and $t\ge D$, the poll returns a minimizer using at most $m$ new function evaluations. In particular, the prescribed policy and the adaptive policy initialized with $t_0=D$ reach a minimizer in one poll.
\end{proposition}
\begin{proof}
Since $\norm{v_i-x}\le D\le t$ for every $i$, we have $p_i(x,t)=v_i$. The candidate set therefore contains a minimizer, and selecting its smallest objective value gives $f(y(x,t))=f_\star$.
\end{proof}

\begin{theorem}[Linear convergence]\label{thm:dfo-linear}
Under \Cref{ass:hull,ass:dfo,ass:strong}, suppose $x_\star=v_j$ for some supplied point $v_j$. Run the adaptive policy with $c>0$ and $t_0\in(0,D]$. With $C=c+L/2$, define
\begin{equation}\label{eq:dfo-S}
 S\eqdef\frac{C^2}{2\mu},\qquad M\eqdef\lfloor4S/c\rfloor+1.
\end{equation}
At every insufficient-decrease poll from $x$ to $y=y(x,t)$,
\begin{equation}\label{eq:dfo-strong-failure}
 \Delta(y)\le\Delta(x)<St^2.
\end{equation}
Let $q_0$ count the polls up to and including the first radius halving. Then $q_0\le\Delta_0/(ct_0^2)+1$, and for every integer $n\ge0$,
\begin{equation}\label{eq:dfo-linear-polls}
 \Delta_{q_0+n}\le St_0^2\,4^{-\lfloor n/M\rfloor}.
\end{equation}
For $\varepsilon>0$, set $J_\varepsilon^\star\eqdef\max\{0,\lceil\frac12\log_2(St_0^2/\varepsilon)\rceil\}$. The number of polls needed to reach $\Delta_k\le\varepsilon$ satisfies
\begin{equation}\label{eq:dfo-linear-cost}
 P_\varepsilon\le\frac{\Delta_0}{ct_0^2}+1+(4S/c+1)J_\varepsilon^\star.
\end{equation}
If $L$ is known and $c=L/2$, then $S/c=L/\mu$, giving $O(m(L/\mu)\log(1/\varepsilon))$ function evaluations after the first radius halving as $\varepsilon\downarrow0$.
\end{theorem}
\begin{proof}
\emph{Objective error when the radius is halved.}
Fix an insufficient-decrease poll. Write $r=\norm{x-x_\star}$ and $a=\ip{\nabla f(x)}{x-x_\star}$. If $r=0$, then $\Delta(x)=\Delta(y)=0$. For $r>0$, strong convexity gives
\begin{equation}\label{eq:dfo-strong-direction}
 a\finalrel{\eqref{eq:strong}}{\ge}\Delta(x)+\frac\mu2r^2.
\end{equation}
If $t\ge r$, the projection toward $x_\star$ reaches $x_\star$ itself. Hence $f(y)=f_\star$, and insufficient decrease gives $\Delta(x)<ct^2$.

If $t<r$, the projection toward $x_\star$ takes the fraction $t/r$ of that segment. By \Cref{ass:dfo} and the choice of $y$,
\[
 f(x)-ct^2\finalrel{\eqref{eq:dfo-adaptive}}{<}f(y)\finalrel{\eqref{eq:dfo-poll}}{\le} f(x)-\frac tr a+\frac L2t^2.
\]
Thus $a<Ctr$. Substituting into \eqref{eq:dfo-strong-direction} and completing the square gives
\[
 \Delta(x)\finalrel{\eqref{eq:dfo-strong-direction}}{\le} a-\frac\mu2r^2<Ctr-\frac\mu2r^2
 \le\frac{C^2t^2}{2\mu}\finalrel{\eqref{eq:dfo-S}}{=}St^2.
\]
The upper segment bound and strong convexity imply $L\ge\mu$. Therefore $C^2-2\mu c=(c-L/2)^2+2c(L-\mu)\ge0$, so $S\ge c$. The bound $\Delta(x)<St^2$ consequently holds in the case $t\ge r$ as well. Since $f(y)\le f(x)$, this proves \eqref{eq:dfo-strong-failure}.

\emph{Linear rate and number of polls.}
As in the proof of Theorem~\ref{thm:dfo-adaptive}, phase $j$ consists of the polls at radius $r_j=t_0/2^j$, with $s_j$ sufficient-decrease polls followed by one insufficient-decrease poll. The first phase has $s_0ct_0^2\le\Delta_0$, so $q_0=s_0+1\le\Delta_0/(ct_0^2)+1$.

For $j\ge1$, the preceding phase ends at radius $2r_j$. By \eqref{eq:dfo-strong-failure}, phase $j$ starts with objective error at most $4Sr_j^2$. Summing its sufficient decreases gives
\begin{equation}\label{eq:dfo-strong-phase}
 s_jcr_j^2\finalrel{\eqref{eq:dfo-strong-failure},\eqref{eq:dfo-adaptive}}{\le}4Sr_j^2,\qquad s_j\le4S/c.
\end{equation}
Each phase after the first therefore contains at most $M$ polls. After $n$ further polls, at least $\lfloor n/M\rfloor$ additional phases have ended. The objective error at the end of phase $j$ is at most $Sr_j^2=St_0^2\,4^{-j}$. Monotonicity between these endpoints proves \eqref{eq:dfo-linear-polls}.

By the definition of $J_\varepsilon^\star$, phase $J_\varepsilon^\star$ ends with objective error at most $\varepsilon$. Counting at most $4S/c+1$ polls for each phase after the first gives \eqref{eq:dfo-linear-cost}. Finally, $c=L/2$ gives $C=L$ and $S/c=L/\mu$. Multiplying the poll count by at most $m$ new evaluations per poll yields the stated evaluation rate.
\end{proof}

\subsection{Comparison with \algname{SDS}}\label{app:dfo-sds}
Projected-vertex polling uses the sufficient-decrease test and radius-halving rule of \algname{SDS} \citep[Algorithm~1]{konecny2014sds}. The main difference is the candidate set: \algname{SDS} uses fixed directions for unconstrained Euclidean minimization, while our candidates lie on feasible segments toward the supplied points. Table~\ref{tab:dfo-sds} compares the resulting objective-error and evaluation bounds.

\algname{SDS} polls points $x+tu$ for a fixed positive-spanning set $\mathcal D$ of unit directions. It keeps $t$ after sufficient decrease and halves it otherwise. The method permits selecting the best candidate, and accepting a smaller improvement is discussed in \citet{konecny2014sds}. To compare the guarantees, we first examine what an insufficient-decrease poll implies about the objective error. This identifies how the polling directions enter the bounds and explains the evaluation costs in Table~\ref{tab:dfo-sds}.

Convexity-based direct-search complexity bounds were developed by \citet{dodangeh2016}. Here we compare the geometric quantities entering the bounds for \algname{SDS} and projected-vertex polling.

\paragraph{Objective-error bounds.}
For both methods, an insufficient-decrease poll at a small radius implies a small objective error. The arguments use different quantities. For unconstrained \algname{SDS}, the polling directions ensure that insufficient decrease implies a small gradient. For projected-vertex polling, the feasible segments give a bound on the constrained gap $G(x)$, which directly bounds $\Delta(x)$.

For \algname{SDS}, the quality of the direction set is measured by
\begin{equation}\label{eq:dfo-sds-cosine}
 \eta\eqdef\min_{\norm{g}_2=1}\max_{u\in\mathcal D}\{-\ip gu\}>0.
\end{equation}
For every nonzero gradient, some polling direction $u$ therefore satisfies $-\ip{\nabla f(x)}u\ge\eta\norm{\nabla f(x)}_2$. If the poll gives insufficient decrease, smoothness bounds how large this directional decrease can be. With $C=c+L/2$, this yields \citep[Lemma~10]{konecny2014sds}
\begin{equation}\label{eq:dfo-sds-gradient}
 \norm{\nabla f(x)}_2\finalrel{\eqref{eq:dfo-sds-cosine}}{\le}\frac{C}{\eta}t.
\end{equation}
If $R_0$ bounds the distance to an unconstrained minimizer on the initial sublevel set, convexity gives $\Delta(x)\le R_0\norm{\nabla f(x)}_2$. Thus \algname{SDS} has $\Delta(x)\le CR_0t/\eta$ after insufficient decrease.

For projected-vertex polling, Theorem~\ref{thm:dfo-adaptive} gives $\Delta(x)\le G(x)<CDt$ at the same type of poll. Using $G(x)$ accounts for the constraint: at a constrained minimizer, $G(x)=0$ even when the gradient is nonzero. These are the two convex objective-error bounds in Table~\ref{tab:dfo-sds}. Counting polls between radius halvings then gives the evaluation bounds, with at most $s=|\mathcal D|$ evaluations per poll for \algname{SDS} and $m$ for projected-vertex polling.

Under strong convexity, the unconstrained inequality $\Delta(x)\le\norm{\nabla f(x)}_2^2/(2\mu)$ turns \eqref{eq:dfo-sds-gradient} into $\Delta(x)\le C^2t^2/(2\mu\eta^2)$. For projected-vertex polling, Theorem~\ref{thm:dfo-linear} gives $\Delta(x)<C^2t^2/(2\mu)$ when the minimizer is a supplied point.

\begin{table}[t]
\centering
\caption{Comparison with \algname{SDS} \citep[Lemma~10 and Theorems~12--13]{konecny2014sds}. The objective-error bounds apply after insufficient decrease. Here $s=|\mathcal D|$, $\eta$ is the cosine measure of $\mathcal D$, and $C=c+L/2$. For \algname{SDS}, $R_0$ bounds the distance to an unconstrained minimizer on the initial sublevel set. The convex evaluation bounds show the terms proportional to $1/\varepsilon$, omitting initialization and additive logarithmic terms. The full polling bound is \eqref{eq:dfo-complexity}.}\label{tab:dfo-sds}
\begin{tabular}{@{}>{\raggedright\arraybackslash}p{.25\linewidth}>{\raggedright\arraybackslash}p{.32\linewidth}>{\raggedright\arraybackslash}p{.35\linewidth}@{}}
\toprule
 & \leavevmode\algname{SDS} & Projected-vertex polling\\
\midrule
Feasible domain & $\R^d$ & $X=\operatorname{conv}\{v_1,\ldots,v_m\}$\\[3pt]
Poll displacements & $tu$, $u\in\mathcal D$ fixed & $\min\{1,t/\norm{v_i-x}\}(v_i-x)$\\[3pt]
Evaluations per poll & At most $s$ & At most $m$\\[3pt]
Objective error (convex) & $\Delta(x)\le CR_0t/\eta$ & $\Delta(y)\le\Delta(x)<CDt$\\[3pt]
Evaluation cost (convex) & $O\!\left(\frac{sC^2R_0^2}{c\eta^2\varepsilon}\right)$ & $O\!\left(\frac{mC^2D^2}{c\varepsilon}\right)$\\[7pt]
Objective error (strongly convex) & $\Delta(x)\le\frac{C^2t^2}{2\mu\eta^2}$ & $\Delta(x)<\frac{C^2t^2}{2\mu}$ if $x_\star$ is supplied\\[7pt]
Sufficient conditions for a linear rate & Strong convexity & Strong convexity and a supplied minimizer\\
\bottomrule
\end{tabular}
\end{table}

\paragraph{Why the direction bound changes.}
The \algname{SDS} estimate \eqref{eq:dfo-sds-gradient} divides by the cosine measure $\eta$ of its fixed direction set. Applying it to our directions would require a positive lower bound on their cosine measure throughout the trajectory. Such a bound need not exist, because the directions toward the supplied points change with $x$.

For example, let $X=\operatorname{conv}\{(-1,0),(1,0),(0,1)\}$ and $x=(0,\delta)$ with $0<\delta<1$. As $x$ approaches the bottom edge, the directions toward its two endpoints become nearly horizontal, leaving little alignment with the downward direction. For $\mathcal D_x=\{(v_i-x)/\norm{v_i-x}_2:v_i\ne x\}$ and $g=(0,1)$,
\begin{equation}\label{eq:dfo-degenerate-cosine}
 \eta(\mathcal D_x)\finalrel{\eqref{eq:dfo-sds-cosine}}{\le}\max_{u\in\mathcal D_x}\{-\ip gu\}
 =\frac{\delta}{\sqrt{1+\delta^2}}\longrightarrow0
 \quad\text{as }\delta\downarrow0.
\end{equation}
The resulting factor $1/\eta(\mathcal D_x)$ would grow without bound. Lemma~\ref{lem:dfo-poll} instead compares a feasible projected step with $G(x)$ and gives a bound using the fixed diameter $D$.

\paragraph{Evaluation cost.}
In Table~\ref{tab:dfo-sds}, both convex evaluation bounds contain the factor $C^2/(c\varepsilon)$. The remaining factors are $sR_0^2/\eta^2$ for \algname{SDS} and $mD^2$ for projected-vertex polling. Here $s$ and $m$ count the candidates evaluated in a poll, while $R_0/\eta$ and $D$ come from the respective objective-error bounds.

For example, the coordinate directions $\mathcal D=\{\pm e_1,\ldots,\pm e_d\}$ have $s=2d$ and $\eta=1/\sqrt d$, so the \algname{SDS} factor becomes $2d^2R_0^2$. For projected-vertex polling, the corresponding factor is $mD^2$, determined by the supplied hull. The two bounds therefore depend on different features of the problem, so neither is uniformly smaller.

\subsection{Constrained direct search}\label{app:dfo-prior}
Feasible polling and sufficient-decrease tests are established tools in constrained direct search. \citet{lewis2000linear} developed feasible pattern search for linear constraints. \citet{lewis2007gss} construct directions from nearby constraints and shorten steps to maintain feasibility. More recently, \citet{roberts2026polling} establish complexity guarantees using polling sets that cover local feasible displacements. For feasible sets given by a finite collection of atoms, \citet{cristofari2021} use inner approximations of their convex hull and establish convergence to stationary points, together with identification results for zero-weight atoms. The comparison below examines how feasible candidates are constructed and what is needed to obtain objective-error and evaluation bounds under convexity.

\paragraph{Representation of the feasible set.}
The constraint-based methods construct directions from an inequality description of $X$. Projected-vertex polling takes the points in $X=\operatorname{conv}\{v_1,\ldots,v_m\}$ as input and evaluates candidates on the segments $[x,v_i]$. Convexity makes each candidate feasible, and a poll requires at most $m$ new function evaluations. If only inequalities are available, obtaining the supplied point list is a separate computational task.

\paragraph{Requirements on the polling set.}
\citet[Definition~4.4]{roberts2026polling} require every sufficiently small feasible displacement to have a nonnegative representation in the polling directions, with a uniform bound on the sum of the coefficients. Our proof uses a comparison with a single supplied point maximizing $G(x)$. Lemma~\ref{lem:dfo-poll} bounds the objective value of its projected candidate, and the point selected by the poll has no larger objective value. This suffices for the convex convergence bounds, without requiring representations of every displacement in $X\cap B(x,t)$.

\algname{BLDS-SIMPLEX} \citep{pernini2026direct} is a closer comparison because it also constructs feasible directions from supplied points. We examine its candidate construction, acceptance rule, and convex convergence bounds in the next subsection.

\subsection{Comparison with \algname{BLDS-SIMPLEX}}\label{app:dfo-pernini}
We became aware of the work of \citet{pernini2026direct} after developing our projected-vertex construction and main results. We include this comparison to clarify the relationship between the methods.

We compare the two methods on the same convex objective and supplied hull, using exact function values. \algname{BLDS-SIMPLEX} was developed for a broader bilevel setting \citep{pernini2026direct}. Our problem is recovered by taking a lower-level objective $y^2/2$ and an upper-level objective independent of $y$. We first describe this specialization, then compare the candidates and prove an $O(m/\varepsilon)$ evaluation bound using convexity.

\paragraph{Candidates and acceptance.}
Using $\mathbf{A}$, $\mathcal S_m$, and $F$ from \eqref{eq:simplex-lift}, \algname{BLDS-SIMPLEX} represents the current point as $x=\mathbf{A}p$. Its input includes initial weights $p^0\in\mathcal S_m$. At a current $(p,\alpha)$, with $0<\alpha\le1$, visit a permutation of the indices and test the positive direction before the negative direction at each index. For $0<p_i<1$, the candidates and effective fractions are
\begin{equation}\label{eq:blds-candidates}
 p_i^+\eqdef p+\alpha(e_i-p),\qquad
 p_i^-\eqdef p+\widehat\alpha_i(p-e_i),\qquad
 \widehat\alpha_i\eqdef\min\left\{\alpha,\frac{p_i}{1-p_i}\right\}.
\end{equation}
When $p_i=0$, omit the away move. When $p_i=1$, both directions are zero and are omitted. Write $\lambda>0$ for their forcing parameter. Accept the first candidate $p'$ satisfying
\begin{equation}\label{eq:blds-accept}
 F(p')\le F(p)-\lambda\alpha^2.
\end{equation}
The threshold uses the nominal $\alpha$, including for a clipped away step. If no candidate qualifies, keep $p$. With expansion and contraction parameters $\delta,\theta\in(0,1)$, the next nominal fraction is
\begin{equation}\label{eq:blds-control}
 \alpha^+\eqdef
 \begin{cases}
 \min\{\alpha_{\max},\alpha/\delta\},&\text{on success},\\
 \max\{\alpha_{\min},\theta\alpha\},&\text{on failure}.
 \end{cases}
\end{equation}
These are the exact-value rules of \citet[Algorithm~1]{pernini2026direct}. One poll ends at the first accepted candidate or after all candidates fail. With the current objective value stored, it requires at most $2m$ new evaluations.

\paragraph{Comparison of the updates.}
The methods differ in their candidate steps and in how they select an update. A forward step of \algname{BLDS-SIMPLEX} uses the same fraction $\alpha$ toward each supplied point, giving $x+\alpha(v_i-x)$. Projected-vertex polling instead moves along each segment until it reaches the radius limit $t$ or the supplied point. For $t=\alpha D$, its fraction $\min\{1,t/\norm{v_i-x}\}$ is at least $\alpha$. Lemma~\ref{lem:nesting} therefore places the convex hull of the common-fraction candidates inside that of the projected candidates. In addition to its forward candidates, \algname{BLDS-SIMPLEX} tests away moves.

\algname{BLDS-SIMPLEX} accepts the first candidate satisfying the sufficient-decrease test, then increases the fraction. If all candidates fail, it keeps the current point and reduces the fraction. Projected-vertex polling evaluates all projected candidates and selects the smallest objective value together with the current point. Its adaptive rule accepts any improvement, keeps the radius after sufficient decrease, and halves it otherwise.

\paragraph{Evaluation bounds for convex objectives.}
To compare convergence guarantees, we first express the simplex gap of \algname{BLDS-SIMPLEX} in the original coordinates. For $x=\mathbf{A}p$ and $F(p)=f(\mathbf{A}p)$, the chain rule gives
\[
 \max_{q\in\mathcal S_m}\ip{\nabla F(p)}{p-q}
 \finalrel{\eqref{eq:simplex-gradient}}{=}\max_i\ip{\nabla f(x)}{x-v_i}\finalrel{\eqref{eq:dfo-gap}}{=}G(x).
\]
The equality also uses that a linear function attains its maximum over the simplex at a vertex. Thus both analyses bound the same gap, which controls the objective error through $\Delta(x)\le G(x)$.

With exact function values, \citet[Theorem~4.3]{pernini2026direct} bound the final gap by $(L\norm{\mathbf{A}}_2^2+\lambda)\alpha_{\min}$ after $O(\alpha_{\min}^{-2})$ polls, for fixed problem and algorithm parameters. Here $\norm{\mathbf{A}}_2$ is the Euclidean operator norm. Choosing $\alpha_{\min}$ proportional to $\varepsilon$ therefore gives an $O(m/\varepsilon^2)$ evaluation bound for objective error at most $\varepsilon$.

The following theorem uses convexity to obtain an $O(m/\varepsilon)$ bound for this exact-value specialization and the parameter choices stated below. The original guarantee also covers objectives without convexity and inexact evaluations. The proof below uses convexity to bound the number of successful polls between successive fraction reductions and requires only the segment-smoothness assumption in the chosen norm.

\begin{theorem}[Convex evaluation complexity]\label{thm:blds-convex}
Under \Cref{ass:hull,ass:dfo}, supply $p^0\in\mathcal S_m$. For any forcing coefficient $\lambda>0$, run the exact-value rules \eqref{eq:blds-candidates}--\eqref{eq:blds-control} with arbitrary index permutations and
\begin{equation}\label{eq:blds-parameters}
 \alpha^0=\alpha_{\max}=1,\qquad
 \theta=\delta=\frac12,\qquad \alpha_{\min}=0.
\end{equation}
Run the method indefinitely, and write $x_k=\mathbf{A}p^k$ after $k$ polls. Put $\Delta_0\eqdef f(\mathbf{A}p^0)-f_\star$ and define
\begin{equation}\label{eq:blds-constants}
 B\eqdef\lambda+\frac{LD^2}{2},\qquad
 r_j\eqdef2^{-j},\qquad
 J_\varepsilon\eqdef\max\{0,\lceil\log_2(B/\varepsilon)\rceil\}\quad(\varepsilon>0).
\end{equation}
Every unsuccessful poll at $(x,\alpha)$ satisfies
\begin{equation}\label{eq:blds-failure}
 0\le\Delta(x)\le G(x)\le B\alpha.
\end{equation}
For each integer $j\ge0$, let $N_j$ count all polls through the first unsuccessful poll at fraction $r_j$. This poll exists, and its unchanged output satisfies $G(x_{N_j})\le Br_j$. Moreover,
\begin{equation}\label{eq:blds-complexity}
 N_{J_\varepsilon}\le\frac{\Delta_0}{\lambda}+J_\varepsilon+1+\frac{8B}{\lambda}(2^{J_\varepsilon}-1)
 \finalrel{\eqref{eq:blds-constants}}{\le}\frac{\Delta_0}{\lambda}+J_\varepsilon+1+\frac{16B^2}{\lambda\varepsilon}.
\end{equation}
The output after these polls has $\Delta(x_{N_{J_\varepsilon}})\le G(x_{N_{J_\varepsilon}})\le\varepsilon$, using at most $1+2mN_{J_\varepsilon}$ function evaluations. The objective sequence is nonincreasing and converges to $f_\star$. Every cluster point is optimal. The same finite bound holds if instead $\alpha_{\min}=r_{J_\varepsilon}$ and the method terminates at its first unsuccessful poll at that floor.
\end{theorem}
\begin{proof}
\emph{Gap at an unsuccessful poll.}
All candidates are feasible by \eqref{eq:blds-candidates}. The acceptance condition in \eqref{eq:blds-accept} makes every successful objective decrease at least $\lambda\alpha^2$, and unsuccessful polls leave the point unchanged. At an unsuccessful poll, every nonzero forward candidate has been tested and failed the acceptance condition \eqref{eq:blds-accept}. Since $\alpha\le1$, each forward step is feasible without truncation. Combining the failed acceptance test with \Cref{ass:dfo} gives, for every such index,
\[
 f(x)-\lambda\alpha^2\finalrel{\eqref{eq:blds-accept}}{<}f(x+\alpha(v_i-x))
 \le f(x)+\alpha\ip{\nabla f(x)}{v_i-x}+\frac L2\alpha^2\norm{v_i-x}^2.
\]
Rearranging and using $\norm{v_i-x}\le D$ gives
\[
 \ip{\nabla f(x)}{x-v_i}
 <\left(\lambda+\frac L2\norm{v_i-x}^2\right)\alpha
 \le\left(\lambda+\frac{LD^2}{2}\right)\alpha
 \finalrel{\eqref{eq:blds-constants}}{=} B\alpha.
\]
If the forward direction is zero, its directional gap is zero and the same weak bound holds. Maximizing over $i$ and using \eqref{eq:dfo-gap} proves \eqref{eq:blds-failure}. Successful away steps satisfy the same decrease test, so they also contribute to the objective reduction used below.

\emph{Polls between successive fraction reductions.} Successful polls may expand the fraction. We therefore count polls between the first failures at successive values $r_{j-1}$ and $r_j$. Initially all fractions are one until the first failure. There can be at most $\Delta_0/\lambda$ successes before that failure, so $N_0\le\Delta_0/\lambda+1$.
Suppose the first failure at $r_{j-1}=2r_j$ has occurred, for $j\ge1$. The following poll starts at fraction $r_j$. Until its first failure at $r_j$, all fractions are at least $r_j$, since the only contraction is halving after failure. If this interval were infinite, infinitely many successes would each decrease $f$ by at least $\lambda r_j^2$, which is impossible. With only finitely many successes, repeated failures would instead reach and fail at $r_j$ in finite time. This proves existence of every $N_j$ by induction.

Let $S_j$ and $U_j$ count successful and unsuccessful polls in the interval after poll $N_{j-1}$ and through poll $N_j$, including the latter. Let $\Delta_{\mathrm{entry},j}$ be its initial objective error. Its preceding failure, objective monotonicity, and the sufficient-decrease test give
\begin{equation*}
 S_j\lambda r_j^2
 \finalrel{\eqref{eq:blds-accept}}{\le} \Delta_{\mathrm{entry},j}
 \finalrel{\eqref{eq:blds-failure},\eqref{eq:blds-control}}{\le} 2Br_j,
 \qquad S_j\le\frac{2B}{\lambda r_j}.
\end{equation*}
For the unsuccessful count, write $\alpha=2^{-\ell}$, where $\ell\ge0$ is an integer. The interval starts at level $j$ and, after its final failure, ends at level $j+1$. Each failure increases $\ell$ by one. Each success with $\ell>0$ decreases it by one. A success at the cap $\alpha=1$ leaves it zero. If $S_j^{\mathrm{cap}}$ counts those capped successes, it follows that
\begin{equation*}
 U_j-(S_j-S_j^{\mathrm{cap}})=1,\qquad
 U_j\le S_j+1,\qquad
 N_j-N_{j-1}\le2S_j+1.
\end{equation*}
\emph{Total count and convergence.} Summing the interval lengths gives, for every integer $J\ge0$,
\begin{align*}
 N_J
 &=N_0+\sum_{j=1}^J(N_j-N_{j-1})\\
 &\le
 \frac{\Delta_0}{\lambda}+1+\sum_{j=1}^J(2S_j+1)\\
 &\le
 \frac{\Delta_0}{\lambda}+J+1+\frac{4B}{\lambda}\sum_{j=1}^J\frac1{r_j}
 \finalrel{\eqref{eq:blds-constants}}{=}\frac{\Delta_0}{\lambda}+J+1+\frac{8B}{\lambda}(2^J-1).
\end{align*}
The sums are empty when $J=0$. For $J=J_\varepsilon$, \eqref{eq:blds-constants} gives $Br_J\le\varepsilon$. If $J\ge1$, it also gives $2^J<2B/\varepsilon$, yielding the second bound in \eqref{eq:blds-complexity}. When $J=0$ that bound is immediate. The point is unchanged on failure, so \eqref{eq:blds-failure} proves the claimed gap bound at $x_{N_J}$. The cached initial value and at most $2m$ new values per poll prove the evaluation count. As $j\to\infty$, these gaps tend to zero. Objective monotonicity gives convergence along the whole sequence, and compactness and continuity give optimality of its cluster points.

\emph{Positive stopping floor.} With the same index permutations, setting $\alpha_{\min}=r_J$ leaves all candidates and decisions unchanged through the first unsuccessful poll at $r_J$. Terminating there therefore gives the same poll count and gap bound.
\end{proof}

With $\lambda=LD^2/2$, the term proportional to $1/\varepsilon$ in Theorem~\ref{thm:blds-convex} is at most $32LD^2/\varepsilon$ polls, or $64mLD^2/\varepsilon$ evaluations. Thus the two methods have the same $O(m/\varepsilon)$ worst-case evaluation order under the stated assumptions. Their actual costs can differ: projected-vertex polling evaluates at most $m$ candidates, while \algname{BLDS-SIMPLEX} may stop early after a success or test up to $2m$ candidates.

\paragraph{Common-fraction polling.}
The prescribed-radius rate can also be obtained using a common fraction toward every supplied point. To see this, define
\begin{equation*}
 \widehat y(x,\beta)\in\argmin_{z\in\{x,\,x+\beta(v_1-x),\ldots,x+\beta(v_m-x)\}}f(z),
 \qquad 0\le\beta\le1.
\end{equation*}
Choosing an index attaining $G(x)$ in \eqref{eq:dfo-gap} yields
\[
 f(\widehat y(x,\beta))\le f(x)-\beta G(x)+\frac{LD^2}{2}\beta^2,\qquad
 \Delta(\widehat y(x,\beta))\finalrel{\eqref{eq:dfo-gap}}{\le}(1-\beta)\Delta(x)+\frac{LD^2}{2}\beta^2.
\]
The second inequality uses $G(x)\ge\Delta(x)$. With $\beta_k=2/(k+2)$, it becomes the recurrence \eqref{eq:dfo-recurrence}. The base case and induction in Theorem~\ref{thm:dfo-schedule} give exactly \eqref{eq:dfo-scheduled-rate}. Thus common-fraction candidates also attain the prescribed $O(1/k)$ objective rate when every forward candidate is evaluated and the best is selected.

The larger hull of projected candidates therefore does not, by itself, imply a better worst-case convex evaluation order. The next subsection examines a different distinction: forward moves can fail to converge linearly on a strongly convex objective, while an away move can solve the same example in two polls.

\subsection{Strong convexity alone is insufficient}\label{app:dfo-obstruction}
When the minimizer is not a supplied point, strong convexity does not guarantee a linear rate for projected-vertex polling. We show this on a triangle where every sequence of forward moves with nonincreasing objective values fails to converge linearly. An away move allows \algname{BLDS-SIMPLEX} to reach the same minimizer in two polls.

\paragraph{Limitation of forward moves.}
\begin{proposition}[A forward-update lower bound]\label{prop:dfo-obstruction}
In the Euclidean norm, let $X=\operatorname{conv}\{v_1,v_2,v_3\}$, with
\begin{equation}\label{eq:dfo-triangle}
 v_1=(-1,0),\qquad v_2=(1,0),\qquad v_3=(0,1),\qquad
 x_0=(0,1/4),\qquad f(u,h)=h+\frac12(u^2+h^2).
\end{equation}
Then $L=\mu=1$, the unique constrained minimizer is $x_\star=(0,0)$, and $f_\star=0$. No sequence of updates with nonincreasing objective values
\begin{equation}\label{eq:dfo-endpoint-update}
 x_{k+1}=(1-\alpha_k)x_k+\alpha_k v_{i_k},\qquad
 \alpha_k\in[0,1],\quad i_k\in\{1,2,3\},
\end{equation}
can satisfy $\Delta_k\le A q^k$ for all sufficiently large $k$, for any $A>0$ and $q\in(0,1)$.
\end{proposition}
\begin{proof}
\emph{Positive height at every iterate.}
The Hessian is $\mathbf{I}$, so $L=\mu=1$. Since $h\ge0$ on $X$, $f(u,h)\ge(u^2+h^2)/2$, with unique minimum at $(0,0)$. Moreover,
\begin{equation*}
 f(x_k)\le f(x_0)\finalrel{\eqref{eq:dfo-triangle}}{=} \frac9{32}
 <\frac12\finalrel{\eqref{eq:dfo-triangle}}{=} \min_i f(v_i).
\end{equation*}
Therefore no full step $\alpha_k=1$ is possible. Writing $x_k=(u_k,h_k)$, nonnegative vertex heights imply
\begin{equation}\label{eq:dfo-height}
 h_{k+1}\finalrel{\eqref{eq:dfo-endpoint-update},\eqref{eq:dfo-triangle}}{\ge} (1-\alpha_k)h_k>0,
\end{equation}
where positivity follows inductively from $h_0=1/4$ and $\alpha_k<1$.

\emph{Contradiction with a linear rate.} Suppose the stated linear objective bound holds. Then $\norm{x_k}_2\le\sqrt{2A}\,q^{k/2}$ on a tail, so $x_k\to0$ and $\sum_k\norm{x_{k+1}-x_k}_2<\infty$ by the triangle inequality. Every supplied vertex has norm one. Once $\norm{x_k}_2<1/2$, equation \eqref{eq:dfo-endpoint-update} gives
\[
 \alpha_k\finalrel{\eqref{eq:dfo-endpoint-update}}{=}
 \frac{\norm{x_{k+1}-x_k}_2}{\norm{v_{i_k}-x_k}_2}
 \le2\norm{x_{k+1}-x_k}_2.
\]
Thus $\sum_k\alpha_k<\infty$. Choose $k_0$ late enough that $\alpha_k\le1/2$ for $k\ge k_0$. Iterating \eqref{eq:dfo-height} and using $\log(1-a)\ge-2a$ on $[0,1/2]$ gives
\[
 h_k\finalrel{\eqref{eq:dfo-height}}{\ge} h_{k_0}\prod_{j=k_0}^{k-1}(1-\alpha_j)
 \ge h_{k_0}\exp\!\left(-2\sum_{j=k_0}^{\infty}\alpha_j\right)>0.
\]
The right-hand side is a fixed positive constant, contradicting $h_k\to0$.
\end{proof}
The prescribed and adaptive policies still converge in objective by Theorems~\ref{thm:dfo-schedule} and~\ref{thm:dfo-adaptive}. Proposition~\ref{prop:dfo-obstruction} shows that this convergence cannot be linear on the example. Allowing an objective increase makes the two-step path $x_0\to v_2\to x_\star$ possible.

\paragraph{Reaching the minimizer with an away move.}
An away move from the top vertex can reduce the height without creating a horizontal displacement. The following result shows that this move passes the acceptance test of \algname{BLDS-SIMPLEX} in its second poll.

\begin{proposition}[A two-poll solution]\label{prop:blds-away}
For the data in \eqref{eq:dfo-triangle}, run the exact-value \algname{BLDS-SIMPLEX} rules \eqref{eq:blds-candidates}--\eqref{eq:blds-control}, with the parameters in \eqref{eq:blds-parameters}, forcing coefficient $\lambda=1$, and initial weights $p^0=(3/8,3/8,1/4)$.
Choose index $3$ first in the second poll. The first poll is unsuccessful, and the second accepts an away step attaining $x_2=(0,0)=x_\star$.
\end{proposition}
\begin{proof}
\emph{First poll.} The initial weights give $\mathbf{A}p^0=x_0=(0,1/4)$ and $f(x_0)=9/32$. At $\alpha^0=1$, the acceptance test requires an objective value at most $9/32-1<0$. Since $f\ge0$ on $X$, every candidate is rejected. Thus $p^1=p^0$ and $\alpha^1=1/2$.

\emph{Second poll.} Index $3$ is tested first. Its forward candidate is $(0,5/8)$, whose value $105/128$ exceeds $f(x_1)=9/32$, so it is rejected. The away candidate uses $\widehat\alpha_3=\min\{1/2,1/3\}=1/3$, removing all weight from the top vertex:
\[
 p_3^-\finalrel{\eqref{eq:blds-candidates}}{=}(1/2,1/2,0),\qquad \mathbf{A}p_3^-\finalrel{\eqref{eq:simplex-lift},\eqref{eq:dfo-triangle}}{=}(0,0)=x_\star.
\]
Its decrease satisfies the test based on the nominal fraction $\alpha^1=1/2$:
\[
 f(x_1)-f(\mathbf{A}p_3^-)\finalrel{\eqref{eq:dfo-triangle}}{=}\frac9{32}>\frac14=\lambda(\alpha^1)^2.
\]
The candidate is therefore accepted, giving $x_2=x_\star$. The first poll evaluates this same point but rejects it because its acceptance threshold is larger.
\end{proof}

\paragraph{Exact radius optimization.}
The forward-move restriction also applies if the radius is optimized exactly. As $t$ varies, $p_i(x,t)$ traces the entire segment $[x,v_i]$, so, with $p_i(x,0)=x$,
\begin{equation*}
 \min_{t\ge0}\min_i f(p_i(x,t))
 \finalrel{\eqref{eq:dfo-poll}}{=}
 \min_i\min_{0\le\beta\le1}f((1-\beta)x+\beta v_i).
\end{equation*}
This joint search over the vertex segments is the sequential greedy rule of \citet[Algorithm~II.1]{zhang2003}. It selects a forward move with nonincreasing objective value, so Proposition~\ref{prop:dfo-obstruction} applies to it as well. Optimizing the radius exactly therefore does not remove the limitation illustrated by this example.

\section{Optimal experimental design}\label{app:design}
In optimal experimental design, the variables specify how an observation budget is allocated among candidate experiments. Their information matrices give a convex-hull formulation to which \algname{PVD} applies. We study regularized D-optimal design, where a positive definite prior keeps the objective smooth, and compare how the methods select an experiment and the amount of weight assigned to it.

\subsection{Design formulation}\label{app:design-setup}
Suppose we can choose among $m$ candidate experiments and must decide how to distribute a fixed observation budget among them. In approximate experimental design, this allocation is described by continuous weights $p_i\ge0$ with $\sum_i p_i=1$. Thus $p\in\mathcal S_m$, and $p_i$ is the fraction assigned to experiment $i$.

The allocation is evaluated through the information it provides about the unknown parameters. In a linear observation model, experiment $i$ has a known regressor $u_i\in\R^r$. With independent Gaussian noise of unit variance, its information contribution is $u_i u_i^\top$. Weighting these contributions by $p_i$ and adding the prior information gives the total information matrix defined below. We normalize the new observation budget to one and express the prior in the same units.

For the given regressors $u_1,\ldots,u_m\in\R^r$, prior information matrix $\mathbf{M}_0$, and allocation $p\in\mathcal S_m$, define
\begin{equation}\label{eq:design-matrices}
 \mathbf{V}_i\eqdef\mathbf{M}_0+u_i u_i^\top,\qquad
 \mathbf{M}(p)\eqdef\mathbf{M}_0+\sum_i p_i u_i u_i^\top=\sum_i p_i\mathbf{V}_i,\qquad
 \mathcal X_{\mathbf{M}}\eqdef\operatorname{conv}\{\mathbf{V}_1,\ldots,\mathbf{V}_m\}.
\end{equation}
\begin{assumption}[Regularized design]\label{ass:design}
The prior information matrix $\mathbf{M}_0$ is symmetric positive definite, and the information matrices $\mathbf{V}_i$ have positive Frobenius diameter $D_M\eqdef\max_{i,j}\|\mathbf{V}_i-\mathbf{V}_j\|_F>0$.
\end{assumption}
Here $\mathbf{M}(p)$ is the total information matrix, and $\mathbf{V}_i$ corresponds to assigning the entire new budget to experiment $i$. Thus the attainable information matrices form the convex hull $\mathcal X_{\mathbf{M}}$. If $D_M=0$, every allocation gives the same matrix.

\paragraph{The objective.}
Regularized D-optimal design maximizes the determinant of the total information matrix, or equivalently solves
\[
 \min_{p\in\mathcal S_m} f_D(\mathbf{M}(p)),\qquad f_D(\mathbf{M})\eqdef-\log\det\mathbf{M}.
\]
The positive definite prior ensures that $\mathbf{M}(p)$ is positive definite for every allocation. This matrix formulation is standard in optimal design \citep{molchanovzuyev2004,yu2011}. We use the inner product $\langle\mathbf{G},\mathbf{H}\rangle=\operatorname{tr}(\mathbf{G}\mathbf{H})$ and its Frobenius norm on symmetric matrices. The problem is therefore a convex-hull optimization problem in a Euclidean space, with the matrices $\mathbf{V}_i$ as the supplied points.

\paragraph{Updating the allocation.}
A step of \algname{PVD} toward $\mathbf{V}_i$ updates the allocation and information matrix by
\begin{equation}\label{eq:design-mixture}
 p^+=(1-\beta)p+\beta e_i,\qquad
 \mathbf{M}(p^+)\finalrel{\eqref{eq:design-matrices}}{=}(1-\beta)\mathbf{M}(p)+\beta\mathbf{V}_i.
\end{equation}
This is the classical vertex-direction update \citep{yu2011}. Ordinary \algname{FW}, exact joint segment search, and \algname{PVD} use this update but choose the experiment $i$ and fraction $\beta$ differently. Ordinary \algname{FW} selects an experiment using the linear model, then chooses the fraction. Exact joint segment search minimizes the objective over both choices, giving the sequential greedy rule of \citet{zhang2003}. \algname{PVD} with a common smoothness constant jointly minimizes the quadratic bound on the objective change.

\subsection{\algname{PVD} for regularized design}\label{app:design-rates}
To apply \algname{PVD} to the information matrices, we first bound the curvature of $f_D$. The positive definite prior bounds every feasible matrix away from singularity. Define
\begin{equation}\label{eq:design-constants}
 \delta\eqdef\lambda_{\min}(\mathbf{M}_0),\qquad
 \Lambda\eqdef\lambda_{\max}(\mathbf{M}_0)+\max_i\|u_i\|_2^2,\qquad
 L_D\eqdef\delta^{-2},\qquad \mu_D\eqdef\Lambda^{-2}.
\end{equation}
\paragraph{Computing the update.}
At the current matrix $\mathbf{M}=\mathbf{M}(p)$, the negative directional derivative toward experiment $i$ is
\begin{equation}
 a_i(\mathbf{M})\eqdef\operatorname{tr}\bigl(\mathbf{M}^{-1}(\mathbf{V}_i-\mathbf{M})\bigr)
 \finalrel{\eqref{eq:design-matrices}}{=}
 u_i^\top \mathbf{M}^{-1}u_i-\sum_jp_j u_j^\top \mathbf{M}^{-1}u_j,\label{eq:design-slopes}
\end{equation}
Write $d_i(\mathbf{M})\eqdef\|\mathbf{V}_i-\mathbf{M}\|_F$. For $d_i(\mathbf{M})>0$, minimizing the quadratic model on this segment gives the step fraction $\beta_i$ and predicted decrease $G_i$:
\begin{equation}\label{eq:design-scan}
 \beta_i\eqdef\min\left\{1,\frac{\max\{a_i(\mathbf{M}),0\}}{L_Dd_i(\mathbf{M})^2}\right\},\qquad
 G_i\eqdef\beta_i a_i(\mathbf{M})-\frac{L_D}{2}\beta_i^2d_i(\mathbf{M})^2.
\end{equation}
For $d_i(\mathbf{M})=0$, set $\beta_i=G_i=0$. Select an index maximizing $G_i$ and update the weights and matrix by \eqref{eq:design-mixture} with $\beta=\beta_i$. Starting from any $p_0\in\mathcal S_m$, repeat this scan until the budget is exhausted or the following objective-error bound is below the requested tolerance:
\begin{equation}\label{eq:design-gap}
 0\le f_D(\mathbf{M})-f_D(\mathbf{M}_\star)\finalrel{\eqref{eq:dfo-gap},\eqref{eq:design-slopes}}{\le} G_D(\mathbf{M}),\qquad
 G_D(\mathbf{M})\eqdef\max_i a_i(\mathbf{M}).
\end{equation}
The same scan computes $G_D(\mathbf{M})$. If every $G_i=0$, the current design is optimal, as the proof below shows. A single-experiment initial design is feasible because the prior makes its information matrix positive definite.

\begin{proposition}[Design convergence]\label{prop:design-rates}
Under \Cref{ass:design}, $f_D$ is $L_D$-smooth and $\mu_D$-strongly convex on $\mathcal X_{\mathbf{M}}$ in the Frobenius norm. The scan \eqref{eq:design-scan}, followed by \eqref{eq:design-mixture}, implements \eqref{eq:intro-rule} with $L=L_D$. There is a unique optimal information matrix $\mathbf{M}_\star$. Different allocation vectors may produce this same matrix. Let $\Delta_k\eqdef f_D(\mathbf{M}_k)-f_D(\mathbf{M}_\star)$, $\kappa_D\eqdef(\Lambda/\delta)^2$, and
\begin{equation*}
 V_{\star,M}\eqdef\min_{\substack{p\in\mathcal S_m\\\mathbf{M}(p)=\mathbf{M}_\star}}
 \sum_i p_i\|\mathbf{V}_i-\mathbf{M}_\star\|_F^2.
\end{equation*}
The following bounds hold for $k\ge1$ and $k\ge0$, respectively:
\begin{equation}\label{eq:design-rates}
 \Delta_k\finalrel{\eqref{eq:baseline}}{\le}\frac{2L_DD_M^2}{k+2},\qquad
 \Delta_k\finalrel{\eqref{eq:rate}}{\le}\frac{2L_DV_{\star,M}}{k+2\kappa_D}
 +\Delta_0\left(\frac{2\kappa_D}{k+2\kappa_D}\right)^2.
\end{equation}
If $\mathbf{M}_\star=\mathbf{V}_j$ for some supplied experiment $j$, then $\Delta_k\le(1-\delta^2/\Lambda^2)^k\Delta_0$.
\end{proposition}
\begin{proof}
\emph{Curvature and uniqueness.}
Every $\mathbf{M}\in\mathcal X_{\mathbf{M}}$ satisfies $\delta \mathbf{I}\preceq \mathbf{M}\preceq\Lambda \mathbf{I}$ by \eqref{eq:design-matrices} and \eqref{eq:design-constants}. Matrix differentiation gives
\begin{equation*}
 \nabla f_D(\mathbf{M})= -\mathbf{M}^{-1},\qquad
 D^2f_D(\mathbf{M})[\mathbf{H},\mathbf{H}]=
 \|\mathbf{M}^{-1/2}\mathbf{H}\mathbf{M}^{-1/2}\|_F^2
\end{equation*}
for every symmetric displacement $\mathbf{H}$. In an orthonormal eigenbasis of $\mathbf{M}$, the last expression is $\sum_{a,b}\mathbf{H}_{ab}^2/(\lambda_a(\mathbf{M})\lambda_b(\mathbf{M}))$. Hence
\begin{equation*}
 \mu_D\|\mathbf{H}\|_F^2
 \finalrel{\eqref{eq:design-constants}}{\le}
 D^2f_D(\mathbf{M})[\mathbf{H},\mathbf{H}]
 \finalrel{\eqref{eq:design-constants}}{\le}
 L_D\|\mathbf{H}\|_F^2.
\end{equation*}
Integrating these inequalities along feasible segments proves smoothness and strong convexity with constants $L_D$ and $\mu_D$. The feasible hull is compact, and $f_D$ is continuous on it, so a minimizer exists. Strong convexity makes $\mathbf{M}_\star$ unique, although several weight vectors may represent it.

\emph{Update and convergence bounds.}
Since $\nabla f_D(\mathbf{M})=-\mathbf{M}^{-1}$, the slope and distance above are $a_i$ and $d_i$ defined in Subsection~\ref{app:scan-implementation}. Thus \eqref{eq:design-scan} minimizes each segment model as in \eqref{eq:beta}, and selecting the largest $G_i$ gives the \algname{PVD} update. Theorem~\ref{thm:equivalence} supplies its optimized-radius interpretation. Proposition~\ref{prop:convex} gives the first bound in \eqref{eq:design-rates}. Applying Theorem~\ref{thm:rates} in the Frobenius inner product, with $\rho=1$ and $L_D/\mu_D=\kappa_D$, gives the second bound in \eqref{eq:design-rates} and the linear bound when $\mathbf{M}_\star=\mathbf{V}_j$.

\emph{Objective-error bound and stopping.}
For any representation $\mathbf{M}_\star=\sum_i p_{\star,i}\mathbf{V}_i$, convexity gives
\[
 f_D(\mathbf{M})-f_D(\mathbf{M}_\star)
 \le
 \operatorname{tr}\bigl(\mathbf{M}^{-1}(\mathbf{M}_\star-\mathbf{M})\bigr)
 \finalrel{\eqref{eq:design-slopes}}{=} \sum_i p_{\star,i}a_i(\mathbf{M})
 \le\max_i a_i(\mathbf{M}).
\]
Also $\sum_i p_i a_i(\mathbf{M})=0$ by \eqref{eq:design-slopes}, so $G_D(\mathbf{M})\ge0$. This proves \eqref{eq:design-gap}. If every $G_i=0$, then every $a_i(\mathbf{M})\le0$: a positive slope at positive distance would give a positive model decrease, and a zero distance gives a zero slope. Hence $G_D(\mathbf{M})=0$, so the current design is optimal.
\end{proof}

The second bound in \eqref{eq:design-rates} replaces the global diameter $D_M^2$ with $V_{\star,M}$, which measures the spread of the information matrices used by an optimal design. This can give a smaller bound when those matrices are close to $\mathbf{M}_\star$, even if other candidate matrices are far away.

\paragraph{Computational cost.}
Each \algname{PVD} scan computes the slopes $a_i(\mathbf{M})$ and squared distances $d_i(\mathbf{M})^2$ for all experiments. The distances can be obtained directly from the regressors, without forming or storing the matrices $\mathbf{V}_i$. With $\mathbf{S}\eqdef\mathbf{M}-\mathbf{M}_0$, we have
\[
 d_i(\mathbf{M})^2\finalrel{\eqref{eq:design-matrices}}{=}\|u_i\|_2^4-2u_i^\top\mathbf{S}u_i+\|\mathbf{S}\|_F^2.
\]
Factoring $\mathbf{M}$ costs $O(r^3)$ arithmetic operations. Evaluating the quadratic forms $u_i^\top\mathbf{M}^{-1}u_i$ and $u_i^\top\mathbf{S}u_i$ for all $m$ experiments costs $O(mr^2)$, giving a total of $O(r^3+mr^2)$ per update. Storing the regressors, weights, and working matrices requires $O(mr+r^2)$ memory. The ordinary vertex-direction method uses the same leverage values $u_i^\top\mathbf{M}^{-1}u_i$, so its vertex-selection scan has the same arithmetic order. An exact line search adds to that cost.

\paragraph{A-optimality.}
The same construction applies to the regularized A-optimal objective $f_A(\mathbf{M})\eqdef\operatorname{tr}(\mathbf{M}^{-1})$. Its gradient is $-\mathbf{M}^{-2}$, so the \algname{PVD} scan uses the directional slopes $\operatorname{tr}(\mathbf{M}^{-2}(\mathbf{V}_i-\mathbf{M}))$ and the same Frobenius distances.

To obtain the curvature constants, differentiate twice. For a symmetric displacement $\mathbf{H}$, expressed in an orthonormal eigenbasis of $\mathbf{M}$,
\[
 D^2f_A(\mathbf{M})[\mathbf{H},\mathbf{H}]
 =2\operatorname{tr}(\mathbf{M}^{-1}\mathbf{H}\mathbf{M}^{-1}\mathbf{H}\mathbf{M}^{-1})
 =2\sum_{a,b}\frac{\mathbf{H}_{ab}^2}{\lambda_a(\mathbf{M})^2\lambda_b(\mathbf{M})}.
\]
Since every eigenvalue lies in $[\delta,\Lambda]$, this expression is between $2\Lambda^{-3}\|\mathbf{H}\|_F^2$ and $2\delta^{-3}\|\mathbf{H}\|_F^2$. Thus $f_A$ is $L_A$-smooth and $\mu_A$-strongly convex with $L_A=2\delta^{-3}$ and $\mu_A=2\Lambda^{-3}$. Using $L_A$ in \eqref{eq:design-scan} gives the A-optimal \algname{PVD} update, and Proposition~\ref{prop:convex} and Theorem~\ref{thm:rates} give its convergence bounds with these constants.

\subsection{Classical D-optimality}\label{app:design-classical}
In classical D-optimal design, there is no prior information and the supplied matrices are $u_i u_i^\top$. These matrices are singular when $r\ge2$, so the uniform curvature bounds in Subsection~\ref{app:design-rates} no longer apply. Specialized \algname{FW} theory treats the logarithmic barrier directly \citep{zhaofreund2023}.

The determinant calculation underlying the classical vertex-direction method \citep[Section~2.2]{yu2011} gives a special selection property: choosing a vertex by the linear oracle and then performing exact line search finds the best objective value over all vertex segments from the current matrix. Thus jointly optimizing the experiment and step fraction gives the same value as this two-stage procedure.

\begin{proposition}[Equivalence of exact searches]\label{prop:design-classical}
Let $r\ge2$ and let $\mathbf{M}=\sum_i p_i u_i u_i^\top\succ0$. Consider $f(\mathbf{M})=-\log\det\mathbf{M}$ on the unregularized design hull, with $f=+\infty$ at singular matrices. Choose any index $j$ maximizing $\ell_i\eqdef u_i^\top\mathbf{M}^{-1}u_i$. Exact line search from $\mathbf{M}$ toward $u_j u_j^\top$ attains the minimum of $f$ over all segments $[\mathbf{M},u_i u_i^\top]$.
\end{proposition}
\begin{proof}
\emph{The linear-oracle choice.}
Since $\nabla f(\mathbf{M})=-\mathbf{M}^{-1}$, the negative directional derivative toward $u_i u_i^\top$ is $\ell_i-r$. The linear oracle therefore selects an index maximizing $\ell_i$.

\emph{Comparison at each step fraction.}
For $0\le\beta<1$, the matrix determinant lemma gives
\[
 \det\bigl((1-\beta)\mathbf{M}+\beta u_i u_i^\top\bigr)
 =\det(\mathbf{M})(1-\beta)^{r-1}(1-\beta+\beta\ell_i).
\]
For every fixed $0<\beta<1$, the right-hand side increases with $\ell_i$. Hence experiment $j$ gives the largest determinant, and therefore the smallest objective value, at every such fraction. At $\beta=0$, all candidates equal $\mathbf{M}$. At $\beta=1$, every candidate is singular because $r\ge2$.

The determinant is continuous on the closed segment toward $u_j u_j^\top$, so it attains a maximum. This maximum is positive because $\det(\mathbf{M})>0$, and thus corresponds to a finite minimum of $f$. Since experiment $j$ is best at each fraction, exact line search on its segment attains the minimum over all vertex segments.
\end{proof}

The proposition explains why the classical vertex-direction method can select the experiment before optimizing the step fraction \citep{yu2011}. With a positive definite prior, the segment toward $\mathbf{V}_i=\mathbf{M}_0+u_i u_i^\top$ instead has the form $(1-\beta)\mathbf{M}+\beta\mathbf{M}_0+\beta u_i u_i^\top$. At a fixed fraction, the determinant ranks experiments by $u_i^\top((1-\beta)\mathbf{M}+\beta\mathbf{M}_0)^{-1}u_i$. This ranking can change with $\beta$, so the linear-oracle choice need not give the best vertex segment. The next subsection gives an example in which a different vertex choice produces a strictly larger objective decrease.

\subsection{A regularized example}\label{app:design-example}
With prior information, the experiment with the largest initial directional decrease need not give the best update. In the following three-experiment example, \algname{PVD} selects a different experiment from \algname{FW} and achieves a smaller objective value after one update, even when \algname{FW} uses exact line search.

\begin{proposition}[One-step improvement]\label{prop:design-example}
Set $r=2$, $\mathbf{M}_0=\mathbf{I}$, and
\begin{equation}\label{eq:design-example-data}
 u_1=(1/2,1)^\top,\qquad u_2=(1,-1/2)^\top,\qquad
 u_3=(1/2,3/2)^\top,\qquad p_0=e_1.
\end{equation}
The \algname{PVD} rule with $L_D=1$ from \eqref{eq:design-constants} selects experiment $3$ and fraction $28/81$. Ordinary \algname{FW} uniquely selects experiment $2$, and its exact line search gives fraction $1/2$. Their updated matrices satisfy
\begin{equation}\label{eq:design-example-dets}
 \det \mathbf{M}_{\mathrm{PVD}}^+=\frac{17690}{6561}
 >\frac{169}{64}=\det \mathbf{M}_{\rm FW}^+.
\end{equation}
Consequently $f_D(\mathbf{M}_{\mathrm{PVD}}^+)<f_D(\mathbf{M}_{\rm FW}^+)$. The global optimum is attained by the allocation
\begin{equation}\label{eq:design-example-optimum}
 p_\star=(0,29/98,69/98),\qquad \det \mathbf{M}_\star=\frac{11817}{3136}.
\end{equation}
\end{proposition}
\begin{proof}
\emph{Selecting the experiment.}
At the initial matrix $\mathbf{M}=\mathbf{V}_1$, direct substitution gives
\begin{equation*}
 \mathbf{M}\finalrel{\eqref{eq:design-matrices},\eqref{eq:design-example-data}}{=}
 \begin{pmatrix}5/4&1/2\\1/2&2\end{pmatrix},\qquad
 \det \mathbf{M}=9/4,\qquad
 \mathbf{M}^{-1}=\begin{pmatrix}8/9&-2/9\\-2/9&5/9\end{pmatrix}.
\end{equation*}
The slopes and squared distances in \eqref{eq:design-slopes} and \eqref{eq:design-scan} are
$(a_2,a_3)=(25/36,7/12)$ and $(d_2^2,d_3^2)=(25/8,27/16)$.
Here $a_1=d_1=0$, and $L_D=1$ by \eqref{eq:design-constants}. Substituting into \eqref{eq:design-scan} gives
$(\beta_2,\beta_3)=(2/9,28/81)$ and $(G_2,G_3)=(25/324,49/486)$.
Since $G_3>G_2>0$, \algname{PVD} selects experiment $3$. Since $a_2>a_3>0$, ordinary \algname{FW} selects experiment $2$ uniquely.

\emph{Comparing the objective values.}
Along the two selected segments,
\begin{equation}\label{eq:design-example-segment3}
 \det(\mathbf{M}+\beta(\mathbf{V}_2-\mathbf{M}))\finalrel{\substack{\eqref{eq:design-matrices}\\\eqref{eq:design-example-data}}}{=}\frac94+\frac{25}{16}\beta-\frac{25}{16}\beta^2,\quad
 \det(\mathbf{M}+\beta(\mathbf{V}_3-\mathbf{M}))\finalrel{\substack{\eqref{eq:design-matrices}\\\eqref{eq:design-example-data}}}{=}\frac94+\frac{21}{16}\beta-\frac1{16}\beta^2.
\end{equation}
The first polynomial is uniquely maximized at $\beta=1/2$. Substituting this fraction and $\beta=28/81$ into the respective polynomials proves \eqref{eq:design-example-dets}. Since $f_D=-\log\det$, the larger determinant gives the smaller objective value.

\emph{Computing the global optimum.}
First optimize over allocations supported on experiments $2$ and $3$. Writing $p=(0,1-s,s)$, we obtain
\begin{equation*}
 \det \mathbf{M}(p)\finalrel{\eqref{eq:design-matrices},\eqref{eq:design-example-data}}{=}
 \frac94+\frac{69}{16}s-\frac{49}{16}s^2.
\end{equation*}
This quadratic is maximized at $s=69/98$, giving \eqref{eq:design-example-optimum}. To verify optimality over all three experiments, substitution into \eqref{eq:design-slopes} at this matrix gives
$(a_1(\mathbf{M}_\star),a_2(\mathbf{M}_\star),a_3(\mathbf{M}_\star))=(-398/909,0,0)$.
Thus $G_D(\mathbf{M}_\star)=0$, and \eqref{eq:design-gap} proves global optimality.
\end{proof}

\paragraph{Exact joint segment search.}
Minimizing the objective over every vertex segment gives a third update on this example. The determinant along the segment to $\mathbf{V}_3$ is increasing on $[0,1]$ by \eqref{eq:design-example-segment3}, and its endpoint value $7/2$ exceeds the best value $169/64$ on the segment to $\mathbf{V}_2$. Exact joint segment search therefore takes a full step to $\mathbf{V}_3$. The segment from $\mathbf{V}_3$ to $\mathbf{V}_2$ contains $\mathbf{M}_\star$, so the next update reaches the global optimum. The numerical comparisons below include this rule and use \eqref{eq:design-example-optimum} to compute the objective errors.

\subsection{Numerical comparison}\label{app:design-numerics}
The exact example establishes a first-update advantage over ordinary \algname{FW}. We now examine the subsequent iterates and test how performance changes with the strength of the prior. The comparisons report objective accuracy after a fixed number of updates.

\paragraph{Setup.}
All instances have $r=2$, prior $\mathbf{M}_0=\lambda\mathbf{I}$, and initial allocation $p_0=e_1$. We compare four methods: \algname{PVD} with $L_D=\lambda^{-2}$, ordinary \algname{FW} with exact line search, exact joint search over all vertex segments, and pairwise \algname{FW} with exact line search. Ties are resolved by the first index. Each run has a budget of 300 updates, and all methods are evaluated using the objective-error bound $G_D$ in \eqref{eq:design-gap}, with target $G_D\le10^{-6}$.

For pairwise \algname{FW} \citep{yu2011,lacoste2015}, choose $i$ maximizing $u_i^\top\mathbf{M}^{-1}u_i$ and $j$ minimizing it among indices with $p_j>0$. Exact line search along $p+\beta(e_i-e_j)$, with $0\le\beta\le p_j$, determines the update.

In dimension two, exact line search along a symmetric direction $\mathbf{H}$ reduces to maximizing the quadratic
\[
 \det(\mathbf{M}+\beta\mathbf{H})=\det\mathbf{M}+\beta\det(\mathbf{M})\operatorname{tr}(\mathbf{M}^{-1}\mathbf{H})+\beta^2\det\mathbf{H}.
\]
We check the feasible interval's endpoints and, when the quadratic is concave, any stationary point within the interval. Joint segment search repeats this calculation for every experiment.

\begin{figure}[t]
\centering
\input{experiments/design-convergence.tex}
\caption{Regularized design example from Proposition~\ref{prop:design-example}, with $\mathbf{M}_0=\mathbf{I}$, $p_0=e_1$, and $L_D=1$ for \algname{PVD}. Objective errors use the exact optimum \eqref{eq:design-example-optimum}. Teal: \algname{PVD}. Ochre: exact-line-search \algname{FW}. Purple: exact joint segment search. Dark gray: pairwise \algname{FW}. The latter two attain the reference optimum on updates 2 and 3, respectively. Arrows mark their numerically zero errors. Positive errors below $10^{-10}$ are omitted.}\label{fig:design-convergence}
\end{figure}
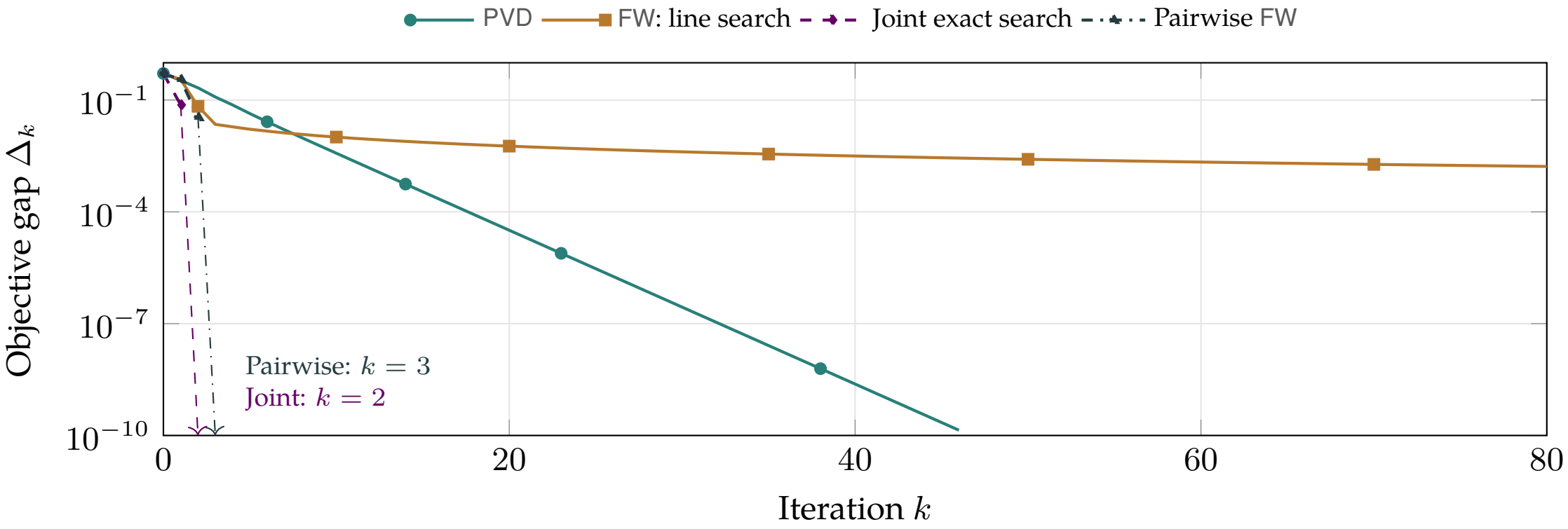

\paragraph{The three-experiment example.}
Figure~\ref{fig:design-convergence} shows the first 80 updates on the instance in Proposition~\ref{prop:design-example}. The plotted objective errors use its exact optimum. \algname{PVD} first meets $G_D\le10^{-6}$ at update 58, while joint segment search and pairwise \algname{FW} meet it at updates 2 and 3. Ordinary \algname{FW} does not meet the target within 300 updates. Its final objective error is approximately $4.61\times10^{-4}$, and its gap bound is $1.56\times10^{-3}$.

The trajectories also show how the methods remove experiment $1$, which has zero weight in the optimal allocation. \algname{PVD} takes a full step to $\mathbf{V}_3$ on update 4, whereas joint segment search does so on update 1. Pairwise \algname{FW} removes experiment $1$ on update 2. Thus \algname{PVD} improves on ordinary \algname{FW} over this run, but joint segment search and pairwise updates reach the optimum much sooner.

\paragraph{Varying the prior.}
To examine the effect of prior strength beyond the constructed example, we test 20 instances with eight independent standard Gaussian regressors in $\R^2$. Each instance is run with $\lambda\in\{0.1,1,10\}$, using the same regressors for all methods and prior strengths. Table~\ref{tab:design-probe} summarizes the final gap bounds and the numbers of runs meeting the target.

\begin{table}[t]
\centering
\small
\caption{Regularized D-optimal design tests with eight candidates in $\R^2$. Each cell gives the median $G_D(\mathbf{M}_{300})$ over the 20 fixed seeds, followed by the number of runs out of 20 with $G_D(\mathbf{M}_{300})\le10^{-6}$. The same candidates, initialization, and update budget are used in every column. Entries below $10^{-12}$ are reported as such rather than as exact zeros. \algname{PVD} uses the valid global coefficient $L_D=\lambda^{-2}$. The other three methods use exact scalar line searches. The reported values bound the objective errors from above.}\label{tab:design-probe}
\input{experiments/design-probe-table.tex}
\end{table}

For $\lambda=0.1$, \algname{PVD} meets the target in none of the 20 runs, compared with 4 for ordinary \algname{FW}, 6 for joint segment search, and 20 for pairwise \algname{FW}. At $\lambda=1$, these counts are 4, 14, 15, and 20. At $\lambda=10$, \algname{PVD} meets the target in 19 runs and each other method does so in all 20. The global coefficient $L_D=\lambda^{-2}$ can therefore limit the practical performance of this \algname{PVD} implementation when the prior is small. The favorable behavior on the constructed example does not persist across this collection.

\paragraph{Reproducibility.}
We generate the Gaussian instances with \texttt{numpy.random.default\_rng(s)} for seeds $s=0,\ldots,19$. The \href{https://anonymous.4open.science/r/PVD_code-C09E/}{accompanying code} reproduces the instances, runs, figure, and table.

\section{Limitations of endpoint updates}\label{sec:limitations}
Selecting a single projected endpoint can limit convergence even for smooth, strongly convex objectives. An update may decrease the objective while increasing the distance to the minimizer. When the minimizer is not among the supplied points, strong convexity alone does not guarantee linear convergence: we give an adaptive \algname{PVD} trajectory with objective error asymptotic to $1/(2k)$, followed by a fixed example on which no radius policy yields linear convergence under the minimizing-endpoint rule. All constructions use the Euclidean norm.

\subsection{Distance to the solution}\label{app:distance-example}
An adaptive \algname{PVD} update can decrease the objective while moving farther from the minimizer, even when that minimizer is a supplied vertex. The following example also compares the update with the exact \algname{BGD} step at the same radius.

\begin{example}[Increasing distance]\label{ex:distance-increase}
Supply the vertices of $X=\operatorname{conv}\{0,(1,1),(2,-4)\}$, start at $x=0$, and consider
\[
 x_\star=(2,-4),\qquad f(z)=\frac12(z-x_\star)^\top\mathbf{H}(z-x_\star),\qquad
 \mathbf{H}=\begin{pmatrix}1&1/4\\1/4&1/8\end{pmatrix}.
\]
The matrix $\mathbf{H}$ is positive definite, with determinant $1/16$, so $x_\star$ is the unique minimizer. Its largest eigenvalue is below $\operatorname{tr}(\mathbf{H})=9/8$, making $L=2$ a valid smoothness constant.

\emph{The \algname{PVD} update.}
At $x=0$, the gradient is $g=(-1,0)$. With $L=2$, \eqref{eq:beta} gives model decreases $1/8$ and $1/20$ toward $(1,1)$ and $(2,-4)$, respectively. \algname{PVD} therefore selects the first segment and takes fraction $1/4$, giving $y=(1/4,1/4)$. Direct substitution yields
\[
 f(y)=\frac{205}{256}<1=f(x),\qquad
 \norm{y-x_\star}_2^2=\frac{169}{8}>20=\norm{x-x_\star}_2^2.
\]
Thus objective descent does not imply a decrease in distance to the solution.

\emph{Comparison with the exact local step.}
The \algname{PVD} step has radius $t=\norm{y-x}_2=\sqrt2/4$. At this radius, \algname{BGD} minimizes $\ip g z$ over $X\cap B(0,t)$. Since $g=(-1,0)$, its minimizer is $(t,0)$: this point maximizes the first coordinate over the ball and is feasible because $(1,0)=\frac16\,0+\frac23(1,1)+\frac16(2,-4)\in X$ and $0<t<1$. Its squared distance satisfies
\[
 \norm{(t,0)-x_\star}_2^2=20-4t+t^2\le20-t^2.
\]
At the same radius, the exact \algname{BGD} step decreases the distance to the minimizer, while the projected-endpoint update increases it.
\end{example}

\subsection{Sublinear convergence}\label{app:slow}
A strongly convex objective can have only sublinear convergence under adaptive \algname{PVD} when its minimizer is not a supplied point. We first explain the restriction imposed by adding at most one supplied point per update, then give a fixed two-dimensional example with objective error asymptotic to $1/(2k)$.\par

On the probability simplex with supplied points $e_1,\ldots,e_m$, consider $f(x)=\norm{x}_2^2/2$. Here $L=\mu=1$, $x_\star=\boldsymbol 1/m$, and $V_\star=1-1/m$. Starting at a vertex, the iterate after $k$ updates has at most $k+1$ nonzero coordinates. Cauchy--Schwarz gives $\norm{x_k}_2^2\ge1/(k+1)$, and hence, for $0\le k<m$,
\[
 \Delta_k\ge\frac1{2(k+1)}-\frac1{2m}.
\]
As $m$ grows, this bound rules out a faster rate uniform in dimension. To establish sublinear convergence on a fixed feasible set, consider the triangle with supplied vertices
\begin{equation*}
 v_-\eqdef(-1,0),\qquad v_+\eqdef(1,0),\qquad w\eqdef(0,1/4),\qquad
 X\eqdef\operatorname{conv}\{v_-,v_+,w\},
\end{equation*}
and let $f(u,y)\eqdef\frac12(u^2+(y+1)^2)$. Its Hessian is the identity, so \Cref{ass:hull,ass:smooth,ass:strong} hold with $L=\mu=1$. The unique constrained minimizer is $x_\star=(0,0)$, with $f_\star=1/2$. It lies halfway between $v_-$ and $v_+$ and is not one of the supplied vertices. This is its unique convex representation, so $V_\star=1$.

\begin{theorem}[A sublinear trajectory]\label{thm:slow}
Starting at $x_0=w$, run the adaptive \algname{PVD} update \eqref{eq:beta}--\eqref{eq:update} with the exact smoothness constant $L=1$. For either choice in the initial tie,
\begin{equation}\label{eq:slow-limit}
 \lim_{k\to\infty}k\Delta_k=\frac12.
\end{equation}
In particular, no constants $C>0$ and $q\in(0,1)$ satisfy $\Delta_k\le Cq^k$ for all sufficiently large $k$.
\end{theorem}
\begin{proof}
\emph{Exact segment minimization.}
For this quadratic, $f(z)-f(x)=Q_x(z)$ with $L=1$. Theorem~\ref{thm:equivalence} therefore says that the adaptive rule chooses the best objective value on the union of the three vertex segments. For a vertex $v$, write $d=v-x$ and $a=-\ip{\nabla f(x)}d$. The exact segment model is
\begin{equation*}
 f(x+\beta d)-f(x)=-a\beta+\frac12\norm{d}_2^2\beta^2.
\end{equation*}
When $0<a<\norm{d}_2^2$, its minimizing fraction is $a/\norm{d}_2^2$ and its decrease is $a^2/(2\norm{d}_2^2)$. When $a\le0$, its best decrease is zero.

\emph{The first two updates.}
At $x_0=w$, the two bottom vertices tie. Choosing $v_+$ gives fractions $\beta_0=5/17$ and $\beta_1=10/29$, hence
\begin{equation}\label{eq:slow-start}
 x_1\finalrel{\eqref{eq:beta},\eqref{eq:update}}{=} \left(\frac5{17},\frac3{17}\right),\qquad
 x_2\finalrel{\eqref{eq:beta},\eqref{eq:update}}{=} \left(-\frac{75}{493},\frac{57}{493}\right).
\end{equation}
The direction toward $w$ has zero linear decrease at $x_1$, and $v_-$ gives the unique best segment decrease there. Choosing $v_-$ initially reflects all horizontal coordinates. It therefore suffices to analyze the first choice.

\emph{Selecting the opposite bottom vertex.}
Write $x_k=(u_k,y_k)$ and $r_k\eqdef|u_k|$. We will prove that, for every $k\ge2$, the iterate satisfies
\begin{equation}\label{eq:slow-invariant}
 0<y_k\le\frac18,\qquad y_k\le r_k\le2y_k.
\end{equation}
It holds at $x_2$ by \eqref{eq:slow-start}. Assume these bounds hold and consider a point $x=(sr,y)$ satisfying these bounds, let $s\in\{-1,1\}$ and $A\eqdef r^2+y^2+y$. The top vertex cannot improve the objective, since
\[
 a_w=r^2+y^2+\frac34y-\frac14
 \finalrel{\eqref{eq:slow-invariant}}{\le} 5y^2+\frac34y-\frac14
 \finalrel{\eqref{eq:slow-invariant}}{\le} -\frac5{64}<0.
\]
The opposite bottom vertex $(-s,0)$ has $a_{\rm opp}=A+r$ and squared distance $(1+r)^2+y^2$. Its minimizing fraction lies strictly between zero and one, since the squared distance minus $a_{\rm opp}$ is $1+r-y>0$. The same-sign vertex has $a_{\rm same}=A-r$ and squared distance $(1-r)^2+y^2$. If $A-r\le0$, it gives no decrease. Otherwise its minimizing fraction is also below one, because $1-r-y>0$, and the comparison of the two positive decreases follows from
\[
 (A+r)^2\bigl((1-r)^2+y^2\bigr)-(A-r)^2\bigl((1+r)^2+y^2\bigr)=4ry(1-r^2-y^2)>0.
\]
Thus the opposite bottom vertex is selected uniquely.

\emph{Preserving the bounds.}
Substituting its minimizing fraction into the update gives
\begin{equation*}
 r_{k+1}=
 \frac{y_k(1+r_k+y_k)}{(1+r_k)^2+y_k^2},\qquad
 y_{k+1}=
 \frac{y_k(1+r_k-y_k)}{(1+r_k)^2+y_k^2}.
\end{equation*}
The horizontal coordinate changes sign, while $0<y_{k+1}<y_k$. Also,
\begin{equation}\label{eq:slow-ratio}
 \frac{r_{k+1}}{y_{k+1}}=
 1+\frac{2y_k}{1+r_k-y_k}
 \finalrel{\eqref{eq:slow-invariant}}{\le} 1+2y_k\finalrel{\eqref{eq:slow-invariant}}{\le} \frac54.
\end{equation}
Since this ratio is also larger than one and $y_{k+1}<y_k$, the bounds in \eqref{eq:slow-invariant} hold at the next iterate. Induction proves both the bounds and the unique selection of the opposite bottom vertex for all $k\ge2$.

\emph{The asymptotic rate.}
To determine how quickly the height decreases, set $J_k\eqdef 1/y_{k+1}-1/y_k$. Rearrangement gives
\begin{equation}\label{eq:slow-increment}
 J_k=
 \frac{r_k^2+y_k^2+y_k+r_k}{y_k(1+r_k-y_k)}.
\end{equation}
The numerator after division by $y_k$ lies between $2$ and $29/8$. The denominator $1+r_k-y_k$ lies between $1$ and $9/8$, by \eqref{eq:slow-invariant}. Hence $16/9\le J_k\le29/8$. Summing the weaker bounds $1\le J_k\le4$ gives, for $k\ge2$,
\begin{equation*}
 \frac{493}{57}+(k-2)\finalrel{\substack{\eqref{eq:slow-start},\eqref{eq:slow-increment}\\\eqref{eq:slow-invariant}}}{\le} \frac1{y_k}
 \finalrel{\substack{\eqref{eq:slow-start},\eqref{eq:slow-increment}\\\eqref{eq:slow-invariant}}}{\le} \frac{493}{57}+4(k-2).
\end{equation*}
Thus $y_k\to0$, while \eqref{eq:slow-ratio} implies $r_k/y_k\to1$. Formula~\eqref{eq:slow-increment} now gives $J_k\to2$. Since the average of a convergent sequence has the same limit, the identity $1/y_k=1/y_2+\sum_{j=2}^{k-1}J_j$ gives $1/(ky_k)\to2$, or $ky_k\to1/2$. Finally,
\[
 \frac{\Delta_k}{y_k}=1+\frac{r_k^2+y_k^2}{2y_k}\finalrel{\eqref{eq:slow-invariant}}{\longrightarrow}1.
\]
This proves \eqref{eq:slow-limit}. A bound $\Delta_k\le Cq^k$ would instead imply $k\Delta_k\to0$, a contradiction.
\end{proof}

Ordinary \algname{FW} with exact line search follows the same trajectory: it selects the opposite bottom vertex and minimizes the same quadratic along that segment. The weight on the top vertex is $4y_k$, so it decays at order $1/k$.

This example shows that the adaptive rule can converge only sublinearly. On the same triangle, however, choosing radius $2$ at $w$ moves to a bottom vertex, and then choosing radius $1$ reaches $x_\star$. This two-update path increases the objective on its first step. To show that changing the radius cannot always restore linear convergence, Subsection~\ref{app:all-radii} gives a different example for which every radius policy fails to converge linearly, even when objective increases are permitted.

\Needspace{7\baselineskip}

\subsection{Arbitrary radius rules}\label{app:all-radii}
Changing the radius does not always restore linear convergence. We construct a fixed tetrahedron and a strongly convex quadratic for which no radius policy achieves a linear objective rate when each update selects a single projected endpoint minimizing the linear model, as in Algorithm~\ref{alg:projected-vertices}. The result allows arbitrary choices among tied endpoints and permits objective increases. It applies in particular to the individual-coefficient rule \eqref{eq:individual-radius}, which uses the same endpoint-selection requirement.

\begin{theorem}[An obstruction for all radii]\label{thm:all-radii}
For the Euclidean norm, there exist four affinely independent supplied points in $\R^3$, a globally smooth strongly convex quadratic with an unsupplied constrained minimizer, and an initial point chosen from the supplied points such that no sequence of radii $t_k\ge0$ and minimizing endpoint choices in \eqref{eq:select} admits $\Delta_k\le Cq^k$ for all sufficiently large $k$, for any $C>0$ and $q\in(0,1)$. Every trajectory converging to the minimizer has infinite total path length:
\begin{equation}\label{eq:infinite-length}
 \sum_{k=0}^{\infty}\norm{x_{k+1}-x_k}_2=\infty.
\end{equation}
The conclusion holds even if each radius is chosen using all previous iterates and the exact minimizer, and the updates may increase the objective.
\end{theorem}

\begin{proof}
\emph{The construction.}
Supply the four points
\begin{equation}\label{eq:tetra-vertices}
 v_-\eqdef(-1,0,0),\qquad v_+\eqdef(1,0,0),\qquad
 w_+\eqdef(1,2,0),\qquad w_-\eqdef(-1,0,2),
\end{equation}
and set $X\eqdef\operatorname{conv}\{v_-,v_+,w_+,w_-\}$ and $x_0\eqdef w_+$. The three difference vectors from $v_-$ have determinant $8$, so the points are affinely independent. For $x=(u,y,z)$ define
\begin{equation}\label{eq:tetra-objective}
 f(x)\eqdef\frac12x^\top \mathbf{H}x+\frac12(y+z),\qquad
 \mathbf{H}\eqdef\begin{pmatrix}1&-2&2\\-2&10&0\\2&0&10\end{pmatrix}.
\end{equation}
The leading principal minors of $\mathbf{H}$ are $1,6,20$, so $\mathbf{H}$ is positive definite. Its eigenvalues are $10$ and $(11\pm\sqrt{113})/2$. Thus \Cref{ass:hull,ass:smooth,ass:strong} hold with $L=(11+\sqrt{113})/2$ and $\mu=(11-\sqrt{113})/2>0$. Define the nonnegative height $h(u,y,z)\eqdef y+z$. Every point $x\in X$ has $y,z\ge0$, so
\begin{equation}\label{eq:tetra-growth}
 f(x)\finalrel{\eqref{eq:tetra-objective}}{\ge} \frac\mu2\norm{x}_2^2.
\end{equation}
It follows that $x_\star=0$ is the unique minimizer and $f_\star=0$. It lies in the relative interior of the exposed edge
\begin{equation}\label{eq:tetra-face}
 F\eqdef\{x\in X:h(x)=0\}\finalrel{\eqref{eq:tetra-vertices}}{=} [v_-,v_+].
\end{equation}

\emph{Positive-radius updates leave the optimal edge at its vertices.}
We first determine the update from either vertex of $F$. At $v_+$, the gradient is $(1,-3/2,5/2)$ by \eqref{eq:tetra-objective}. Let $s\eqdef\min\{1,t/2\}$, and let $p_a(t)$ denote the projection of the supplied point $a$ into the ball centered at the current iterate. The displacements from $v_+$ to $v_-$ and $w_+$ both have length $2$. Their projected linear decreases are
\begin{equation*}
 -\ip{\nabla f(v_+)}{p_{v_-}(t)-v_+}
 \finalrel{\eqref{eq:tetra-objective},\eqref{eq:project}}{=} 2s,\qquad
 -\ip{\nabla f(v_+)}{p_{w_+}(t)-v_+}
 \finalrel{\eqref{eq:tetra-objective},\eqref{eq:project}}{=} 3s.
\end{equation*}
The current vertex gives decrease zero. The remaining point $w_-$ gives decrease $-3\min\{1,t/\sqrt8\}$. Thus every $t>0$ uniquely selects $p_{w_+}(t)$, which has positive height. At $v_-$ the gradient is $(-1,5/2,-3/2)$: the decreases toward $v_+$ and $w_-$ are $2s$ and $3s$, and the other two candidates have nonpositive decrease. Therefore every positive radius uniquely selects the endpoint toward $w_-$ and leaves $F$. At radius zero the iterate stays fixed.

\emph{The iterates cannot reach the interior of the optimal edge.}
Write the endpoint update as $x_{k+1}=(1-\alpha_k)x_k+\alpha_k v_{i_k}$, where $\alpha_k\in[0,1]$ and $v_{i_k}$ is one of the four supplied points in \eqref{eq:tetra-vertices}. Linearity and nonnegativity of $h$ give
\begin{equation*}
 h(x_{k+1})= (1-\alpha_k)h(x_k)+\alpha_k h(v_{i_k})
 \finalrel{\eqref{eq:tetra-vertices}}{\ge}(1-\alpha_k)h(x_k).
\end{equation*}
If $h(x_k)>0$, equality $h(x_{k+1})=0$ requires $\alpha_k=1$ and $v_{i_k}\in\{v_-,v_+\}$. Hence a trajectory can enter $F$ only at one of these vertices. From either vertex, the next positive-radius update leaves $F$, as just proved. Starting at $w_+$, induction therefore gives, for every $k\ge0$,
\begin{equation}\label{eq:tetra-face-invariant}
 x_k\in F\quad\Longrightarrow \quad x_k\in\{v_-,v_+\}.
\end{equation}
In particular, no finite iterate equals the minimizer.

\emph{Convergence requires infinite path length.}
Suppose, for a contradiction, that $x_k\to0$ and $\sum_k\norm{x_{k+1}-x_k}_2<\infty$. All supplied points have norm at least one. For all sufficiently large $k$, $\norm{x_k}_2<1/2$, so every $\norm{v_i-x_k}_2\ge1/2$. Equations~\eqref{eq:tetra-face} and \eqref{eq:tetra-face-invariant} also imply $h(x_k)>0$ for these iterates. The step length then gives
\begin{equation*}
 \alpha_k=
 \frac{\norm{x_{k+1}-x_k}_2}{\norm{v_{i_k}-x_k}_2}
 \le2\norm{x_{k+1}-x_k}_2.
\end{equation*}
Consequently $\sum_k\alpha_k<\infty$. Choose $K$ large enough that $\alpha_k\le1/2$ for all $k\ge K$. Iterating the height bound and using $\log(1-a)\ge-2a$ for $a\in[0,1/2]$ yields, for every $k\ge K$,
\begin{equation*}
 h(x_k)\ge h(x_K)\prod_{j=K}^{k-1}(1-\alpha_j)
 \ge h(x_K)\exp\left(-2\sum_{j=K}^{\infty}\alpha_j\right)>0.
\end{equation*}
The last expression is a fixed positive constant, contradicting $h(x_k)\to0$. Thus every convergent trajectory has the infinite length asserted in \eqref{eq:infinite-length}.

\emph{Excluding a linear objective rate.}
Suppose that $\Delta_k\le Cq^k$ for all sufficiently large $k$, with $C>0$ and $q\in(0,1)$. By \eqref{eq:tetra-growth},
\begin{equation*}
 \norm{x_k}_2\finalrel{\eqref{eq:tetra-growth}}{\le} \sqrt{\frac{2\Delta_k}{\mu}}
 \le\sqrt{\frac{2C}{\mu}}\,q^{k/2}.
\end{equation*}
Hence $x_k\to0$ and $\sum_k\norm{x_k}_2<\infty$. The triangle inequality gives $\sum_k\norm{x_{k+1}-x_k}_2<\infty$, contradicting the preceding argument. This rules out the claimed linear rate.
\end{proof}

On this instance, Theorem~\ref{thm:rates} guarantees convergence of the adaptive rule, while Theorem~\ref{thm:all-radii} rules out a linear rate.

\paragraph{Convex combinations of tied endpoints.}
Allowing a convex combination of tied minimizing endpoints makes it possible to solve this instance in two updates.

Starting at $w_+$, radius $3/2$ uniquely selects $\widehat x=(1,1/2,0)$. The projected linear decreases toward $v_+$, $v_-$, and $w_-$ are $111/4$, $93/(4\sqrt2)$, and $39/(2\sqrt3)$, respectively, while the current point gives zero.

At $\widehat x$, the gradient is $(0,7/2,5/2)$. Radius $4$ contains every supplied point because the tetrahedron has diameter $\sqrt{12}<4$. Both $v_-$ and $v_+$ therefore minimize the linear model. Their midpoint is $x_\star=0$, so choosing this convex combination solves the problem. Selecting a single minimizing endpoint returns either $v_-$ or $v_+$. This explains why Theorem~\ref{thm:all-radii} requires endpoint selection.

\section{Compact generating sets}\label{app:compact}
We now extend \algname{PVD} from a finite list of supplied points to a compact generating set $V\subset\R^d$, with feasible region $X=\operatorname{conv}(V)$. The set $V$ may be infinite, and its points need not be extreme points of $X$. This allows feasible regions beyond polytopes while preserving the construction of projected candidates.

For a finite list, the update is computed by scanning the candidates. For a general compact set, we assume access to an oracle that solves the corresponding minimization problem exactly. Under this assumption, we extend the geometric inclusions, the equivalence between radius selection and segment-model minimization, and the convex and representation-based convergence bounds. The analysis applies to any fixed norm on $\R^d$.

\subsection{Formulation and oracle access}\label{app:compact-setup}
We now allow the supplied points to form a compact set $V$, rather than the finite list in \Cref{ass:hull}.
\begin{assumption}[Compact generators]\label{ass:compact}
Let $V\subset\R^d$ be nonempty and compact, and set $X\eqdef\operatorname{conv}(V)$. Fix a norm on $\R^d$ and an initial point $x_0\in X$. Assume that $D\eqdef\max_{u,v\in V}\norm{u-v}>0$ and that $f$ is differentiable on a neighborhood of $X$ and convex on $X$.
\end{assumption}
We first verify that the feasible set $X=\operatorname{conv}(V)$ is compact, so that $f$ attains a minimum. Every point of $X$ can be represented by at most $d+1$ points of $V$. Indeed, if a convex combination uses more points, affine dependence allows us to change its weights without changing the represented point until one weight becomes zero. Repeating this reduction leaves at most $d+1$ points. Hence $X$ is the image of the compact set $V^{d+1}\times\mathcal S_{d+1}$ under the continuous map $(v_1,\ldots,v_{d+1},\lambda)\mapsto\sum_j\lambda_jv_j$, and is therefore compact. Its diameter is $D$: distances between convex combinations are at most $D$, and $V\subseteq X$. We may thus choose a minimizer $x_\star\in X$ and write $f_\star=f(x_\star)$ and $\Delta_k=f(x_k)-f_\star$.

\paragraph{Projected generators.}
At $x\in X$, write $g\eqdef\nabla f(x)$, and for $v\in V$ and $t\ge0$ define
\begin{equation}\label{eq:compact-projection}
 d_x(v)\eqdef\norm{v-x},\quad
 p_v(t)\eqdef x+\min\{1,t/d_x(v)\}(v-x),\quad
 \mathcal P_V(x,t)\eqdef\operatorname{conv}\{p_v(t):v\in V\}.
\end{equation}
Set $p_v(t)=x$ when $v=x$. Each $p_v(t)$ lies on the segment from $x$ to $v$, at distance at most $t$ from $x$. For a prescribed radius, the update selects a projected generator minimizing the linear model:
\begin{equation}\label{eq:compact-endpoint}
 v_t\in\argmin_{v\in V}\ip g{p_v(t)-x},\qquad x^+\eqdef p_{v_t}(t).
\end{equation}
\paragraph{Adaptive updates.}
With a common coefficient $L>0$, the adaptive rule minimizes the bound on the objective change over all segments from $x$ to generators in $V$. Define
\begin{equation}\label{eq:compact-model}
 \mathcal S_V(x)\eqdef\{x+\beta(v-x):v\in V,\ 0\le\beta\le1\},\qquad
 Q_x(z)\eqdef\ip g{z-x}+\frac L2\norm{z-x}^2.
\end{equation}
At iteration $k$, choose a minimizing pair and update by
\begin{equation}\label{eq:compact-update}
 (v_k,\beta_k)\in\argmin_{v\in V,\,0\le\beta\le1}Q_{x_k}(x_k+\beta(v-x_k)),\qquad
 x_{k+1}\eqdef x_k+\beta_k(v_k-x_k).
\end{equation}
Starting from $x_0$, repeat \eqref{eq:compact-update} for $k=0,\ldots,K-1$ and return $x_K$. Any minimizing pair may be selected.

\paragraph{Oracle access and attainment.}
To implement the adaptive rule, we assume gradient access and an oracle returning an exact minimizing pair in \eqref{eq:compact-update}. The fixed-radius rule requires an oracle solving \eqref{eq:compact-endpoint}. These are the optimization problems that replace the finite candidate scan. Their cost depends on how $V$ is represented, so we count updates and exact oracle calls. An ordinary linear-minimization oracle over $V$ does not by itself provide either operation.

Compactness ensures that the requested minima exist. For fixed $x$, the map $(v,t)\mapsto p_v(t)$ is continuous. At $v=x$ and $t=0$, continuity follows from $\norm{p_v(t)-x}\le\min\{\norm{v-x},t\}$. Thus the linear model attains its minimum over the projected generators. Likewise, the continuous map $(v,\beta)\mapsto x+\beta(v-x)$ sends the compact set $V\times[0,1]$ to $\mathcal S_V(x)$, on which the continuous model $Q_x$ attains its minimum.

\subsection{Geometry and radius selection}\label{app:compact-geometry}
The projected hull for a compact generating set has the same geometric inclusions as in the finite case. Moreover, maximizing the radius criterion is equivalent to minimizing the bound on the objective change over the generator segments. To state both results, let $R_x\eqdef\max_{v\in V}d_x(v)$ and define
\begin{equation}\label{eq:compact-certificate}
 \Psi_x^V(t)\eqdef\max_{v\in V}\ip g{x-p_v(t)}-\frac L2t^2.
\end{equation}
\begin{theorem}[Geometry and radius equivalence]\label{thm:compact-equivalence}
Under \Cref{ass:compact}, for every $x\in X$, $t>0$, and $\gamma\in[0,1]$ satisfying $\gamma R_x\le t$,
\begin{equation}\label{eq:compact-nesting}
 x\in\mathcal P_V(x,t),\qquad
 x+\gamma(X-x)\subseteq\mathcal P_V(x,t)\subseteq X\cap B(x,t).
\end{equation}
For every $L>0$, the radius criterion $\Psi_x^V$ attains a maximum on $[0,\infty)$, with
\begin{equation}\label{eq:compact-equivalence}
 \max_{t\ge0}\Psi_x^V(t)=-\min_{z\in\mathcal S_V(x)}Q_x(z).
\end{equation}
If $t_\star$ maximizes $\Psi_x^V$ and $y$ is any projected generator selected by \eqref{eq:compact-endpoint} at that radius, then $y$ minimizes $Q_x$ over $\mathcal S_V(x)$ and $\norm{y-x}=t_\star$. Conversely, every minimizer $z$ of the segment model is selected by \eqref{eq:compact-endpoint} at the maximizing radius $t=\norm{z-x}$.
\end{theorem}
\begin{proof}
\emph{The geometric inclusions.}
Every $p_v(t)$ belongs to $[x,v]\cap B(x,t)$. Since $X\cap B(x,t)$ is convex, this proves $\mathcal P_V(x,t)\subseteq X\cap B(x,t)$. To show that $x$ also belongs to the projected hull, choose a finite representation $x=\sum_{j=1}^r\lambda_jv_j$. For $t>0$, write $p_{v_j}(t)=x+\alpha_j(v_j-x)$, where $\alpha_j=\min\{1,t/d_x(v_j)\}>0$, with value one at zero distance. Set $Z=\sum_j\lambda_j/\alpha_j$ and $w_j=\lambda_j/(Z\alpha_j)$. These are convex weights, and
\[
 \sum_jw_jp_{v_j}(t)\finalrel{\eqref{eq:compact-projection}}{=} x+Z^{-1}\sum_j\lambda_j(v_j-x)=x.
\]
We can now compare the projected hull with the contracted feasible set. For any $v\in V$, let $\alpha_v=\min\{1,t/d_x(v)\}$ with the same convention. The radius condition implies $\gamma\le\alpha_v$, so
\[
 x+\gamma(v-x)\finalrel{\eqref{eq:compact-projection}}{=}
 (1-\gamma/\alpha_v)x+(\gamma/\alpha_v)p_v(t)\in\mathcal P_V(x,t).
\]
Taking convex hulls over $v\in V$ proves the remaining inclusion in \eqref{eq:compact-nesting}.

\emph{Equality of the optimal values.}
Let $m_x=\min_{z\in\mathcal S_V(x)}Q_x(z)\le0$, which is attained by compactness. Since each projected generator belongs to $\mathcal S_V(x)$ and has displacement at most $t$,
\begin{equation}\label{eq:compact-upper}
 \Psi_x^V(t)\finalrel{\substack{\eqref{eq:compact-certificate},\eqref{eq:compact-model}\\\eqref{eq:compact-projection}}}{\le}
 \max_{v\in V}\{-Q_x(p_v(t))\}\le-m_x.
\end{equation}
Choose any minimizer $z=x+\beta(v-x)$ of the segment model. At radius $t_z=\norm{z-x}$, the projection of $v$ is exactly $z$. Hence
\[
 \Psi_x^V(t_z)\finalrel{\eqref{eq:compact-certificate}}{\ge}
 \ip g{x-z}-Lt_z^2/2\finalrel{\eqref{eq:compact-model}}{=} -Q_x(z)=-m_x.
\]
Together with \eqref{eq:compact-upper}, this proves \eqref{eq:compact-equivalence} and shows that $t_z$ attains the maximum. Equality also shows that $z$ minimizes the linear model among the projected generators at radius $t_z$, proving the converse statement.

\emph{From an optimal radius to a segment-model minimizer.}
Let $t_\star$ maximize $\Psi_x^V$, and let $y$ be any minimizing projected generator at that radius. Since $y\in\mathcal S_V(x)$ and $\norm{y-x}\le t_\star$,
\[
 m_x\le Q_x(y)\finalrel{\eqref{eq:compact-model},\eqref{eq:compact-projection}}{\le}
 \ip g{y-x}+Lt_\star^2/2
 \finalrel{\eqref{eq:compact-endpoint},\eqref{eq:compact-equivalence}}{=} m_x.
\]
Equality throughout yields $Q_x(y)=m_x$ and, because $L>0$, $\norm{y-x}=t_\star$. Thus every choice among tied minimizing projected generators gives a segment-model minimizer with the stated step length.
\end{proof}

\subsection{Convergence guarantees}\label{app:compact-rates}
The adaptive update \eqref{eq:compact-update} satisfies the convex and representation-based bounds below, including linear convergence when the minimizer belongs to $V$. We assume a quadratic upper bound along each generator segment and extend the representation variance to the compact set $V$.
\begin{assumption}[Smoothness along generator segments]\label{ass:compact-smooth}
A known $L>0$ satisfies, for every $x\in X$, $v\in V$, and $\beta\in[0,1]$,
\begin{equation}\label{eq:compact-smooth}
 f(x+\beta(v-x))\le f(x)+\beta\ip{\nabla f(x)}{v-x}+\frac{L\beta^2}{2}\norm{v-x}^2.
\end{equation}
\end{assumption}
Global $L$-smoothness on $X$ implies this assumption.

\paragraph{Representation variance.}
For a fixed minimizer $x_\star$, define the smallest average squared distance over its convex representations by
\begin{equation}\label{eq:compact-variance}
 \mathcal V_\star\eqdef\min\left\{\sum_{j=1}^r\lambda_j\norm{v_j-x_\star}^2:
 r\in\mathbb N,\ v_j\in V,\ \lambda_j\ge0,\ \sum_j\lambda_j=1,\ \sum_j\lambda_jv_j=x_\star\right\}.
\end{equation}
The minimum in \eqref{eq:compact-variance} is attained by a representation using at most $d+2$ generators. To see this, the lifted set $\{(v,\norm{v-x_\star}^2):v\in V\}$ is compact in $\R^{d+1}$. The argument in Subsection~\ref{app:compact-setup}, applied in dimension $d+1$, shows that its convex hull is compact and that each point in this hull uses at most $d+2$ generators. Among points whose first $d$ coordinates equal $x_\star$, the last coordinate therefore attains a minimum. This coordinate is the variance in \eqref{eq:compact-variance}.

As in the finite case, $0\le\mathcal V_\star\le D^2$ by \eqref{eq:variance-diameter}, with the sharper bound $D^2/2$ in an inner-product norm by \eqref{eq:pairvariance}. The variance is zero exactly when $x_\star\in V$, since every generator with positive weight in a zero-variance representation must equal $x_\star$.

\begin{theorem}[Compact-generator rates]\label{thm:compact-rates}
Under \Cref{ass:compact,ass:compact-smooth}, every trajectory of \eqref{eq:compact-update} is feasible, has nonincreasing objective, and satisfies, for every $k\ge1$,
\begin{equation}\label{eq:compact-baseline}
 \Delta_k\le\frac{2LD^2}{k+2}.
\end{equation}
For any fixed minimizer and every $k\ge1$, the bound using its representation variance is
\begin{equation}\label{eq:compact-diameter-free}
 \Delta_k\le\frac{2\rho L(R_0^2+\mathcal V_\star)}{k+2},
\end{equation}
where $R_0$ is defined by \eqref{eq:level-radius} and $\rho$ satisfies \eqref{eq:norm-average}.
If \Cref{ass:strong} also holds on $X$ with $0<\mu\le L$ and $\kappa=L/\mu$, fix $\rho$ satisfying \eqref{eq:norm-average}. Then, for every $k\ge0$,
\begin{equation}\label{eq:compact-rate}
 \Delta_k\le\frac{2\rho L\mathcal V_\star}{k+2\rho\kappa}
 +\Delta_0\left(\frac{2\rho\kappa}{k+2\rho\kappa}\right)^2.
\end{equation}
If $x_\star\in V$, then $\Delta_k\le(1-\mu/L)^k\Delta_0$. For $\mu=L$, this means optimality after at most one update. For finite $V$, these constants agree exactly with the main-text bounds in the same norm. Setting $\rho=1$ recovers the Euclidean specialization.
\end{theorem}
\begin{proof}
\emph{Feasibility and the model comparison.}
Each step is on a feasible generator segment. Smoothness at the selected segment and exact model minimization give, for every $v\in V$ and $\beta\in[0,1]$,
\begin{equation}\label{eq:compact-master}
 f(x^+)\finalrel{\eqref{eq:compact-smooth},\eqref{eq:compact-update}}{\le}
 f(x)+\beta\ip g{v-x}+\frac{L\beta^2}{2}\norm{v-x}^2.
\end{equation}
Taking $\beta=0$ gives objective nonincrease.

\emph{The diameter bound.}
A linear functional attains its minimum on compact $V$, with the same value as on $X$. Choose such a generator $v$. Convexity gives $\ip g{x-v}\ge f(x)-f_\star$ and the diameter bound gives $\norm{v-x}\le D$. Thus
\begin{equation*}
 \Delta_{k+1}\finalrel{\eqref{eq:compact-master}}{\le}
 (1-\beta)\Delta_k+\frac{LD^2}{2}\beta^2\qquad(0\le\beta\le1).
\end{equation*}
This is the recurrence \eqref{eq:fwrec}. Using $\beta=2/(k+2)$ and the induction in Subsection~\ref{app:diameter-free-proof} proves \eqref{eq:compact-baseline}.

\emph{The bound using representation variance.}
Average \eqref{eq:compact-master} over a representation attaining \eqref{eq:compact-variance}. Its weighted mean is $x_\star$, so convexity bounds the averaged linear term by $-\Delta_k$. The averaging inequality \eqref{eq:norm-average} bounds the averaged squared distances by $\rho(\norm{x_k-x_\star}^2+\mathcal V_\star)$. Since the objective is nonincreasing, $\norm{x_k-x_\star}\le R_0$. Thus
\[
 \Delta_{k+1}\finalrel{\substack{\eqref{eq:compact-master},\eqref{eq:compact-variance}\\\eqref{eq:norm-average},\eqref{eq:level-radius}}}{\le}(1-\beta)\Delta_k+\frac{\rho L\beta^2}{2}(R_0^2+\mathcal V_\star).
\]
This is \eqref{eq:diameter-free-rec} with $V_\star$ replaced by $\mathcal V_\star$, so the same induction proves \eqref{eq:compact-diameter-free}.

\emph{Strong convexity.}
For the same representation, strong convexity strengthens the bound on the averaged linear term to $-\Delta_k-(\mu/2)\norm{x_k-x_\star}^2$. Together with the squared-distance bound above, this gives, for $0\le\beta\le\mu/(\rho L)$,
\[
 \Delta_{k+1}\finalrel{\substack{\eqref{eq:compact-master},\eqref{eq:compact-variance}\\\eqref{eq:norm-average},\eqref{eq:strong}}}{\le}(1-\beta)\Delta_k+\frac{\beta(\rho L\beta-\mu)}2\norm{x_k-x_\star}^2+\frac{\rho L\beta^2}{2}\mathcal V_\star
 \le(1-\beta)\Delta_k+\frac{\rho L\beta^2}{2}\mathcal V_\star.
\]
The coefficient of $\norm{x_k-x_\star}^2$ is nonpositive in this range. The recurrence argument following \eqref{eq:super} therefore proves \eqref{eq:compact-rate}.

\emph{A minimizer in the generating set.}
If $x_\star\in V$, compare directly with the segment to $x_\star$ in \eqref{eq:compact-master}. Strong convexity gives
\[
\Delta_{k+1}\finalrel{\eqref{eq:compact-master},\eqref{eq:strong}}{\le}(1-\beta)\Delta_k+\frac{\beta(L\beta-\mu)}2\norm{x_k-x_\star}^2.
\]
Choosing $\beta=\mu/L$ gives $\Delta_{k+1}\le(1-\mu/L)\Delta_k$. Iteration proves the linear bound, including attainment of the optimum after at most one update when $\mu=L$.
\end{proof}

\subsection{Individual smoothness constants}\label{app:compact-individual}
We now assign a separate smoothness coefficient to each generator. As in the finite case, the update maximizes the predicted decrease among projected generators that minimize the linear model at their radius. For compact $V$, continuity of the coefficient function ensures that this maximization attains a solution.
\begin{assumption}[Continuous generator coefficients]\label{ass:compact-coeff}
There is a known continuous function $\mathcal L:V\to(0,\infty)$ such that \eqref{eq:compact-smooth} holds with $L$ replaced by $\mathcal L(v)$ for every $x\in X$, $v\in V$, and $\beta\in[0,1]$.
\end{assumption}
To recover the finite-list rule, each distinct supplied point must have a single coefficient in $V$. If several indices represent the same point $v$, they give identical projected candidates and linear values. We therefore assign $\mathcal L(v)=\min_{i:v_i=v}L_i$, which gives the largest predicted decrease among those copies. This preserves the maximizing radii and possible updated points of \eqref{eq:individual-radius}.

At the current iterate $x$, let $H_x(v,t)$ be the linear decrease toward the projected generator and $I_x^V(t)$ the set of generators maximizing that decrease. The update is
\begin{equation}\label{eq:compact-individual}
 \begin{gathered}
 H_x(v,t)\eqdef\ip g{x-p_v(t)},\qquad I_x^V(t)\eqdef\argmax_{v\in V}H_x(v,t),\\
 (t_\star,v_\star)\in\argmax_{\substack{t\ge0\\v\in I_x^V(t)}}
 \left\{H_x(v,t)-\frac{\mathcal L(v)}2t^2\right\},\qquad x^+\eqdef p_{v_\star}(t_\star).
 \end{gathered}
\end{equation}
Implementing \eqref{eq:compact-individual} requires an exact oracle for its constrained maximization.

\begin{proposition}[Individual and weighted bounds]\label{prop:compact-individual}
Under \Cref{ass:compact,ass:compact-coeff}, the maximum in \eqref{eq:compact-individual} is attained. Its iterates satisfy \eqref{eq:compact-baseline} with $L=\overline L\eqdef\max_{v\in V}\mathcal L(v)$. Under \Cref{ass:strong} with $0<\mu\le\overline L$, they satisfy \eqref{eq:compact-rate} for any $\rho$ satisfying \eqref{eq:norm-average}, and, when $x_\star\in V$, the bound $\Delta_k\le(1-\mu/\overline L)^k\Delta_0$. Constant $\mathcal L(v)=L$ recovers precisely \eqref{eq:compact-update}, including its minimizing choices.

For the weighted extension, also assume \Cref{ass:strong} with $0<\mu\le\overline L$, and fix any finite solution representation $x_\star=\sum_{j=1}^r\lambda_jv_j$. Suppose constants $c_j\ge\mu$ satisfy the following condition for every $k\ge0$, $1\le j\le r$, and $0<t\le\norm{v_j-x_k}$:
\begin{equation*}
 \ell_x^V(t)\eqdef\min_{v\in I_x^V(t)}\mathcal L(v),\qquad
 \ell_{x_k}^V(t)\le c_j.
\end{equation*}
Set $C_\lambda=\sum_j\lambda_jc_j$, $V_\lambda=\sum_j\lambda_j\norm{v_j-x_\star}^2$, and $\kappa_\lambda=C_\lambda/\mu$. Then, for any $\rho$ satisfying \eqref{eq:norm-average}, the recurrence and bound \eqref{eq:sharp-rec}--\eqref{eq:sharp-rate} hold with these quantities. If $x_\star\in V$ and its coefficient bound is $c_\star$, the linear factor is $1-\mu/c_\star$. Choosing $c_j=\overline L$ and a minimum-variance representation recovers the common bounds exactly.
\end{proposition}
\begin{proof}
\emph{Existence of a maximizing pair.}
Restrict radii to $[0,R_x]$: for $t\ge R_x$, all projections and linear-maximizing generators are unchanged, and decreasing $t$ to $R_x$ cannot reduce the bound on the decrease. The function $H_x$ is continuous, as is $t\mapsto\max_{v\in V}H_x(v,t)$, by uniform continuity on the compact product. Thus the constraint $v\in I_x^V(t)$ defines a nonempty closed subset of $V\times[0,R_x]$. Continuity of $\mathcal L$ makes the bound continuous on this compact feasible set, so its maximum $\Gamma_x^V$ is attained. It also makes the minimum defining $\ell_x^V(t)$ attained.

\emph{Comparison with a common coefficient.}
For the selected projected generator, its displacement is at most the selected radius. The segment upper bound therefore gives $f(x^+)\le f(x)-\Gamma_x^V$. At each radius, every admissible generator has coefficient at most $\overline L$, so
\begin{equation*}
 \Gamma_x^V\finalrel{\eqref{eq:compact-individual}}{\ge}
 \max_{t\ge0}\Psi_x^{V,\overline L}(t)
 \finalrel{\eqref{eq:compact-equivalence}}{=} -\min_{z\in\mathcal S_V(x)}Q_x^{\overline L}(z).
\end{equation*}
The superscript $\overline L$ means that coefficient is used in \eqref{eq:compact-model} and \eqref{eq:compact-certificate}. Hence \eqref{eq:compact-master} holds with $L=\overline L$, and each recurrence in the proof of Theorem~\ref{thm:compact-rates} follows with this coefficient. If $\mathcal L$ is constant, the joint maximization is exactly the maximization of the decrease bound in Theorem~\ref{thm:compact-equivalence}.

\emph{The weighted comparison.}
Fix an iterate $x_k$ and a generator $v_j$ in the chosen representation. Write $a_j=\ip{\nabla f(x_k)}{x_k-v_j}$ and $d_j=\norm{v_j-x_k}$. For any $b\in(0,1]$ with $d_j>0$, compare at radius $t=bd_j$. At this radius, $p_{v_j}(t)=x_k+b(v_j-x_k)$, so the largest linear decrease is at least $ba_j$. Choosing the smallest coefficient among the linear maximizers gives
\begin{equation*}
 \Gamma_{x_k}^V\finalrel{\eqref{eq:compact-individual},\eqref{eq:compact-projection}}{\ge}
 ba_j-\frac{\ell_{x_k}^V(bd_j)}2b^2d_j^2
 \ge ba_j-\frac{c_j}2b^2d_j^2.
\end{equation*}
If $b=0$ or $d_j=0$, the same comparison follows from the radius-zero candidate. Combining this with descent gives each individual model comparison used in \eqref{eq:sharp-master}. Average those comparisons with weights $w_j=\lambda_jc_j/C_\lambda$ and fractions $b_j=\beta C_\lambda/c_j$, where $0\le\beta\le\mu/(\rho C_\lambda)$. The weights sum to one. Moreover, $c_j\ge\mu$ and $\rho\ge1$ ensure $0\le b_j\le1$. The calculation \eqref{eq:sharp-average}--\eqref{eq:sharp-cancel} uses only this finite representation, \eqref{eq:norm-average}, and strong convexity, so it proves \eqref{eq:sharp-rec} here. Applying the same scalar recurrence argument gives \eqref{eq:sharp-rate}.

\emph{A minimizer in the generating set and recovery of the common bounds.}
If $x_\star\in V$, the direct comparison with its segment is \eqref{eq:sharp-single}, which gives the factor $1-\mu/c_\star$. Finally, choose a representation attaining \eqref{eq:compact-variance} and set every $c_j=\overline L$. Then $C_\lambda=\overline L$ and $V_\lambda=\mathcal V_\star$, so the weighted bounds reduce to the common-coefficient bounds.
\end{proof}

Continuity of $\mathcal L$ ensures that the update in \eqref{eq:compact-individual} is attained. The effective bounds $c_j$ require no continuity assumption, since they are assigned only to the finitely many generators in the chosen representation.

\subsection{Choice of generators}
The generating set determines the candidate updates, even when the feasible region is unchanged. Adding points to $V$ while preserving $\operatorname{conv}(V)=X$ introduces additional generator segments and may change the selected update. Thus different generating sets for the same $X$ can produce different trajectories.

Taking $V=X$ illustrates this dependence. Every point in $X\cap B(x,t)$ is then a generator and projects to itself, so $\mathcal P_V(x,t)=X\cap B(x,t)$. The fixed-radius update therefore coincides with exact constrained \algname{BGD}. Computing this update requires minimizing the linear model over the full intersection $X\cap B(x,t)$.

The earlier separation results and counterexamples apply to their specified generating sets. Adding generators creates new candidate updates, so those trajectories and lower bounds need not persist. When applying the compact-set extension, both the feasible region $X$ and the generating set $V$ must therefore be specified.

\clearpage
\section{Notation}\label{app:notation}

\renewcommand{\arraystretch}{1.18}
\begin{longtable}{@{}p{.25\linewidth}p{.71\linewidth}@{}}
\toprule
\textbf{Symbol} & \textbf{Meaning and where to find it}\\
\midrule
\endfirsthead
\multicolumn{2}{@{}l}{\textit{Notation at a glance (continued)}}\\[3pt]
\toprule
\textbf{Symbol} & \textbf{Meaning and where to find it}\\
\midrule
\endhead
\midrule
\multicolumn{2}{r@{}}{\textit{Continued on the next page}}\\
\endfoot
\bottomrule
\endlastfoot
\multicolumn{2}{@{}l}{\textbf{Problem and iterates}}\\*[2pt]
$d,\ m$ & Ambient dimension and number of explicitly supplied points in the main paper.\\
$v_i,\ X$ & \leavevmode Supplied points and their convex hull. See \eqref{eq:problem}. The points need not be extreme.\\
$f,\ x_\star,\ f_\star$ & Convex objective, a constrained minimizer, and its value $f_\star=f(x_\star)$. Strong convexity makes $x_\star$ unique.\\
$x_k,\ x^+$ & Iterate after $k$ updates and the next point computed from a generic current point $x$.\\
$\norm{\cdot},\ \norm{\cdot}_2$ & Arbitrary chosen norm and explicit Euclidean specialization. Smoothness and ball radii use the chosen norm.\\
$\langle g,h\rangle$ & \leavevmode Inner product $g^\top h$ of two vectors. This notation does not require the chosen norm to be Euclidean.\\
$g,\ g_k$ & Derivatives $\nabla f(x)$ and $\nabla f(x_k)$ in coordinates.\\
$\Delta_k$ & \leavevmode Objective error $f(x_k)-f_\star$. Superscripts identify methods.\\
$D$ & Diameter of $X$, equal to $\max_{i,j}\norm{v_i-v_j}$ for a finite generating list.\\
$\mathbf{A},\ \mathcal S_m,\ F$ & Generator matrix $[v_1\ \cdots\ v_m]$, standard simplex, and objective $F(w)=f(\mathbf{A}w)$ in Appendix~\ref{app:simplex-coordinates}.\\
$w,\ w_\star$ & Convex-combination weights representing $x=\mathbf{A}w$ and $x_\star=\mathbf{A}w_\star$ in Appendix~\ref{app:simplex-coordinates}.\\
\addlinespace[5pt]
\multicolumn{2}{@{}l}{\textbf{The three geometric regions}}\\*[2pt]
$t,\ t_k,\ B(x,t)$ & Local radius, iteration radius, and closed ball centered at $x$ in the chosen norm. See \eqref{eq:local}.\\
$\gamma,\ \gamma_k$ & \leavevmode \algname{FW} contraction fraction. Algorithm~\ref{alg:projected-vertices} uses $\gamma_k=\min\{1,t_k/D\}$.\\
$\RFW(x,\gamma)$ & \algname{FW} contraction $x+\gamma(X-x)$.\\
$\RPVD(x,t)$ & \algname{PVD} hull, the convex hull of the projected supplied points. See \eqref{eq:select}.\\
$\RBrox(x,t)$ & Exact \algname{BGD} region $X\cap B(x,t)$. See \eqref{eq:local}.\\
$S_k$ & Algorithm~\ref{alg:projected-vertices} candidates: a finite endpoint set for \algname{FW}/\algname{PVD}, the full local region for \algname{BGD}.\\
$d_i,\ \alpha_i(t),\ p_i(t)$ & Distance $\norm{v_i-x}$, radial fraction $\min\{1,t/d_i\}$, and projected point $x+\alpha_i(t)(v_i-x)$, with the zero-distance convention in \eqref{eq:project}.\\
$y_t$ & \leavevmode A selected projected endpoint minimizing the linear model at radius $t$. See \eqref{eq:select}.\\
\addlinespace[5pt]
\multicolumn{2}{@{}l}{\textbf{Model minimization and radius selection}}\\*[2pt]
$L,\ L_i,\ \mu$ & \leavevmode Smoothness constant, smoothness constant along segments toward $v_i$, and strong convexity constant. See \Cref{ass:smooth,ass:vertex-smooth,ass:strong}.\\
$a_i$ & Linear decrease toward $v_i$: $\langle g,x-v_i\rangle$. It can be negative. See Subsection~\ref{app:scan-implementation}.\\
$Q_x(z),\ q_i(\beta)$ & \leavevmode Bound on the objective change in \eqref{eq:model} and its scalar restriction in \eqref{eq:simplex-model}.\\
$\beta,\ \beta_i,\ G_i$ & \leavevmode Segment fraction, its minimizer on $[x,v_i]$, and model decrease $G_i$. See \eqref{eq:beta}.\\
$\Psi_x(t)$ & \leavevmode Guaranteed-decrease bound used to select the radius. See \eqref{eq:radius-certificate}.\\
$G,\ M_t(x)$ & \leavevmode Best linear decrease over the generators and the \algname{BGD} region, respectively. See \eqref{eq:decrease}.\\
$H_i(t),\ I_x(t)$ & \leavevmode Projected-point linear decrease and its maximizing indices. See \eqref{eq:individual-certificate} and \eqref{eq:individual-radius}.\\
$\Phi_i(t),\ \Gamma_x$ & \leavevmode Individual decrease bound $H_i(t)-L_it^2/2$ and its maximum over pairs with $i\in I_x(t)$. See \eqref{eq:individual-certificate}.\\
\addlinespace[5pt]
\multicolumn{2}{@{}l}{\textbf{Solution-dependent and weighted guarantees}}\\*[2pt]
$\rho$ & Constant in the squared-norm inequality \eqref{eq:norm-average}: $2$ works for every norm, $1$ for every inner-product norm. It is not an algorithm input.\\
$\lambda_i$ & Solution weights: $x_\star=\sum_i\lambda_i v_i$.\\
$\mathcal L_0,\ R_0$ & \leavevmode Initial sublevel set and its radius about $x_\star$. See \eqref{eq:level-radius}. This radius need not equal the initial distance.\\
$\eta(x),\ \delta,\ B$ & \leavevmode Coverage toward the solution and the inner and outer radii of a surrounding subset. These quantities describe convergence and are not needed by the algorithm. See \eqref{eq:coverage}--\eqref{eq:covering-subset}.\\
$V_\star,\ V_\lambda$ & Minimum representation variance and variance of a specified representation. See \eqref{eq:variance} and \eqref{eq:sharp-parameters}.\\
$\ell_x(t)$ & \leavevmode Smallest $L_j$ among the projected endpoints minimizing the linear model at radius $t$. See \eqref{eq:sharp-ell}.\\
$c_i$ & Bound on $\ell_{x_k}(t)$ for every iteration and every relevant radius toward $v_i$. This analysis constant need not equal $L_i$. See \eqref{eq:sharp-envelope}.\\
$C_\lambda$ & Representation-weighted coefficient $\sum_i\lambda_i c_i$. See \eqref{eq:sharp-parameters}.\\
$\kappa,\ \kappa_\lambda$ & Ratios $L/\mu$ and $C_\lambda/\mu$ used in the common and weighted convergence bounds.\\
\addlinespace[5pt]
\multicolumn{2}{@{}l}{\textbf{Separation through vertex geometry}}\\*[2pt]
$u_i,\ \mathcal U,\ h$ & \leavevmode Base vertices, their convex hull in $\R^{d-1}$, and the height of the pyramid with apex $0$. See \Cref{ass:pyramid}.\\
$\mathcal U_s$ & Base points representable using at most $s$ base vertices. See \eqref{eq:sparse-base}.\\
$\tau_s,\ \sigma_s$ & \leavevmode Minimum of $\max_j\{-\langle u,u_j\rangle\}$ and of $\norm{u}_2$ over $\mathcal U_s$. See \eqref{eq:sparse-base}. In \eqref{eq:weighted-crossing}, $\tau_s$ denotes a crossing radius.\\
$N_A(\varepsilon)$ & \leavevmode First update count at which method $A$ reaches objective error at most $\varepsilon$, or infinity if it never does.\\
$R$ & \leavevmode Distant-vertex parameter in \eqref{eq:unsupplied-polytope}. Also used for the half-width of the triangle in Theorem~\ref{thm:diameter-lower}.\\
$\varepsilon_d$ & \leavevmode Objective-error tolerance $1/(8d)$ in the motivating simplex separation and Table~\ref{tab:experiments}.\\
\addlinespace[5pt]
\multicolumn{2}{@{}l}{\textbf{Compact-generator extension (Appendix~\ref{app:compact})}}\\*[2pt]
$V$ & \leavevmode Compact generating set with $X=\operatorname{conv}(V)$. The plain $V$ denotes a set and differs from the variance $V_\star$.\\
$p_v(t),\ \mathcal P_V(x,t)$ & Radial projection of generator $v$ and convex hull of all projected generators. See \eqref{eq:compact-projection}.\\
$\mathcal S_V(x),\ \Psi_x^V(t)$ & \leavevmode Union of generator segments and bound on the decrease using a single smoothness constant. See \eqref{eq:compact-model} and \eqref{eq:compact-certificate}.\\
$\mathcal V_\star$ & \leavevmode Minimum representation variance over compact $V$. It equals $V_\star$ for the original finite list. See \eqref{eq:compact-variance}.\\
$\mathcal L(v),\ \overline L$ & \leavevmode Continuous positive generator coefficient and its maximum on $V$. See \Cref{ass:compact-coeff}.\\
\end{longtable}
\renewcommand{\arraystretch}{1}

\end{document}

%% file: experiments/pentagon.tex
\begin{tikzpicture}[>=Latex,font=\small]
\begin{axis}[scale only axis,width=.70\linewidth,height=.43663366\linewidth,axis equal image,xmin=-1.65,xmax=3.4,ymin=-1,ymax=2.15,
 xlabel={$x_1$},ylabel={$x_2$},tick label style={font=\scriptsize},label style={font=\small},legend style={draw=none,at={(.5,1.05)},anchor=south,legend columns=3,font=\scriptsize},legend cell align=left]
\addplot[draw=ink!35,fill=ink!3,forget plot] coordinates {(-1,-.8) (1.5,-.6) (2,1.5) (.2,2) (-1.5,.8)} --cycle;
\addplot[ink!18,domain=0:360,samples=100,forget plot] ({3+0.6*cos(x)},{0.6*sin(x)});
\addplot[ink!18,domain=0:360,samples=100,forget plot] ({3+1.0*cos(x)},{1.0*sin(x)});
\addplot[ink!18,domain=0:360,samples=100,forget plot] ({3+1.4*cos(x)},{1.4*sin(x)});
\addplot[ink!18,domain=0:360,samples=100,forget plot] ({3+1.8*cos(x)},{1.8*sin(x)});
\addplot[ink!18,domain=0:360,samples=100,forget plot] ({3+2.2*cos(x)},{2.2*sin(x)});
\addplot[ink!18,domain=0:360,samples=100,forget plot] ({3+2.6*cos(x)},{2.6*sin(x)});
\addplot[ochre,thick,mark=square*,mark size=1.4pt] coordinates {(0,0) (1.92,1.44) (1.67950207469,0.271867219917) (1.69727293668,0.339964316409) (1.68389367101,0.276214911539) (1.69932763,0.335966479714) (1.68731409266,0.27955549319) (1.70096138224,0.332822235334) (1.69005692344,0.282205935228) (1.70229283148,0.330281912121) (1.69230740022,0.284362014641) (1.70339956788,0.328185169134) (1.69418842612,0.286151426122)};
\addlegendentry{\algname{FW}}
\draw[->,ochre,thick] (axis cs:0,0)--(axis cs:1.92,1.44);
\addplot[jade,thick,mark=*,mark size=1.4pt] coordinates {(0,0) (1.5,-0.6) (1.71566523605,0.305793991416) (1.71566523605,0.305793991416) (1.71566523605,0.305793991416) (1.71566523605,0.305793991416) (1.71566523605,0.305793991416) (1.71566523605,0.305793991416) (1.71566523605,0.305793991416) (1.71566523605,0.305793991416) (1.71566523605,0.305793991416) (1.71566523605,0.305793991416) (1.71566523605,0.305793991416)};
\addlegendentry{\algname{PVD}}
\draw[->,jade,thick] (axis cs:0,0)--(axis cs:1.5,-0.6);
\addplot[blue!65!black,thick,mark=triangle*,mark size=1.4pt] coordinates {(0,0) (1.61554944214,0) (1.72076780282,0.327224771856) (1.71566523605,0.305793991416) (1.71566523605,0.305793991416) (1.71566523605,0.305793991416) (1.71566523605,0.305793991416) (1.71566523605,0.305793991416) (1.71566523605,0.305793991416) (1.71566523605,0.305793991416) (1.71566523605,0.305793991416) (1.71566523605,0.305793991416) (1.71566523605,0.305793991416)};
\addlegendentry{\algname{BGD}}
\draw[->,blue!65!black,thick] (axis cs:0,0)--(axis cs:1.6155494421403513,0.0);
\node[below left] at (axis cs:0,0) {$x_0$};
\addplot[black,only marks,mark=star,mark size=3pt,forget plot] coordinates {(1.7156652360515021,0.3057939914163089)};
\node[above left] at (axis cs:1.7156652360515021,0.3057939914163089) {$x_\star$};
\addplot[black,only marks,mark=x,mark size=3pt,forget plot] coordinates {(3,0)};
\node[above] at (axis cs:3,0) {$x_{\rm unc}$};
\draw[ink!50,dashed] (axis cs:3,0)--(axis cs:1.7156652360515021,0.3057939914163089);
\end{axis}\end{tikzpicture}

%% file: experiments/pentagon-gaps.tex
\begin{tikzpicture}[>=Latex,font=\small]
\begin{semilogyaxis}[scale only axis,width=.70\linewidth,height=.43663366\linewidth,xmin=0,xmax=12,ymin=1e-12,ymax=10,
 xlabel={Iteration $k$},ylabel={$f(x_k)-f_\star$},xtick={0,2,4,6,8,10,12},ytick={1,1e-4,1e-8,1e-12},
 tick label style={font=\scriptsize},label style={font=\small},grid=major,grid style={black!10},
 legend style={font=\scriptsize,draw=none,at={(.5,1.05)},anchor=south,legend columns=3},legend cell align=left]
\addplot[ochre,thick,mark=square*,mark size=1.4pt] coordinates {(0,3.6284871244635193) (1,0.7484871244635194) (2,0.037300402471817984) (3,0.03482389342851999) (4,0.032702397742945366) (5,0.030798169248217544) (6,0.02913490700822674) (7,0.027623109842494165) (8,0.026282651313450867) (9,0.025052142813603018) (10,0.023947969902663457) (11,0.022926217376235347) (12,0.022000377034262386)};
\addlegendentry{\algname{FW}}
\addplot[jade,thick,mark=*,mark size=1.4pt] coordinates {(0,3.6284871244635193) (1,0.4334871244635192)};
\addlegendentry{\algname{PVD}}
\draw[jade,->,dashed] (axis cs:1,0.4334871244635192)--(axis cs:2,1e-12);
\addplot[blue!65!black,thick,mark=triangle*,mark size=1.4pt] coordinates {(0,3.6284871244635193) (1,0.08683879804246553) (2,0.00024265726895911222)};
\addlegendentry{\algname{BGD}}
\draw[blue!65!black,->,dashed] (axis cs:2,0.00024265726895911222)--(axis cs:3,1e-12);
\end{semilogyaxis}\end{tikzpicture}

%% file: experiments/convergence.tex
\begin{tikzpicture}
\begin{semilogyaxis}[width=0.96\linewidth,height=5.0cm,scale only axis=false,
 xmin=0,xmax=32,ymin=0.00001,ymax=1,xtick={0,8,16,24,32},
 ytick={0.00001,0.001,0.1},xlabel={Iteration $k$},ylabel={Objective gap $\Delta_k$},
 tick label style={font=\small},label style={font=\small},grid=major,grid style={black!10},
 legend style={font=\scriptsize,draw=none,at={(0.5,1.03)},anchor=south,legend columns=5},
 legend cell align=left,clip=false]
\addplot[jade,thick,mark=*,mark indices={2,4,7},mark size=1.3pt] coordinates {(0,0.49609375) (1,0.12204115625000003) (2,0.030018233345999974) (3,0.007379121944849521) (4,0.0018095383143841006) (5,0.00043933162795151934) (6,0.00010223885978212086) (7,1.9308645328158294e-05)};
\addlegendentry{\algname{PVD}: observed}
\addplot[jade,dashed,thick,domain=0:15,samples=16] {0.49609375*2^(-x)};
\addlegendentry{\algname{PVD}: upper bound}
\addplot[ochre,only marks,mark indices={2,3,7,14,15,17,22,24,27},mark=square*,mark options={fill=white},mark size=1.5pt] coordinates {(0,0.49609375) (1,0.24609375) (2,0.16276041666666669) (3,0.12109375000000001) (4,0.09609375) (5,0.07942708333333334) (6,0.06752232142857144) (7,0.058593750000000014) (8,0.051649305555555566) (9,0.04609375000000001) (10,0.04154829545454546) (11,0.037760416666666664) (12,0.034555288461538464) (13,0.03180803571428571) (14,0.029427083333333333) (15,0.027343750000000003) (16,0.025505514705882353) (17,0.023871527777777776) (18,0.02240953947368421) (19,0.021093749999999994) (20,0.019903273809523808) (21,0.018821022727272724) (22,0.017832880434782608) (23,0.016927083333333332) (24,0.016093749999999997) (25,0.015324519230769228) (26,0.014612268518518516) (27,0.013950892857142854) (28,0.013335129310344826) (29,0.012760416666666665) (30,0.012222782258064512) (31,0.011718749999999997)};
\addlegendentry{\algname{FW}: observed}
\addplot[ochre,thick,domain=0:31,samples=100] {1/(2*(x+1))-1/256};
\addlegendentry{\algname{FW}: prediction}
\addplot[blue!65!black,thick,dashdotted,mark=triangle,mark indices={3,5,8},mark size=1.5pt] coordinates {(0,0.49609375) (1,0.12204115625000003) (2,0.030018233345999956) (3,0.007379121944849524) (4,0.0018095383143841006) (5,0.00043933162795151945) (6,0.00010223885978212091) (7,1.9308645328158304e-05)};
\addlegendentry{\algname{BGD}: observed}
\node[jade,font=\scriptsize,anchor=south west] at (axis cs:8,0.00001) {$\Delta_8=0$};
\node[ochre,font=\scriptsize,anchor=south east] at (axis cs:32,0.00001) {$\Delta_{32}=0$};
\draw[jade,->] (axis cs:7,0.000019308645328158294) -- (axis cs:8,0.00001);
\draw[ochre,->] (axis cs:31,0.01171875) -- (axis cs:32,0.00001);
\end{semilogyaxis}
\end{tikzpicture}

%% file: experiments/design-convergence.tex
\begin{tikzpicture}
\begin{semilogyaxis}[width=.96\linewidth,height=5.1cm,
 xmin=0,xmax=80,ymin=1e-10,ymax=1,xtick={0,20,40,60,80},
 ytick={1e-10,1e-7,1e-4,1e-1},xlabel={Iteration $k$},ylabel={Objective gap $\Delta_k$},
 grid=major,grid style={black!10},tick label style={font=\small},label style={font=\small},
 legend style={font=\scriptsize,draw=none,at={(.5,1.04)},anchor=south,legend columns=4},
 legend cell align=left,mark size=1.3pt,clip=false]
\addplot[jade,thick,mark=*,mark indices={1,7,15,24,39,54}] coordinates {(0,0.5156608539523884) (1,0.33473459235976366) (2,0.21293693809605418) (3,0.1211106271090796) (4,0.07382810167334908) (5,0.04338224544413194) (6,0.026113432945179094) (7,0.015927368419761834) (8,0.009788919370837812) (9,0.0060436116855131505) (10,0.0037415554030246767) (11,0.002320268811962345) (12,0.0014403703831848969) (13,0.0008947218138442015) (14,0.0005559990609123044) (15,0.00034559456985361336) (16,0.0002148454141259748) (17,0.00013357539649372363) (18,8.305245301332143e-05) (19,5.164096802823259e-05) (20,3.211043443940298e-05) (21,1.9966601077392454e-05) (22,1.2415548945821087e-05) (23,7.720227360508147e-06) (24,4.800602354082528e-06) (25,2.985123454646299e-06) (26,1.8562199317617711e-06) (27,1.1542421307630946e-06) (28,7.177358414267587e-07) (29,4.4630575146697993e-07) (30,2.7752391851265656e-07) (31,1.725712350797437e-07) (32,1.0730906963019038e-07) (33,6.672744157221189e-08) (34,4.1492779434548765e-08) (35,2.5801241143597053e-08) (36,1.6043852690827975e-08) (37,9.976466763816916e-09) (38,6.20361495506927e-09) (39,3.857562269615755e-09) (40,2.39872832707988e-09) (41,1.4915890744759963e-09) (42,9.275074042136566e-10) (43,5.767475386164733e-10) (44,3.586360097784791e-10) (45,2.2300916668882564e-10) (46,1.3867285098001503e-10)};
\addlegendentry{\algname{PVD}}
\addplot[ochre,thick,mark=square*,mark indices={3,11,21,36,51,71}] coordinates {(0,0.5156608539523884) (1,0.3555754386053155) (2,0.06789336615353458) (3,0.022272531734747414) (4,0.019117375463878705) (5,0.016464009992008144) (6,0.014692083249558507) (7,0.01313684917795177) (8,0.011990609731697521) (9,0.010958860886804533) (10,0.01015274855291648) (11,0.009414860436758765) (12,0.008815408367994548) (13,0.00826003368892625) (14,0.00779600847862727) (15,0.007362172416333301) (16,0.006991916018949551) (17,0.006643272852377535) (18,0.006340727444190897) (19,0.006054203681642445) (20,0.005802202969884318) (21,0.005562417629551453) (22,0.005349177013619144) (23,0.005145468431067002) (24,0.004962621153208113) (25,0.004787358434228173) (26,0.004628795710073241) (27,0.004476369048557416) (28,0.004337523830218792) (29,0.004203714468463238) (30,0.004081102305303785) (31,0.003962675021752959) (32,0.003853590200791901) (33,0.0037480215180822896) (34,0.0036503303606325588) (35,0.003555622397126257) (36,0.0034676192318345844) (37,0.003382169216915143) (38,0.0033024738816529453) (39,0.0032249807982802636) (40,0.00315246431568883) (41,0.003081860879728948) (42,0.0030155906514330866) (43,0.0029509929376321242) (44,0.0028901917174686265) (45,0.0028308613027407947) (46,0.0027748760632237968) (47,0.00272019119646294) (48,0.0026684692082776795) (49,0.002617902587466636) (50,0.002569972831810041) (51,0.002523074283914628) (52,0.002478532858220417) (53,0.0024349157027225843) (54,0.002393414251971926) (55,0.002352744463926193) (56,0.002313980929160353) (57,0.0022759684524469304) (58,0.002239679611728329) (59,0.002204071339984681) (60,0.0021700267487763103) (61,0.0021366008115468738) (62,0.002104597845086431) (63,0.002073158924157825) (64,0.0020430186945910034) (65,0.0020133941598527993) (66,0.0019849581329807187) (67,0.001956994835037973) (68,0.0019301220105216732) (69,0.0019036836032630955) (70,0.0018782481516359528) (71,0.001853212845204899) (72,0.001829102117524961) (73,0.0018053607829897622) (74,0.0017824736262510577) (75,0.0017599281893081464) (76,0.0017381735141146493) (77,0.0017167355876168688) (78,0.001696031145083321) (79,0.0016756208599215672) (80,0.001655892192940156)};
\addlegendentry{\algname{FW}: line search}
\addplot[violet!80!black,thick,dashed,mark=diamond*] coordinates {(0,0.5156608539523884) (1,0.07382810167334908)};
\addlegendentry{Joint exact search}
\addplot[ink,thick,dashdotted,mark=triangle*] coordinates {(0,0.5156608539523884) (1,0.3555754386053155) (2,0.03443569996268847)};
\addlegendentry{Pairwise \algname{FW}}
\draw[violet!80!black,dashed,->] (axis cs:1,0.07382810167334908) -- (axis cs:2,1e-10);
\draw[ink,dashdotted,->] (axis cs:2,0.03443569996268847) -- (axis cs:3,1e-10);
\node[violet!80!black,font=\scriptsize,anchor=south west] at (axis cs:4,2e-10) {Joint: $k=2$};
\node[ink,font=\scriptsize,anchor=south west] at (axis cs:4,2e-9) {Pairwise: $k=3$};
\end{semilogyaxis}
\end{tikzpicture}

%% file: experiments/design-probe-table.tex
\begin{tabular}{@{}lcccc@{}}
\toprule
Prior $\lambda$ & \algname{PVD} & \algname{FW} & Joint exact & Pairwise \algname{FW}\\
\midrule
0.1 & $1.16$ (0/20) & $5.70\!\times\!10^{-3}$ (4/20) & $5.13\!\times\!10^{-3}$ (6/20) & $\le10^{-12}$ (20/20)\\
1.0 & $1.52\!\times\!10^{-2}$ (4/20) & $\le10^{-12}$ (14/20) & $\le10^{-12}$ (15/20) & $\le10^{-12}$ (20/20)\\
10.0 & $\le10^{-12}$ (19/20) & $\le10^{-12}$ (20/20) & $\le10^{-12}$ (20/20) & $\le10^{-12}$ (20/20)\\
\bottomrule
\end{tabular}